%% file: arxiv_manuscript.tex
\documentclass[11pt,a4paper]{article}

\usepackage[T1]{fontenc}
\usepackage[margin=29mm,top=27mm,bottom=29mm,nohead]{geometry}
\usepackage{amsmath,amsthm,amssymb,mathtools}
\usepackage{newtxtext,newtxmath,microtype}
\usepackage{xcolor,booktabs,tabularx,longtable,array,enumitem}
\usepackage{multicol}
\usepackage{tikz}
\usetikzlibrary{arrows.meta,positioning,calc}
\usepackage{xurl,refcount}
\usepackage[hidelinks,bookmarksnumbered=true]{hyperref}
\hypersetup{pdftitle={Polylogarithmic velocity bounds and multiscale stability estimates for the Kuramoto–Sivashinsky equation on the real line},pdfsubject={Partial differential equations and formalized mathematics}}
\newcommand*{\KSappref}[1]{\hyperref[#1]{\appendixname~\getrefnumber{#1}}}
\newcommand*{\KSapprefs}[2]{Appendices~\hyperref[#1]{\getrefnumber{#1}} and~\hyperref[#2]{\getrefnumber{#2}}}
\newcommand{\R}{\mathbb R}
\newcommand{\dx}{\partial_x}
\newcommand{\en}[1]{\lVert #1\rVert_2}
\newcommand{\id}[1]{{\small\nolinkurl{#1}}}
\newcommand{\KSop}{\mathcal L}
\newcommand{\KSind}{\mathbf{1}}
\DeclareMathOperator{\KSsgn}{sgn}
\newcommand{\arxivref}[1]{\href{https://arxiv.org/abs/#1}{arXiv:#1}}
\newcommand{\doiref}[1]{\href{https://doi.org/#1}{\mbox{\textsc{doi}\,\nolinkurl{#1}}}}
\newtheorem{mainthm}{Theorem}

\newtheorem{theorem}{Theorem}[section]
\newtheorem{proposition}[theorem]{Proposition}
\newtheorem{lemma}[theorem]{Lemma}
\newtheorem{corollary}[theorem]{Corollary}
\theoremstyle{definition}

\theoremstyle{remark}
\newtheorem{remark}[theorem]{Remark}
\numberwithin{equation}{section}
\setlist{itemsep=2pt,topsep=4pt,leftmargin=1.65em}
\allowdisplaybreaks[2]
\newcommand{\KSblank}{}
\newcommand{\KSauthors}{}
\input{metadata}
\begin{document}
\vspace*{1.1em}
\begin{center}
{\fontsize{16pt}{20pt}\selectfont Polylogarithmic velocity bounds and multiscale stability estimates\\[3pt]
for the Kuramoto--Sivashinsky equation on the real line\par}
\ifx\KSauthors\KSblank\else\vspace{15pt}\KSauthors\par\fi
\end{center}
\smallskip
\begingroup
\renewcommand{\baselinestretch}{1.055}\relpenalty=10000 \binoppenalty=10000
\input{abstract}
\endgroup
\begingroup
\small
\setlength{\multicolsep}{0pt}
\setlength{\columnsep}{2.2em}
\raggedcolumns
\newcommand{\KScontentswidth}{1.65em}
\newcommand{\KSappendixcolumn}{\columnbreak\renewcommand{\KScontentswidth}{6em}}
\makeatletter
\renewcommand*\l@section[2]{%
  \addpenalty{-\@highpenalty}\vskip .52em \@plus .08em
  \begingroup
    \parindent\z@ \rightskip\@pnumwidth plus 1fil \parfillskip-\@pnumwidth
    \leavevmode\setlength\@tempdima{\KScontentswidth}%
    \advance\leftskip\@tempdima \hskip -\leftskip
    #1\nobreak\kern.35em\leaders\hbox to .55em{\hss.\hss}\hfill\kern.12em\nobreak
    \hb@xt@\@pnumwidth{\hss #2}\par
  \endgroup}
\vspace{1.2em}\par\noindent{\large\bfseries\contentsname\par}\smallskip
\begin{multicols}{2}
\@starttoc{toc}
\end{multicols}
\makeatother
\endgroup
\clearpage
\input{introduction}
\input{results}
\input{overview}
\input{solutions}
\input{polylog}
\input{propagation}
\input{stability}
\clearpage
\input{verification}
\clearpage
\input{discussion}
\input{declarations}
\appendix
\renewcommand{\thesection}{\Alph{section}}
\makeatletter
\newcommand{\KSappendix}[1]{%
  \clearpage
  \refstepcounter{section}%
  \section*{\appendixname~\thesection.\enspace #1}%
  \addcontentsline{toc}{section}{\protect\numberline{\appendixname~\thesection.}#1}%
  \edef\@currentlabel{\Alph{section}}%
}
\makeatother
\addtocontents{toc}{\protect\KSappendixcolumn}
\renewcommand{\thetheorem}{\thesection\arabic{theorem}}
\input{app-comparison}
\input{app-mass}
\input{app-geometry}
\input{app-windows}
\input{app-index}
\input{references}

\end{document}

%% file: metadata.tex
\newcommand{\KSauthorNames}{Zihao Li, Qiao Ke, Xin-Ya Zhang}
\hypersetup{pdfauthor={\KSauthorNames}}
\renewcommand{\KSauthors}{%
  {\large Zihao Li\textsuperscript{1}\qquad
  Qiao Ke\textsuperscript{2}\qquad
  Zhongpu Qiu\textsuperscript{3,4,*}\qquad
  Xin-Ya Zhang\textsuperscript{5,*}} \par
  \vspace{4pt}%
  {\small\textsuperscript{1}School of Electronics and Information Engineering, Beihang University, Beijing 100191, P. R. China\par
  \textsuperscript{2}Hangzhou International Innovation Institute of Beihang University, Hangzhou 311115, P. R. China\par
  \textsuperscript{3}Beijing Normal University, School of Systems Science,
Beijing 100875, P. R. China\par
 \textsuperscript{4}Shanghai Artificial Intelligence Laboratory, Shanghai 200232, P. R. China\par
   \textsuperscript{5}Center for Interdisciplinary Studies and Department of Physics, School of Science, Westlake University, Hangzhou 310030, P. R. China\par
   \vspace{2pt}\textsuperscript{*}Corresponding author: {slszqzp@outlook.com; xinyazhang08@gmail.com}\par}}

%% file: abstract.tex
\begin{abstract}
The Kuramoto--Sivashinsky equation combines long-wave instability,
nonlinear transport, and short-wave dissipation. We investigate how
these competing mechanisms constrain the growth of individual
solutions and the amplification of perturbations on the real line.
For the velocity equation $U_t+UU_x+U_{xx}+U_{xxxx}=0$,
Galaktionov, Mitidieri, and Pohozaev established an exponential
pointwise bound for sufficiently regular initial data.
We improve this estimate to a polylogarithmic bound and extend it
to arbitrary finite-energy initial velocities.
Combining Hopf--Lax comparison, estimates along discrete minimizing
paths, and local energy estimates, we prove that
$\|U(t)\|_\infty\leq C_S(1+\log t)^{13}$ for $t>2$,
uniformly over all real initial velocities satisfying
$\|U_0\|_2\leq S$.
Thus, despite the exponential growth permitted by the linearized
dynamics, the maximum velocity grows more slowly than every
positive power of time.
We then ask whether this control of individual solutions can
constrain the separation of nearby trajectories.
In revisiting Tadmor's 1986 stability theorem, we identify a
quantitative gap in the iteration of short-time estimates,
which does not directly yield a uniform exponential rate.
To resolve this difficulty, we develop a multiscale weighted
energy method that confines the velocity-dependent cost to a
single endpoint contribution.
This establishes a quantitative connection between amplitude
growth and perturbation amplification and yields an all-time
exponential $H^2$ slope stability estimate with constants
depending only on the initial $L^2$ slope bound.
We formally verify the principal results in Lean~4, together
with global well-posedness and regularity.
\end{abstract}

%% file: introduction.tex
\section{Introduction}\label{sec:intro}

The Kuramoto--Sivashinsky equation linearized about zero admits
exponentially growing modes. For the nonlinear equation on the real line, we
prove that the maximum velocity grows at most polylogarithmically
in time, uniformly over bounded sets of finite-energy initial data.
We then show how this bound for a single solution controls the
separation of two solutions over arbitrarily long time intervals.

In 1986, Tadmor proved global well-posedness and regularity for the
equation on the line and obtained an all-time exponential bound
on the $H^2$ distance between the slopes of two solutions
\cite[Theorems~2.4, 2.6 and 2.8]{tadmor}. Write $v^V=\dx\phi^V$ for the
slope of the solution with initial height $V$. For real
$V,W\in H^3(\R)$ with $\en{V'},\en{W'}\le R$, this estimate reads
\[
 \|v^V(t)-v^W(t)\|_{H^2}
 \le C_R e^{\beta_R t}\|V'-W'\|_{H^2}\qquad(t\ge0).
\]
Both $C_R$ and $\beta_R$ depend only on $R$. In particular, one
must choose the rate $\beta_R$ before fixing the time horizon $T$.

In formalizing this theorem in Lean~4, we encountered a quantitative
difficulty in passing from the short-time estimate to a uniform
exponential rate. The comparison in \cite[Lemma~2.7 and p.~888]{tadmor}
depends on the $L^2$ norms of the slopes at the beginning of each
step. At a restart time $s$ the energy estimate bounds each of
these norms by $e^{s/4}R$. On any fixed interval $[0,T]$ we can
therefore run the iteration with radius $e^{T/4}R$, but the
resulting rate depends on $T$. Even if we use $e^{s/4}R$ at each
restart and vary the step lengths, the product of the resulting
comparison factors grows at least doubly exponentially for $R>0$
(Section~\ref{sec:restart}).

We give an independent proof of Tadmor's theorem by a multiscale
weighted energy method. The velocity transporting a linearized
perturbation itself solves the nonlinear equation. A direct energy
estimate for a primitive of the perturbation integrates a power of
the maximum speed over time. Even a polylogarithmic speed bound
then gives a rate that grows with $T$.

We use the evolution of the transport velocity to construct
weights at several scales from the lower convex envelope of a
quadratically adjusted height. The weights agree at the common
endpoint of consecutive time intervals. When we compose the
evolution operators, the intermediate changes of norm cancel.
The maximum speed over the entire interval now contributes only
once to the logarithmic bound for the evolution of the primitive. For polylogarithmic
growth this contribution is sublinear in $T$, which yields a fixed
exponential rate on the whole ball of initial slopes.

\subsection{The maximum velocity of a single solution}

The velocity bound is of independent interest. In the normalization
$H=2\phi$ the velocity $U=H_x=2v$ satisfies
\begin{equation}\label{eq:velocity}
 U_t+UU_x+U_{xx}+U_{xxxx}=0,\qquad x\in\R,\quad U(0)=U_0 .
\end{equation}
For each $S\ge0$, Theorem~\ref{thm:velocity} gives a constant $C_S$
such that, for real initial velocities in $L^2(\R)$,
\[
 \mathcal A_S(t):=\sup_{\|U_0\|_2\le S}\|U(t)\|_\infty
 \le C_S(1+\log t)^{13},\qquad t>2.
\]
Galaktionov, Mitidieri and Pohozaev \cite[Theorem~5.2 of the preprint]{gmp}
obtained the pointwise bound $C_0e^{3t/10}$ for
$U_0\in L^\infty(\R)\cap H^4(\R)$. Our estimate improves the time
dependence on this class and extends to arbitrary finite-energy
data. In particular, $\mathcal A_S(t)=o(t^\varepsilon)$ for every
$\varepsilon>0$, even when the initial datum and the location of
the peak vary with $t$.

The equation arose in models of concentration waves and flame
fronts \cite{kt,siv}. Its linearization at zero has Fourier symbol
$k^2-k^4$, whose maximum is $1/4$. At positive times the nonlinear
equation satisfies the energy identity
\begin{equation}\label{eq:introenergy}
 \tfrac12\tfrac{d}{dt}\en U^2+\en{U_{xx}}^2=\en{U_x}^2 .
\end{equation}
Since $U^2U_x=\dx(U^3/3)$, the transport term disappears upon
integration. This gives the same bound $e^{t/4}\en{U_0}$ on
$\en{U(t)}$ as in the linear equation.

To see the effect of transport, we first take data with an $H^1$
primitive and pass to the height equation, where the nonlinear
term is $-U^2/2$. Hopf--Lax comparison along discrete minimizing
paths bounds increments of $H$. These increments are signed
integrals of $U$, so a narrow peak can escape detection. Local
energy estimates control the integral of $U^2$ on successively
smaller intervals around a peak. Fourth-order smoothing bounds
the width of the peak from below, which yields the pointwise
estimate. The constants depend only on $\en{U_0}$, allowing us
to pass to general $L^2$ data by approximation.

\subsection{From a velocity bound to a uniform stability rate}

To apply a bound for a single solution to a pair of solutions,
we need to identify the velocity that transports their difference.
Each slope satisfies \mbox{$v_t+\dx(v^2)+v_{xx}+v_{xxxx}=0$}.
Writing $w=v^V-v^W$ and $Q=v^V+v^W$, we obtain
\begin{align*}
 w_t+(Qw)_x+w_{xx}+w_{xxxx}&=0,\\
 Q_t+QQ_x+Q_{xx}+Q_{xxxx}&=-\tfrac12\dx(w^2).
\end{align*}
The transport velocity $Q$ is forced by the unknown difference $w$.
We remove this coupling by interpolating the initial heights
$A_\lambda=(1-\lambda)W+\lambda V$ and differentiating the solution
along the segment. The derivative $z=\partial_\lambda v^{A_\lambda}$
satisfies
\[
 z_t+(Uz)_x+z_{xx}+z_{xxxx}=0,\qquad U=2v^{A_\lambda}.
\]
Now $U$ solves \eqref{eq:velocity} and
$\en{U(0)}=2\en{A_\lambda'}\le2R$ for all $\lambda\in[0,1]$.
A single velocity bound thus applies along the entire segment.

To see the difference between the two energy estimates, consider \mbox{$P_t+UP_x+P_{xx}+P_{xxxx}=0$}, since $P_x$
satisfies the equation for $z$. Let $S_I(a+J,a)$ propagate $P$
on a sufficiently large interval $I=(-3L,3L)$ with $P=P_x=0$
at both ends. Take $a=2+\delta$, $0<\delta\le1$, and let $M$
bound $|U|$ on $[a,a+J]\times\R$, with $M$ above a fixed threshold.
The ordinary energy estimate \eqref{eq:crude} and the multiscale
estimate of Proposition~\ref{prop:cost} give, respectively,
\begin{align*}
 \log\|S_I(a+J,a)\|_{2\to2}
 &\le CJ+C\int_a^{a+J}\|U(t)\|_\infty^{4/3}\,dt,\\
 \log\|S_I(a+J,a)\|_{2\to2}
 &\le r_{\mathrm{root}}J+C(1+M^p).
\end{align*}
The constants $r_{\mathrm{root}},C,p$ are independent of $M$ and $J$.
For $J>0$, dividing by $J$ and inserting the bound $M$ in the first
estimate gives $C(1+M^{4/3})$. In the second estimate the
speed contributes $C(1+M^p)/J$. For any fixed $q>0$ and
$M=K_R(1+\log(2+J))^q$, the first bound on the rate grows with
$J$, while the second tends to $r_{\mathrm{root}}$. More generally,
$M^p\le D_R(1+J)$ suffices for a uniform exponential bound
(Corollary~\ref{cor:cap}).

The second estimate uses the gap between $H+x^2/(2h)$ and its
lower convex envelope at each scale $h$. Where the gap is large,
the height equation converts the variance of the velocities at
the two contact points into dissipation in the weighted energy.
Where it is small, a moving frame reduces the relative speed
and allows us to repeat the argument at a finer scale. The
increments in the rate are summable across scales. Together with
the cancellation at intermediate times, this makes the coefficient
of $J$ independent of $M$.

For the stability proof, the intermediate bound with $q=32$ for
height data (Proposition~\ref{prop:window}) already suffices.
Passing to the line and taking $\delta\downarrow0$ give
Theorem~\ref{thm:propagation}. Localization and smoothing recover
an $H^2$ estimate for $z$, uniform in $\lambda$. The mean value
inequality along the segment then gives Theorem~\ref{thm:stability}.
We formalize the velocity bound and the all-time stability estimate
in Lean~4, together with global well-posedness and regularity.

\paragraph{Organization.}
Sections~\ref{sec:results} and~\ref{sec:overview} present the
theorems and the proof strategy. Section~\ref{sec:solutions}
constructs the solutions. Sections~\ref{sec:polylog}--\ref{sec:recovery}
prove the velocity, propagation and stability estimates.
Section~\ref{sec:lean} describes the formalization, and
Section~\ref{sec:discussion} concludes the paper.
\KSapprefs{app:comparison}{app:mass} give the comparison
and local energy estimates. \KSapprefs{app:geometry}{app:windows} treat the reference profile, moving intervals
and passage to the line. \KSappref{app:index} lists the Lean
declarations and verification commands.

%% file: results.tex
\section[Main results]{Solution classes and main results}\label{sec:results}

Theorem~\ref{thm:velocity} bounds one velocity.
Theorem~\ref{thm:propagation} controls a perturbation along one
trajectory. Theorem~\ref{thm:stability} compares the slopes of two
nonlinear solutions. The distinction between velocity and slope
accounts for a factor of two in the radii of the data sets.

\subsection{Finite-energy velocities}
All spatial norms in this paper are on $\R$ unless an interval is
specified. Write $\en f$ for the $L^2$ norm and $H^s=H^s(\R)$ for
the inhomogeneous Sobolev space. For $f\in H^2$ we use the norm
\begin{equation}\label{eq:norm}
 N_2(f)=\en{(1-\dx^2)f},\qquad
 N_2(f)^2=\en f^2+2\en{\dx f}^2+\en{\dx^2 f}^2.
\end{equation}
The second identity follows by integration by parts. The prefactor
$5/4$ in \eqref{eq:single} refers to this choice of norm.

Put $\KSop=-\dx^4-\dx^2$ and $S(t)=\exp(t\KSop)$. A mild velocity
with datum $U_0$ is a continuous $L^2$ path satisfying
\begin{equation}\label{eq:physicalmild}
 U(t)=S(t)U_0-\tfrac12\int_0^t \dx S(t-s)\big(U(s)^2\big)\,ds .
\end{equation}
The integral converges in $L^2$ by \eqref{eq:12}. We use the
essential supremum for $L^\infty$ and, at positive times, the
continuous spatial representative supplied by smoothing.

\begin{mainthm}[Finite-energy velocity bound]\label{thm:velocity}
Every real $U_0\in L^2(\R)$ determines a unique solution
$U\in C([0,\infty),L^2(\R))$ of \eqref{eq:physicalmild}.
It is real and $U(0)=U_0$. Uniqueness holds among all
continuous $L^2$ paths satisfying \eqref{eq:physicalmild},
including complex competitors. For every $S\ge0$ there is a
finite $C_S\ge0$ such that
\begin{equation}\label{eq:energy13}
 \sup_{\substack{U_0\in L^2(\R;\R)\\\|U_0\|_2\le S}}
       \|U(t)\|_\infty\le C_S(1+\log t)^{13}\qquad(t>2).
\end{equation}
\end{mainthm}

Theorem~\ref{thm:velocity} includes velocities with no square-integrable
primitive. For instance, every primitive of a smooth compactly
supported datum of nonzero integral has distinct constant tails.

\subsection{Heights and linear propagation}
We use $V$ for the initial height and
$\phi^V$ for its evolution. The height equation and the initial
condition are
\begin{equation}\label{eq:ks}
 \phi_t=\KSop\phi-(\phi_x)^2,\qquad \phi(0)=V.
\end{equation}
A solution is a path $\phi\in C([0,\infty),H^1)$ with the prescribed
initial value such that for every $T<\infty$, $0\le t\le T$, and
$\psi\in\mathcal S(\R)$,
\begin{equation}\label{eq:weak}
 \langle\phi(t)-V,\psi\rangle
 =\int_0^t\big\{\langle\phi(s),\KSop\psi\rangle
       -\langle(\dx\phi(s))^2,\psi\rangle\big\}\,ds .
\end{equation}
The brackets denote the bilinear distributional pairing. Here $(\dx\phi(s))^2\in L^1$, and $\psi$ is fixed throughout the time integral.
The formal development uses complex function spaces, with real data
specified by invariance under complex conjugation. We take real initial
data throughout. The uniqueness argument in Section~\ref{sec:solutions}
also applies to complex competitors in this solution class.

Tadmor's estimate concerns the slope $v$. The coefficient that
transports a perturbation is twice that slope, since the flux is
$v^2$. We therefore use the normalizations
\begin{equation}\label{eq:normalization}
 v^V=\dx\phi^V,\qquad H=2\phi^V,\qquad U=H_x=2v^V .
\end{equation}
When the initial height is understood, we drop the superscript.
Thus the slope equation, the equation for the rescaled height, and
the velocity equation are respectively
\begin{equation}\label{eq:three}
 v_t=\KSop v-\dx(v^2),\qquad
 H_t=\KSop H-\tfrac12H_x^2,\qquad
 U_t=\KSop U-UU_x .
\end{equation}
A prime on the initial height denotes its spatial derivative.
Theorem~\ref{thm:wellposed} supplies the global solution in this class.
For $\en{V'}\le R$ the velocity radius is $2R$. Conversely,
$U=2v_{U_0/2}$, with $v_f$ defined by \eqref{eq:mild}, makes sense
whether or not $U_0/2$ is the derivative of an $H^1$ height.

For a fixed background $U=2\phi_x^V$, let $\mathcal P_U(t,2)P_0$
denote the solution of
\begin{equation}\label{eq:linP}
 P_t=\KSop P-U P_x,\qquad P(2)=P_0 .
\end{equation}
On $[2,T]$ we use the $C([2,T],H^1)$ solution obtained by integrating
against $S(t-s)$, with forcing $-U(s)P_x(s)$. This path also solves
the equation tested against fixed Schwartz functions.

\begin{mainthm}[Multiscale propagation of primitives]\label{thm:propagation}
For each $R\ge0$ there are $b_R\ge1$ and $\gamma_R\ge0$ such that
for every real $V\in H^1(\R)$ with $\en{V'}\le R$ and every real,
compactly supported $P_0\in H^1(\R)$, the unique solution of
\eqref{eq:linP} with $U=2\phi_x^V$ satisfies
\begin{equation}\label{eq:primitive}
 \|\mathcal P_U(2+s,2)P_0\|_2
 \le b_R e^{\gamma_Rs}\en{P_0}\qquad(s\ge0).
\end{equation}
The constants are independent of the support and of the final time.
\end{mainthm}

For each fixed $s$ the map therefore extends by density to a bounded
operator on real $L^2(\R)$ with the same norm bound. Section~\ref{sec:recovery}
applies this estimate to compactly supported primitives obtained by
localizing the slope perturbation. Proposition~\ref{prop:cost} gives
the corresponding estimate on clamped intervals.

\subsection{All-time stability of the slope}

Take the paths in \eqref{eq:weak}, now with the compatible
$C([0,T],H^3)$ regularity of Theorem~\ref{thm:wellposed} for every finite $T$.

\begin{mainthm}[All-time slope stability]\label{thm:stability}
For each $R\ge0$ there are $C_R>0$ and $\beta_R\ge0$ such that
for every pair of real initial heights $V,W\in H^3$ with
$\en{V'},\en{W'}\le R$,
\begin{equation}\label{eq:stability}
 N_2(v^V(t)-v^W(t))\le C_Re^{\beta_R t}N_2(V'-W')
 \qquad(t\ge0).
\end{equation}
\end{mainthm}

Equivalence of $N_2$ with the usual $H^2$ norms changes only the
prefactor. Taking $R=\en{V'}+\en{W'}$ recovers the dependence in
\cite[Theorem~2.8]{tadmor}. The factor $N_2(V'-W')$
in \eqref{eq:stability} can be arbitrarily small even when both
individual $H^2$ norms are large.

\subsection{Comparison with earlier estimates}

Table~\ref{tab:correspondence} separates bounds at a given time on
the line from bounds in terms of the spatial period. To compare the
two estimates on the line, take the dependent variable in \cite{gmp}
to be $-U$ and set $N=d_1=\ell=1$, $m=2\ell=2$, $p=2$ in
(4.1)--(4.4) of the preprint. Their positive flux derivative then
gives precisely \eqref{eq:velocity}. The data space there is
$L^\infty\cap H^{2m}$. Equation (5.1) gives $p_0=7$, so the exponent
in (5.11) is $(2m-1)/(2N(p_0-p))=3/10$. 
On the common data class, variation of constants for the classical
solution gives \eqref{eq:physicalmild}, so uniqueness identifies
the solutions being compared.

\begin{table}[!htb]
\centering\small
\caption{Time bounds on the line and period bounds on the circle.
The first two rows concern \eqref{eq:velocity} on $\R$.
The last two concern smooth, mean-zero periodic velocities of period $L$.}
\label{tab:correspondence}
\smallskip
\renewcommand{\arraystretch}{1.13}
\setlength{\tabcolsep}{4pt}
\begin{tabularx}{\linewidth}{@{}>{\raggedright\arraybackslash}p{.265\linewidth}
 >{\raggedright\arraybackslash}p{.26\linewidth}>{\raggedright\arraybackslash}X@{}}
\toprule
Source & Data and quantity & Bound and range\\
\midrule
\cite[Thm.~5.2]{gmp} & $L^\infty\cap H^4$, $\|U(t)\|_\infty$
 & $C_0e^{3t/10}$, $t>0$\\
Theorem~\ref{thm:velocity} & $\en{U_0}\le S$, $\|U(t)\|_\infty$
 & $C_S(1+\log t)^{13}$, $t>2$, uniform on the ball\\
\addlinespace
\cite[Thm.~1.1]{gjo} & $L>2$, averaged cubic increments$^{*}$
 & $O_\epsilon((\log L)^{1/2+\epsilon})$ for each $\epsilon>0$\\
\cite[Thm.~2.1]{ikx} & $L>0$, $\|U(t)\|_{L^2(0,L)}$
 & $C(L^{5/6}+L^{3/2}/t)$, $t>0$, universal $C$\\
\bottomrule
\end{tabularx}
\par\smallskip
\parbox{\linewidth}{\footnotesize
$^{*}$The quantity is
$\limsup_{T\to\infty}
 (\sup_{h>0}(LTh)^{-1}\int_0^T\int_0^L
 |U(t,x+h)-U(t,x)|^3\,dx\,dt)^{1/3}$.}
\end{table}

On periodic domains Giacomelli and Otto \cite{go}, Otto \cite{otto}
and Goldman, Josien and Otto \cite{gjo} exploit the relation to
Burgers dynamics to control spatial averages and increments.
The logarithmic factor in the increment estimate of
Table~\ref{tab:correspondence} depends on the period $L$.
Ingimarson, Kukavica and Xu \cite{ikx} also obtain a bound
in terms of $L$ for the instantaneous $L^2$ norm.
In \eqref{eq:energy13} the logarithm measures elapsed time, and
the spatial supremum ranges over the whole line at each instant.
On the line, nonzero limiting states \cite{vbe} and modified
dispersive or generalized equations \cite{adams,biagioni,pilod}
lead to different data classes or evolution laws.

Translated cutoffs also appear in uniformly local energy estimates.
For the damped two-dimensional
Navier--Stokes equations, Zelik \cite[Theorem~4.1 of the preprint]{zelik}
uses translated cutoffs for divergence-free data and forcing with
spatially decaying local $L^2$ norms. These data may have infinite
total energy. In \KSappref{app:mass} uniformity in the cutoff
center allows us to shrink the observation interval around any
velocity peak.

%% file: overview.tex
\section[Proof strategy]{From velocity growth to perturbation estimates}\label{sec:overview}

\begin{figure}[!htb]
\centering
\input{figures/proof}
\caption{From amplitude to propagation. (a) The linear amplification
factor and the nonlinear bound for $t>2$ describe growth in time.
(b) A translated profile $S_\zeta$ (dashed) fits the local velocity
$U$ (solid). The cutoff $\psi$ localizes the error $Y$. The curves
are schematic. (c) Over an interval of length $J$ with $|U|\le M$,
matching the weights replaces a speed cost on each piece by one
endpoint term in the logarithmic bound \eqref{eq:once}.}
\label{fig:proof}
\end{figure}
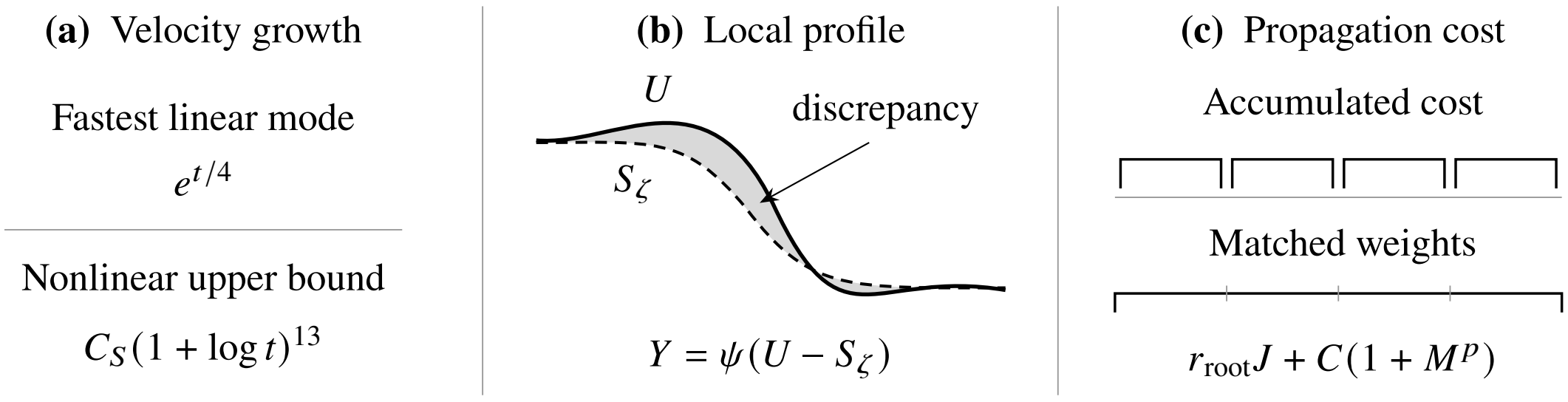

The transport term disappears from the global energy balance
\eqref{eq:introenergy}. It survives in the height equation and
there plays two roles. Its quadratic form gives a cost for moving
between two spatial points, which we use to bound the velocity.
It also determines how a perturbation changes along the flow,
which we use to choose the weight in a second energy estimate.
Figure~\ref{fig:proof} shows where the two arguments meet.

\subsection{From a minimizing path to a bound on a peak}

In the absence of the second and fourth derivatives, the height
solves $H_t+H_x^2/2=0$. The Hopf--Lax formula finds its value at
$x$ after time $h$ by minimizing the earlier height at $y$ plus
the travel cost $(x-y)^2/(2h)$. For the full equation we must
choose a step long enough to see the effect of transport and
short enough to control the error of this formula.

For $T\ge4$ put $M=1+\sup_{1\le s\le T}\|U(s)\|_\infty$.
If the speed is of order $M$ and
varies on a length $r$, then $UU_x$ has size $M^2/r$ and $U_{xxxx}$
has size $M/r^4$. Balancing these gives $r=M^{-1/3}$ and a time
scale $r^4$. Over the longer interval $2/M$ a particle moving at
speed $M$ travels a fixed distance. This is the interval on which
we compare the true height with an infimum of parabolas.

The comparison error is $o(M)$ as $M\to\infty$, but summing it over
all steps up to time $T$ would lose this gain. We follow a minimizing
path backwards. On each block of steps the excess kinetic energy
over that of the straight path controls the variance of the step
velocities. Comparing mean velocities on blocks of doubling length
then bounds the terminal speed in logarithmically many steps.
The same path, with only its endpoint changed, gives a competitor
at a nearby point. The change in the final travel cost bounds the
height increment without differentiating the comparison error.

The resulting bound on $\int_x^y U$ permits cancellation. Testing
the height equation locally instead gives a bound on $\int U^2$,
with a strict saving over the estimate obtained from $|U|\le M$.
Fourth-order smoothing forces a peak of height comparable to $M$
to have width at least $cM^{-1/3}$ for some fixed $c>0$. On that scale
it would carry more mass than the iterated local estimate allows
(\KSappref{app:mass}).

Khanin, Khmelev and Sobolevskii \cite{kks,kks-hj} estimate the
terminal velocity of action minimizers for a prescribed bounded
potential with bounded spatial gradient. In our problem the source $\KSop H$ is determined by
the evolving height. We need a comparison error on each step
that can be used without differentiating it.

\subsection{From an integral of the speed to an endpoint term}

Let the initial slope of a background have norm at most $R$.
For the primitive equation \eqref{eq:linP}, testing against $P$
gives
\begin{align}
 \frac12\frac{d}{dt}\en P^2
   &=-\en{P_{xx}}^2+\en{P_x}^2-\int_\R UPP_x\,dx \notag\\
   &\le -\tfrac12\en{P_{xx}}^2+
         C(1+\|U\|_\infty^{4/3})\en P^2 .\label{eq:crude}
\end{align}
Here $\en{P_x}^2\le\en P\en{P_{xx}}$ and Young's inequality give
the exponent $4/3$.
For the operator of Theorem~\ref{thm:propagation}, integration yields
\[
 \log\|\mathcal P_U(T,2)\|_{2\to2}
 \le C(T-2)+C\int_2^T\|U(s)\|_\infty^{4/3}\,ds,\qquad T\ge2 .
\]
The estimate follows first on the dense domain by smoothing and
continuity at $2$. With Theorem~\ref{thm:velocity} the right side is
bounded by $C_R T(1+\log T)^{52/3}$, and with the intermediate
power $32$ by $C_R T(1+\log T)^{128/3}$. Both lose uniformity in
the rate. We handle the initial tangent evolution up to time $2$
separately in \eqref{eq:first-tan}.

The equation for $U$ provides the missing information.
The derivative along the flow of the gap above the convex
envelope contains the variance of the contact velocities. In a weighted norm this
term has the favorable sign. Near a steep front we also fit the
velocity by a translated profile, as in Figure~\ref{fig:proof}(b).
Where the gap is small, we change to a frame with smaller relative
speed and use the same argument on a finer scale.

The gain in Proposition~\ref{prop:cost} comes from two distinct
operations. At a fixed scale the multipliers at each internal time
cancel in pairs, as in Figure~\ref{fig:gap}. In passing between scales
the rate inherited from the next scale enters with coefficient one
in \eqref{eq:onelevel}. The resulting increments form a summable
series, so the rate stays bounded as the number of scales grows.
Only the conversion back to the original norm and the two incomplete
time intervals contribute to the endpoint term.

\subsection{Returning to the initial distance}

The result for primitives still has to be transferred to slopes.
On $\R$, an $L^2$ perturbation need not have an $L^2$ primitive.
Section~\ref{sec:recovery} localizes it in space and subtracts
a translated copy. The copy cancels its integral and is far enough
away for its effect on the original interval to be small. This step
is essential to recover the norm on the right of \eqref{eq:stability}.

After localization the primitive norm costs a factor proportional
to the cell length. We can choose that length polynomial in time,
so this factor and the cost of smoothing are absorbed by a fixed
increase of the exponential rate.

%% file: figures/proof.tex
\begin{tikzpicture}[x=1cm,y=1cm,>=Stealth,
  every node/.style={font=\small,inner sep=1.2pt},
  bar/.style={line width=.65pt},sep/.style={black!40,line width=.35pt}]
\draw[sep] (4.82,0)--(4.82,3.48) (9.97,0)--(9.97,3.48);
\node at (2.32,3.24) {\textbf{(a)}\enspace Velocity growth};
\node at (7.40,3.24) {\textbf{(b)}\enspace Local profile};
\node at (12.52,3.24) {\textbf{(c)}\enspace Propagation cost};
\node at (2.32,2.49) {Fastest linear mode};
\node at (2.32,1.94) {$e^{t/4}$};
\draw[sep] (.54,1.48)--(4.10,1.48);
\node at (2.32,1.02) {Nonlinear upper bound};
\node at (2.32,.43) {$C_S(1+\log t)^{13}$};
\begin{scope}[shift={(5.30,0)}]
  \def\vel{(0,2.28) .. controls (.7,2.22) and (1.52,2.94) .. (2.12,1.71)
       .. controls (2.74,.38) and (3.01,1.14) .. (4.2,.94)}
  \def\shock{(0,2.26) .. controls (1.04,2.26) and (1.33,2.34) .. (1.88,1.67)
       .. controls (2.45,.92) and (2.77,.96) .. (4.2,.96)}
  \fill[black!15] \vel -- (4.2,.96)
     .. controls (2.77,.96) and (2.45,.92) .. (1.88,1.67)
     .. controls (1.33,2.34) and (1.04,2.26) .. (0,2.26)--cycle;
  \draw[line width=1pt] \vel;
  \draw[line width=.76pt,dash pattern=on 3pt off 2pt] \shock;
  \node at (1.09,2.74) {$U$};
  \node at (.88,1.89) {$S_\zeta$};
  \draw[->,thin] (2.98,2.26)--(2.00,1.72);
  \node at (3.13,2.54) {discrepancy};
  \node at (2.10,.33) {$Y=\psi(U-S_\zeta)$};
\end{scope}
\begin{scope}[shift={(10.48,0)}]
  \node at (2.04,2.63) {Accumulated cost};
  \foreach \j in {0,...,3}{
    \draw[bar] (\j+.05,1.85)--(\j+.05,2.11)--(\j+.95,2.11)--(\j+.95,1.85);
  }
  \draw[sep] (0,1.77)--(4,1.77);
  \node at (2.04,1.33) {Matched weights};
  \draw[bar] (0,.74)--(0,.91)--(4,.91)--(4,.74);
  \foreach \j in {1,2,3}{\draw[sep] (\j,.84)--(\j,.98);}
  \node at (2.04,.31) {$r_{\mathrm{root}}J+C(1+M^p)$};
\end{scope}
\end{tikzpicture}

%% file: solutions.tex
\section[Global solutions and regularity]{Global solutions and positive-time estimates}\label{sec:solutions}

The following version of Tadmor's existence and regularity theory
\cite[Theorems~2.4 and 2.6]{tadmor} fixes the weak class, the norm
and the time dependence used later. We include the estimates because
the velocity approximation needs constants independent of $\en V$.

\begin{theorem}[Existence, uniqueness and regularity]\label{thm:wellposed}
For every real $V\in H^1$ there is a unique solution of
\eqref{eq:weak}. It is real and satisfies
\[
 \en{v^V(t)}\le e^{t/4}\en{V'}\qquad(t\ge0).
\]
If $V\in H^3$, then $\phi^V\in C([0,T],H^3)$ for each finite $T$,
and the paths agree under restriction. For each $R\ge0$ there is
an $\alpha_R\ge0$ such that every real $V\in H^3$ satisfies
\begin{equation}\label{eq:single}
 N_2(v^V(t))\le \tfrac54 e^{\alpha_Rt}N_2(V')
 \qquad(t\ge0,\ \en{V'}\le R).
\end{equation}
For each $R\ge0$ and finite $T$, the map $V\mapsto\phi^V$ is Lipschitz from
the set of real $V\in H^3$ with $\en{V'}\le R$, equipped with the
$H^3$ norm, into $C([0,T],H^3)$. Its Lipschitz constant depends
only on $T$ and $R$.
\end{theorem}

We solve first for $v=\dx\phi$. This gives a local existence time
depending only on the $L^2$ norm of the initial slope, and allows
arbitrary $L^2$ slopes. We then reconstruct the height. The
finite-time continuity estimate will justify differentiating the
solution along a segment of initial data in Section~\ref{sec:propagation}.

\subsection{The linear estimates}

Let $S(t)=\exp(t\KSop)$ for $t\ge0$. Write $\xi$ for the angular
frequency. With the Fourier transform using $\exp(-2\pi i x\omega)$
one has $\xi=2\pi\omega$. The symbol of $\KSop$ is
\[
 p(\xi)=\xi^2-\xi^4=\tfrac14-(\xi^2-\tfrac12)^2.
\]
Consequently $S(t)$ preserves real functions, is strongly continuous
on each $H^s$, and has operator norm at most $e^{t/4}$ there.
For every integer $j\ge0$ and $t>0$,
\begin{align}
 \|\dx^j S(t)\|_{L^1\to L^2}
      &\le C_j e^{t/2}t^{-j/4-1/8},\label{eq:12}\\
 \|\dx^j S(t)\|_{L^2\to L^2}
      &\le C_j e^{t/2}t^{-j/4}.\label{eq:22}
\end{align}
Indeed $p(\xi)\le\frac12-\xi^4/2$. For the first estimate use
Plancherel, the $L^\infty$ bound on the Fourier transform of an
$L^1$ function, and the change of variables $\zeta=t^{1/4}\xi$
in the squared multiplier integral. For the second take the
supremum of the multiplier instead. On $0<t\le1$ we will also use
\begin{equation}\label{eq:l1kernel}
 \|\dx^j S(t)\|_{L^\infty\to L^\infty}\le C_j t^{-j/4}.
\end{equation}
After the same change of variables the kernel is a rescaling of
the inverse Fourier transform of
$(i\zeta)^j\exp(-\zeta^4+\sqrt t\,\zeta^2)$.
Its $L^1$ norm is uniformly bounded before rescaling, since this
family is bounded in the Schwartz space.

For $a,b\in X_\tau=C([0,\tau],L^2(\R))$, write
\[
 \mathcal B(a,b)(t)=\int_0^t\dx S(t-s)(a(s)b(s))\,ds .
\]
The product is continuous in $L^1$. Taking $j=1$ in \eqref{eq:12}
gives an integrable singularity of order $3/8$, hence
\begin{equation}\label{eq:B}
 \|\mathcal B(a,b)\|_{X_\tau}
     \le C e^{\tau/2}\tau^{5/8}\|a\|_{X_\tau}\|b\|_{X_\tau}.
\end{equation}
Continuity follows by first omitting the part $0<t-s<\varepsilon$,
using strong continuity away from the singularity and then
estimating the omitted part by $O(\varepsilon^{5/8})$. More generally,
the integral maps $X_\tau\times X_\tau$ into $C([0,\tau],H^2)$.
In the norm $N_2$ the two exponents in the kernel bound are $3/8$
and $7/8$, both less than one. In particular,
\begin{equation}\label{eq:BH2}
 N_2(\mathcal B(a,b)(t))\le
 C e^{t/2}(t^{5/8}+t^{1/8})\|a\|_{X_t}\|b\|_{X_t}.
\end{equation}
All integrals here are Bochner integrals in the stated target space.

\subsection{Construction and continuation of the slope}

For $f\in L^2(\R)$, write $v_f$ for the solution with initial slope
$f$. Its mild formulation, with $v=v_f$, is\footnote{The
nonlinearity in \cite[p.~885, (2.1a)]{tadmor} is on the left with
a plus sign. Moving it to the right gives the minus sign in
\eqref{eq:mild}. The integral terms in (2.2) and (2.3) there are
printed with a plus sign.}
\begin{equation}\label{eq:mild}
 v(t)=S(t)f-\mathcal B(v,v)(t).
\end{equation}
For $\tau$ sufficiently small in terms of $\en f$, the right-hand
side is a contraction of the closed ball of radius
$2e^{\tau/4}(1+\en f)$ in $X_\tau$ into itself. Indeed the difference
of the quadratic terms is $\mathcal B(v+w,v-w)$, so both assertions
follow by making the product of twice the ball radius and the constant
in \eqref{eq:B} smaller than $1/2$. The same comparison on subintervals
proves uniqueness among continuous $L^2$ paths without a prescribed
ball. A real initial slope gives a real path by conjugation and
uniqueness.

On any compact subinterval of positive times
\eqref{eq:mild} and \eqref{eq:BH2} give a continuous $H^2$ path.
If the path is continuous in $H^j$ there, $j\ge2$, then $v^2$ is
continuous in $H^j$ by the one-dimensional Sobolev product estimate.
Starting a little earlier and using \eqref{eq:22} for three derivatives
gains another two derivatives, since $\int_0^1 s^{-3/4}\,ds<\infty$.
Iteration gives every finite spatial order on a smaller positive-time
interval. The equation then gives the time derivative in any fixed
lower Sobolev space. This last assertion follows, for instance, by
taking difference quotients in the restarted integral equation, using
the generator on $H^{j+4}$ and continuity of $\dx(v^2)$ in $H^j$.
Thus we may use classical representatives on positive time strips.

For real $v$ the integral of $v\dx(v^2)$ vanishes. One can approximate
$v$ by real Schwartz functions in $H^2$ to justify the cancellation
on the whole line. Integration by parts and completion of the square
give
\begin{equation}\label{eq:energy-id}
 \frac12\frac{d}{dt}\en v^2
  =\en{v_x}^2-\en{v_{xx}}^2
  =\tfrac14\en v^2-\en{v_{xx}+\tfrac12v}^2.
\end{equation}
Integrate from a positive time and pass to zero by continuity in
$L^2$. This yields
\begin{equation}\label{eq:e0}
 \en{v(t)}\le e^{t/4}\en f.
\end{equation}
To reach a prescribed $T$, apply the local existence argument at
each restart with the common bound $e^{T/4}\en f$. The semigroup
law gives the same formula \eqref{eq:mild} across each junction.
There are finitely many steps for each $T$. Uniqueness makes these
paths compatible as $T$ varies. 

For real $f,g$ and finite $T,R\ge0$, the same subdivision gives
\begin{equation}\label{eq:finiteL2}
 \|v_f-v_g\|_{X_T}\le L(T,R)\en{f-g},
 \qquad\en f,\en g\le R,
\end{equation}
where $L(T,R)$ is independent of $f,g$. On a step of length $\tau$,
the nonlinear terms contribute at most half the norm of the path
difference. The linear term contributes at most $e^{\tau/4}$ times
the norm of the difference at the left endpoint. Multiplying the
stepwise bounds proves \eqref{eq:finiteL2}. Here the step size depends on $T$
through $e^{T/4}R$. For the $H^2$ distance between the slopes in
Theorem~\ref{thm:stability}, Section~\ref{sec:recovery} gives a rate
independent of $T$.

\subsection{Reconstruction and uniqueness in the stated solution class}

For $f=V'$ we recover the height from its evolution equation.
This fixes the spatial constant of integration. Define
\begin{equation}\label{eq:height-mild}
 \phi(t)=S(t)V-\int_0^t S(t-s)v(s)^2\,ds .
\end{equation}
The convolution is continuous in $L^2$ by \eqref{eq:12} with $j=0$.
Its spatial derivative in the sense of distributions belongs to
$X_T$ and is precisely $\mathcal B(v,v)$. Hence $\phi\in C([0,T],H^1)$,
$\phi(0)=V$ and $\phi_x=v_{V'}=v^V$.
Testing \eqref{eq:height-mild} against a Schwartz function and using
$S(t)\psi-\psi=\int_0^t S(r)\KSop\psi\,dr$ gives \eqref{eq:weak}.
Fubini's theorem applies because $\sup_{s\le T}\|v(s)^2\|_1$ is finite
and the relevant test functions have uniformly bounded Schwartz
seminorms over the interval.

Conversely, let $\phi$ satisfy \eqref{eq:weak} in the stated class,
and write $v=\phi_x$. For a fixed terminal time $t$ and
$\psi\in\mathcal S(\R)$ use $\psi_s=S(t-s)\psi$ for $0\le s\le t$.
We justify this time-dependent test starting from the fixed tests
in \eqref{eq:weak}. For a partition of $[0,t]$, telescope
$\langle\phi(s),\psi_s\rangle$, changing $\phi$ first and then the
test on each interval. For the first difference apply \eqref{eq:weak}
with the test at the left endpoint. For the second use the integral
of $\dot\psi_s$. The curve $\psi_s$ is $C^1$ in $\mathcal S$, with
$\dot\psi_s=-\KSop\psi_s$ also at the endpoints in the one-sided
sense. Uniform continuity of this curve and of $\phi$ in $H^1$,
together with boundedness of $v^2$ in $L^1$, gives in the limit
\[
 \langle\phi(t),\psi\rangle-\langle V,S(t)\psi\rangle
  =-\int_0^t\langle v(s)^2,S(t-s)\psi\rangle\,ds .
\]
This is \eqref{eq:height-mild} as an $L^2$ identity by density.
Differentiation in space recovers \eqref{eq:mild}. Uniqueness
for the slope and \eqref{eq:height-mild} therefore give uniqueness
for the height in the full class \eqref{eq:weak}.

\subsection{Higher regularity and dependence on the data}

For $V\in H^3$, the homogeneous part of \eqref{eq:mild} belongs
to $C([0,T],H^2)$ even at zero. Equation \eqref{eq:BH2} gives the
same for the integral term. The equivalence
$\|F\|_{H^3}\asymp \en F+N_2(F_x)$ now gives a continuous $H^3$
height. Restriction of \eqref{eq:height-mild} proves compatibility
of the lifts. To see quantitative dependence on the data, apply
\eqref{eq:BH2} to the product $(v_f+v_g)(v_f-v_g)$ and use
\eqref{eq:finiteL2}. For the $L^2$ part of the height difference
the same argument uses \eqref{eq:12} with $j=0$. This proves a
Lipschitz bound on the specified slope ball in the $H^3$ metric
for every fixed $T$.

Finally put $r_0=\en{V'}\le R$ and $N=N_2(V')$. Equations
\eqref{eq:BH2} and \eqref{eq:e0} yield
\[
 N_2(v(t))\le e^{t/4}N+C e^t(t^{5/8}+t^{1/8})r_0^2
 \le \big[e^{t/4}+CR e^t(t^{5/8}+t^{1/8})\big]N .
\]
The bracket is continuous, equals one at zero and grows at most
exponentially for $t\ge1$. On a sufficiently short initial interval
it is bounded by $5/4$. On the complement its logarithm divided
by $t$ is bounded above in terms of $R$. Choosing a nonnegative
$\alpha_R$ above this bound proves \eqref{eq:single}. The prefactor
is the one in \cite[Theorem~2.6]{tadmor}. This proves
Theorem~\ref{thm:wellposed}.

For $H^1$ initial heights the smoothing over a fixed positive
time gives the velocity bound needed to start the next argument.

\begin{corollary}[Uniform bound away from time zero]\label{cor:strip}
For $1\le T<\infty$ and real $V\in H^1$ with $\en{V'}\le R$,
\[
 \sup_{1\le t\le T}\|2\phi^V_x(t)\|_\infty\le E(T,R)<\infty .
\]
In particular $E_R=E(4,R)$ depends only on $R$.
\end{corollary}
\begin{proof}
For $t\ge1$ start \eqref{eq:mild} at $t-1/2$. The linear term maps
$L^2$ into $H^2$ at this fixed lag by \eqref{eq:22}. Use
\eqref{eq:BH2} on the remaining term and \eqref{eq:e0} on the
entire strip. The embedding $H^2(\R)\hookrightarrow L^\infty(\R)$
finishes the proof.
\end{proof}

%% file: polylog.tex
\section{A polylogarithmic bound on the velocity}\label{sec:polylog}

We use the velocity estimate twice. For propagation it suffices
to bound the speed on a time interval for data that come from
heights. We prove this form first. Section~\ref{sec:energy13}
then retains the full one-step comparison error and passes to
arbitrary finite-energy data, giving Theorem~\ref{thm:velocity}.

\begin{proposition}[Pointwise velocity bound for $H^1$ initial heights]\label{prop:window}
For each $R\ge0$ there is a finite $A_R$ such that for every real
$V\in H^1$ with $\en{V'}\le R$,
\begin{equation}\label{eq:window}
 \sup_{x\in\R}|2\dx\phi^V(t,x)|
    \le A_R(1+\log t)^{32}\qquad(t>2).
\end{equation}
\end{proposition}

Only the slope radius appears. On a window ending at $b>2$,
monotonicity gives the single bound $A_R(1+\log b)^{32}$ for all
times in $(2,b]$. The proof will in fact give \eqref{eq:wholecap},
including time $2$.

Fix a real $V\in H^1(\R)$ with
$\en{V'}\le R$, set $H=2\phi^V$ and $U=H_x$, and for $T\ge4$ put
\begin{equation}\label{eq:cap}
 M=1+\sup_{1\le s\le T}\|U(s)\|_\infty .
\end{equation}
Section~\ref{sec:solutions} gives $M<\infty$ and
$\sup_{1\le s\le4}\|U(s)\|_\infty\le E_R$. To prove
Proposition~\ref{prop:window}, we show that
\begin{equation}\label{eq:clock}
      \log(2+MT)\le M^{1/32}
\end{equation}
is impossible when $M$ exceeds a constant depending only on $R$.
Under this assumption the minimizing paths give an $o(M)$ bound
for the oscillation of $H$ on every unit interval at times $2\le t\le T$.
Local energy estimates then give $|U|\le M/4$ on $[4,T]$,
contradicting the definition of $M$ for large $M$.

\subsection{A short comparison with the inviscid equation}

For a Lipschitz function $F$ and $h>0$ write
\[
 (Q_h F)(x)=\inf_{y\in\R}\left\{ F(y)+\frac{(x-y)^2}{2h}\right\}.
\]
The infimum is attained by coercivity. Comparing a minimizer with
$y=x$ shows that $|y-x|\le 2h\operatorname{Lip}(F)$.
Dropping the second and fourth derivatives in the height equation
gives the Hamilton--Jacobi evolution $Q_h$ with Hamiltonian $p^2/2$.
We compare the two evolutions over the time needed to travel a
distance of order one at speed $M$.

\begin{proposition}[Short-time comparison]\label{prop:short-hl}
Suppose $M\ge8$, $T\ge4$, and $|U|\le M$ on $[1,T]\times\R$.
Set $h=2/M$. For $s\ge2$ and $s+h\le T$ one has
\begin{equation}\label{eq:hl}
 \big\|H(s+h)-Q_h H(s)\big\|_\infty\le C M^{7/8},
\end{equation}
where $C$ is absolute.
\end{proposition}

The proof in \KSappref{app:comparison} uses the rescaling
\[
 F(\tau,y)=r^2 H(s+r^4\tau,x_0+ry),\qquad r=M^{-1/3},
\]
which bounds the normalized slope by one. The fourth derivative and
the quadratic term retain their coefficients, while the second
derivative has coefficient $r^2$. The elapsed time in the new
coordinates is $2/r$. \KSappref{app:comparison} then rescales
both variables by $L=1/r$, replacing $F$ by $F(Lt,Lx)/L$.
The comparison on this fixed time interval gives an error bounded in
physical units by
\[
 C r^{-2}\left(\sqrt{(2/r)\log(2+2/r)}+2r^3+r^{-1/2}\right).
\]
This is $O(M^{5/6}\sqrt{\log(2+M)})$ and hence $O(M^{7/8})$.
The derivative estimates require at most $4r^4$ units of time
before $s$, available since $s\ge2$.

\subsection{Discrete minimizing paths and terminal increments}

Adding the error bounds in \eqref{eq:hl} over $n$ steps gives
linear growth in $n$. For height increments we obtain logarithmic
growth by comparing each segment of a minimizing path with a
constant-speed path, as in \cite[Section~2]{kks-hj}. Here each error
is evaluated at a step endpoint. We keep the last error separate
to avoid differentiating it.

\begin{lemma}[Endpoint errors]\label{lem:path}
Fix $h>0$ and $D\ge0$. Let $n\ge1$ be an integer and let $F_0,\ldots,F_n$ be Lipschitz
functions on $\R$ satisfying
\[
 F_{j+1}=Q_h F_j+e_j,\qquad
 \|e_j\|_\infty\le D,\qquad 0\le j<n .
\]
Suppose $F_0$ is differentiable and $|F'_0|\le B$. Then
\begin{align}
 |F_n(y)-F_n(x)|&\le K_n|y-x|+2D,\label{eq:terminal-modulus}\\
 K_n&=B+2(1+\lfloor\log_2 n\rfloor)\sqrt{8D/h}.
 \nonumber
\end{align}
\end{lemma}
\begin{proof}
Fix $x_n=x$. Working backwards, take a minimizer $x_j$ for
$Q_h F_j(x_{j+1})$. Write $w_j=(x_{j+1}-x_j)/h$.
The first-order condition at the initial minimizer $x_0$ gives
$w_0=F'_0(x_0)$.

For $0\le a<b\le n$, put $m=b-a$ and let $\bar w$ be the mean
of the velocities from $w_a$ through $w_{b-1}$. The identity
\[
 F_b(x_b)-F_a(x_a)=
 \sum_{j=a}^{b-1}\left(\tfrac h2 w_j^2+e_j(x_{j+1})\right)
\]
becomes an upper bound when the intermediate points are replaced
by any competitors. Choose $y_j=x_a+(j-a)h\bar w$. Subtraction
gives
\begin{equation}\label{eq:path-variance}
 \frac h2\sum_{j=a}^{b-1}(w_j-\bar w)^2
 \le\sum_{j=a}^{b-1}\big(e_j(y_{j+1})-e_j(x_{j+1})\big)
 \le 2mD .
\end{equation}
The left-hand side is exactly the excess kinetic cost since the
total displacement is fixed.

For each nonempty block $I$ of consecutive indices, write
$\bar w_I=|I|^{-1}\sum_{j\in I}w_j$.
Suppose $I\subseteq J$ and $|J|\le2|I|$.
Cauchy--Schwarz applied to $w_j-\bar w_J$ gives
\[
 |\bar w_I-\bar w_J|^2
 \le \frac{1}{|I|}\sum_{j\in J}|w_j-\bar w_J|^2\le 8D/h .
\]
Starting at the first index, double the prefix length until it reaches
$n$, truncating the last doubling at $n$. Do the same from the last
index with suffixes. Both chains end at the mean over the entire path.
This proves $|w_{n-1}|\le K_n$, including the case $n=1$.

For $G=Q_h F_{n-1}$, the minimizer $x_{n-1}$ chosen at $x$ is an admissible competitor
at $y$. It gives
\[
 G(y)-G(x)\le w_{n-1}(y-x)+\frac{(y-x)^2}{2h}.
\]
The bound on $w_{n-1}$ is uniform in $x$. Divide the segment from
$x$ to $y$ into $k$ equal parts and sum this inequality. The quadratic
remainder is now $(y-x)^2/(2hk)$. Let $k$ tend to infinity and
interchange $x,y$ to obtain $\operatorname{Lip}(G)\le K_n$.
Adding $e_{n-1}$ after subdivision contributes at most $2D$ to
the increment, independently of $k$.
\end{proof}

\subsection{Height increments on a fixed spatial interval}

\begin{lemma}\label{lem:osc}
Under \eqref{eq:cap} and \eqref{eq:clock}, if $M\ge8$, there is
$A=A(R)\ge1$ such that
\begin{equation}\label{eq:osc}
 |H(t,y)-H(t,z)|\le A M^{\,1-1/32}
 \qquad (2\le t\le T,\ |y-z|\le20).
\end{equation}
\end{lemma}
\begin{proof}
Use $h=2/M$ and set $n=\lfloor(t-2)/h\rfloor$, $s_0=t-nh$.
The time $s_0$ lies in $[2,2+h)$ and the starting slope is bounded
by $E_R$. When $n=0$ this already proves the assertion.
Otherwise apply Lemma~\ref{lem:path} to $F_j=H(s_0+jh)$, using
Proposition~\ref{prop:short-hl} with $D=CM^{7/8}$. Since $n\le MT/2$,
\begin{align*}
 \frac{|H(t,y)-H(t,z)|}{M}
 &\le C\left(\frac{E_R}{M}
       +\sqrt{D/M}\,[1+\log(2+MT)]+\frac{D}{M}\right)\\
 &\le C_R\left(M^{-1}+M^{-1/16}M^{1/32}+M^{-1/8}\right)
 \le A M^{-1/32}.
\end{align*}
\end{proof}

The exponent $32$ comes from balancing two powers of $M$.
The factor $\sqrt{D/M}$ is of order $M^{-1/16}$, so the logarithm
in \eqref{eq:clock} can grow like $M^{1/32}$ while the oscillation
in \eqref{eq:osc} divided by $M$ is still $O(M^{-1/32})$.
Section~\ref{sec:energy13} uses a sharper bound on $D$.

\subsection{Local energy and the exclusion of narrow peaks}

The increment bound controls the integral of $U$ over short intervals.
A narrow peak or rapid changes of sign could leave this integral
small. The height equation contains $U^2/2$, so it also gives
control of the local square integral of $U$. The bound $|U|\le M$ alone gives a mass of at most $2M^2$
on an interval of radius one. The first proposition saves a power
$M^\sigma$ over this bound. The second uses that saving to exclude
a peak of height greater than $M/4$.

\begin{proposition}[Local mass from height oscillation]\label{prop:mass}
Let $T\ge4$, $M\ge8$, and $|U|\le M$ on $[1,T]\times\R$.
Let $0<\sigma\le1/32$. Suppose
$|H(t,y)-H(t,z)|\le A M^{1-\sigma}$ for $2\le t\le T$ and
$|y-z|\le20$, with $A\ge1$. Then
\begin{equation}\label{eq:mass}
 \int_{x-1}^{x+1} U(t,y)^2\,dy
       \le C(A) M^{2-\sigma}
       \qquad(3\le t\le T,\ x\in\R).
\end{equation}
\end{proposition}

\begin{proposition}[Local mass to a point value]\label{prop:point}
For every $K>0$ there is $M_0(K)$ with the following property.
Let $4\le b\le T$ and $M\ge M_0(K)$, and suppose $|U|\le M$ on
$[1,T]\times\R$. If
\begin{equation}\label{eq:reentry}
 \int_{z-1}^{z+1} U(s,y)^2\,dy\le (K M^{599/1500})^5
 \quad (b-\tfrac12\le s\le b,\ z\in\R),
\end{equation}
then $|U(b,x)|\le M/4$ for every $x\in\R$.
\end{proposition}

To read \eqref{eq:reentry}, put $\delta_0=1/300$. Its right side is
$K^5 M^{2-\delta_0}$. The fifth power reflects the mass of a velocity
of size $k^3$ on an interval of length $k^{-1}$. Thus a saving
$\sigma\ge\delta_0$ in \eqref{eq:mass} suffices for this step.

\KSappref{app:mass} proves both propositions. Testing the height
equation gives a space-time mass bound. The local velocity balance
carries it to the final time. A compactness argument for the limiting
Burgers equation then improves the bound on successively shorter
intervals until smoothing rules out further concentration. Uniformity
in $z$ allows us to recenter at every step. Lemma~\ref{b:contraction}
gives a threshold $M_0(K)$ independent of the solution and of $b$.
For the first application, $\sigma=1/32$ in \eqref{eq:mass} suffices because
\[
 2-\tfrac1{32}<5\cdot\tfrac{599}{1500}=2-\tfrac1{300}.
\]

\subsection{The window estimate for propagation}

\begin{proof}[Proof of Proposition~\ref{prop:window}]
Choose $A=A(R)$ as in Lemma~\ref{lem:osc}, then take
$K=\max(1,C(A)^{1/5})$. Suppose that \eqref{eq:clock} holds and
$M\ge\max(8,4E_R,M_0(K))$. Proposition~\ref{prop:mass} gives
\eqref{eq:reentry} for every $4\le b\le T$, since $b-1/2\ge3$.
Proposition~\ref{prop:point} gives the bound $M/4$ on $[4,T]$.
On $[1,4]$ it follows from the choice of $M$. Thus $M\le1+M/4$,
which contradicts $M\ge8$.

Consequently, above a threshold depending only on $R$,
\[
 M^{1/32}<\log(2+MT)\le\log M+\log(2+T).
\]
Increase the threshold by an absolute constant so that
$\log M\le M^{1/32}/2$ above it. In both ranges of $M$ we obtain
\begin{equation}\label{eq:wholecap}
 1+\sup_{1\le s\le T}\|U(s)\|_\infty
 \le C_R(1+\log(2+T))^{32}\qquad(T\ge4).
\end{equation}
For $t>2$, take $T=\max(4,t)$. Since $2+T\le3t$, increasing the
constant gives \eqref{eq:window}.
\end{proof}

\subsection{The sharper comparison for finite-energy velocities}\label{sec:energy13}

The exponent $13$ comes from balancing the one-step error against
the number of comparisons along the path. After normalization, the
square root of the error contributes a factor $M^{-1/12}$ up to a
logarithm. Allowing the path argument a factor $M^{1/13}$ leaves a
power saving large enough for \eqref{eq:reentry}. The constants
depend on the slope norm alone, which will allow passage to $L^2$
velocity data by density.

\begin{proof}[Proof of Theorem~\ref{thm:velocity}]
First assume $U_0=2V'$ for a real $V\in H^1$ with $\en{V'}\le R$. We retain the full
error estimate in \eqref{a:all-ages} throughout the path argument.

\paragraph{The path estimate.}
With $M$ as in \eqref{eq:cap}, suppose $M\ge8$ and
\begin{equation}\label{eq:clock13}
 \log(2+MT)\le M^{1/13}.
\end{equation}
At $h=2/M$, the comparison \eqref{a:all-ages} gives the error
$D=C M^{5/6}\sqrt{\log(2+M)}$ on every step starting at or after
time $2$. For $2\le t\le T$ use $n=\lfloor(t-2)/h\rfloor$ steps
starting at $t-nh$. As in Lemma~\ref{lem:osc}, the initial slope is
bounded by $E_R$. For $n\ge1$ the path term from
Lemma~\ref{lem:path}, after division by $M$, is bounded by
\begin{align*}
 \sqrt{D/M}\,[1+\log(2+MT)]
 &\le C M^{-1/12+1/13}(\log(2+M))^{1/4}\\
 &= C M^{-1/156}(\log(2+M))^{1/4}
 \le C' M^{-1/200}.
\end{align*}
The last inequality uses $1/156>1/200$. The remaining terms
$E_R/M$ and $D/M$ are also at most $C_R M^{-1/200}$.
For $n=0$ the initial slope bound suffices. Hence, with
$\sigma=1/200$,
\begin{equation}\label{eq:osc13}
 |H(t,y)-H(t,z)|\le C_R M^{1-\sigma}
 \qquad(2\le t\le T,\ |y-z|\le20).
\end{equation}

\paragraph{The local mass estimate.}
Proposition~\ref{prop:mass} now applies to \eqref{eq:osc13} with
$\sigma=1/200$. The same local energy proof covers both exponents,
since the derivative terms cost at most $CM^{5/3}$ in both cases.
The essential inequality is
\[
 2-\tfrac{1}{200}<2-\tfrac1{300}=5\cdot\tfrac{599}{1500}.
\]
In particular \eqref{eq:reentry} holds with a single $K=K(R)$
for every $4\le b\le T$. Once $M\ge\max(8,4E_R,M_0(K))$,
Proposition~\ref{prop:point} on $[4,T]$ and the bound $E_R$ on
$[1,4]$ give $M\le1+M/4$, a contradiction. Above this threshold
\eqref{eq:clock13} must fail. Therefore
\[
 M^{1/13}<\log(2+MT)\le\log M+\log(2+T).
\]
Absorbing $\log M$ for large $M$ and enlarging the constant for
bounded $M$ yields $M\le C_R(1+\log(2+T))^{13}$.
For $t>2$, taking $T=\max(4,t)$ and using $2+T\le3t$ gives
the desired bound for height data.

\paragraph{Passage to the full energy space.}
The radius of the approximating slopes must stay bounded. The
primitive itself may be large at low frequency and will play no
part in the limiting estimate.
Let $U_0\in L^2(\R)$ be real with $\en{U_0}\le S$ and put $f=U_0/2$.
The substitution $U=2v$ takes \eqref{eq:mild} with initial slope $f$
to the mild velocity equation with initial value $U_0$. Thus
$U=2v_f$ is its unique solution by Section~\ref{sec:solutions}.
To approximate $f$ by derivatives of real $H^1$ functions, remove
a neighborhood of zero in angular frequency. For $n\ge1$ set
\[
 \widehat f_n(\xi)=\KSind_{\{|\xi|\ge 1/n\}}\widehat f(\xi),
 \qquad
 \widehat V_n(\xi)=\frac{\widehat f_n(\xi)}{i\xi}
 \quad(\xi\ne0),\qquad \widehat V_n(0)=0.
\]
Both transforms have conjugate symmetry. Since $|\widehat V_n|\le
n|\widehat f_n|$, each $V_n$ is real and belongs to $H^1$, with
$V_n'=f_n$. Plancherel and dominated convergence give
$\en{f_n}\le\en f\le S/2$ and $f_n\to f$ in $L^2$.

Fix $t>2$ and write $U_n=2v_{f_n}$. Applying the estimate above
to each initial height $V_n$ with $R=S/2$ gives
$\|U_n(t)\|_\infty\le B_t:=C_S(1+\log t)^{13}$ for all $n$.
Writing $a_+=\max\{a,0\}$, we have
$(|U(t)|-B_t)_+\le |U(t)-U_n(t)|$ almost everywhere. Hence
\eqref{eq:finiteL2} gives
\[
 \en{(|U(t)|-B_t)_+}\le\en{U(t)-U_n(t)}
 \le 2L(t,S/2)\en{f-f_n}\longrightarrow0 .
\]
Thus $\|U(t)\|_\infty\le B_t$. Taking the limit for each fixed
$t$ allows the exceptional set in space to depend on $t$.
The same $C_S$ works for every $t>2$ and every datum in the ball,
proving \eqref{eq:energy13}.
\end{proof}

%% file: propagation.tex
\section[Multiscale propagation]{Multiscale weighted energy estimates}\label{sec:propagation}

Our target is the logarithmic bound $r_{\mathrm{root}}J+C(1+M^p)$
on an interval of length $J$ with maximum speed at most $M$.
The coefficient of $J$ must be independent of $M$. For this reason
we first work on a clamped interval and estimate the evolution in
a norm that varies with the background. We remove the weight only
after composing all complete time intervals. Lemma~\ref{d:line}
then passes the bound to the line.

\subsection{What changes at a restart}\label{sec:restart}

In the short-time comparison of \cite[p.~888]{tadmor}, the
admissible step length depends on the sum of the two slope norms.
Write $\rho=\en{V'}+\en{W'}$. Replacing this sum at time $s$ by
$e^{s/4}\rho$ gives the comparison factor $e^{h/4}/(1-q)$ on a step of length
$h$, where $q=2\rho e^{(s+h)/4}h^{1/8}<1$. Shortening the step
reduces $q$ but increases the number of factors. The calculation
in Section~\ref{d:restart} shows that
for $\rho>0$ their product is at least
$\exp\{T/4+\rho^8(e^{2T}-1)\}$ on every admissible partition of
$[0,T]$. We therefore keep the evolution of the transport velocity
in the comparison.

\subsection{From two solutions to a linearized equation}

Fix $V,W$ as in Theorem~\ref{thm:stability}. For $0\le\lambda\le1$ set $A_\lambda=(1-\lambda)W+\lambda V$,
$v_\lambda=v^{A_\lambda}$, $f=V'-W'$ and $U=2v_\lambda$. On each
fixed time interval the derivative $z=\partial_\lambda v_\lambda$
is the solution of
\begin{equation}\label{eq:tan}
 z(t)=S(t)f-\int_0^t\dx S(t-s)\big(U(s)z(s)\big)\,ds.
\end{equation}
To prove differentiability in $H^2$, take $\varepsilon\ne0$ with $\lambda,\lambda+\varepsilon\in[0,1]$ and put
$w_\varepsilon=(v_{\lambda+\varepsilon}-v_\lambda)/\varepsilon$.
Equation \eqref{eq:finiteL2} bounds $w_\varepsilon$ in $X_T$ by
$L(T,R)\en f$. The same contraction argument as in
\eqref{eq:B}, with one factor now prescribed, constructs $z$ and
gives a bounded inverse for $I+\mathcal B(U,\cdot)$ on $X_T$.
For this last assertion solve first on a short interval and include
the already known part of the integral in the forcing on each
successive interval. The number of intervals is finite for fixed
$T$. Expanding the square gives the exact equation
\[
 (I+\mathcal B(U,\cdot))(w_\varepsilon-z)
   =-\varepsilon\mathcal B(w_\varepsilon,w_\varepsilon).
\]
The right-hand side tends to zero in $X_T$. Applying \eqref{eq:BH2}
to both bilinear terms in the difference equation now gives
$w_\varepsilon\to z$ in $C([0,T],H^2)$.
At the endpoints of the segment the derivatives are one-sided.
For later use the same linear construction for arbitrary real
$f\in L^2$ gives
\begin{equation}\label{eq:first-tan}
 \sup_{0\le s\le2}\en{z(s)}\le L_R\en f .
\end{equation}
The bound is uniform in $\lambda$ by convexity of the slope ball
and \eqref{eq:e0}.

\subsection{The primitive and its domain}

To prove Theorem~\ref{thm:propagation}, now fix any of its $H^1$
background heights $V$, and put $U=2\phi_x^V$. On $[2,T]$ solve
\[
 P(t)=S(t-2)P_0-\int_2^t S(t-s)\big(U(s)P_x(s)\big)\,ds .
\]
The bound of Corollary~\ref{cor:strip} and \eqref{eq:22} give
a contraction on $C_tH^1$ on short intervals, since the kernel
is bounded there by $C(1+(t-s)^{-1/4})$. Iteration gives a unique
real path on each finite interval. Testing against Schwartz functions
gives the weak identity. Conversely, testing with the backward
semigroup as in Section~\ref{sec:solutions} recovers this formula.
Differentiation in distributions gives \eqref{eq:tan} restarted at
$2$ with datum $\dx P_0$. We postpone the choice of $P_0$ until
Section~\ref{sec:recovery}, since $\en{P_0}$ cannot be estimated
by $\en{\dx P_0}$ on the line.

For a fixed bounded interval $I$, let $S_I(b,a)$ be the forward
evolution of \eqref{eq:linP} on real $L^2(I)$ with clamped conditions
$P=P_x=0$ at both ends. The test space is $H^2_0(I)$.
\KSappref{app:windows} also constructs the evolutions on the
moving subintervals needed in the proof.

\subsection{A weight determined by the height}

To offset the growth in \eqref{eq:crude} we seek a weight that
decreases along the flow. For $h>0$ let $F=H+x^2/(2h)$ and write
$F^{**}$ for its lower convex envelope in $x$ at a fixed time.
Write $\Delta=F-F^{**}$. On an open component $(l,r)$ where
$\Delta>0$, the envelope is affine. If
$e=\KSop H$ and $e_c$ is its linear interpolant at the two contact
points, then almost everywhere in space-time
\begin{equation}\label{eq:material}
 (\partial_t+U\dx)\Delta
  = e-e_c+\frac{(x-l)(r-x)}{2h^2}+\tfrac12|\Delta_x|^2 .
\end{equation}
On the contact set put $e_c=e$ and set the geometric term to zero.
The derivation, including the use of measurable contacts, is
given in \KSappref{app:geometry}. The sign in \eqref{eq:material}
has a simple interpretation. The two velocities at the feet have
difference $(r-l)/h$. Their variance with weights
$(r-x)/(r-l)$ and $(x-l)/(r-l)$ is $(x-l)(r-x)/h^2$.

\begin{figure}[htb]
\centering
\input{figures/weights}
\caption{Schematic geometry and exact matching identity.
In (a) $F^{**}$ is the chord between contacts $l,r$ on the gap
component and $\Delta=F-F^{**}$. In (b)
$B_i=\tfrac12\sum_{j=0}^i\theta_j\Delta_j$ in physical coordinates.
Both pieces use the same protected layers at $b$ and the same
intermediate space.}
\label{fig:gap}
\end{figure}
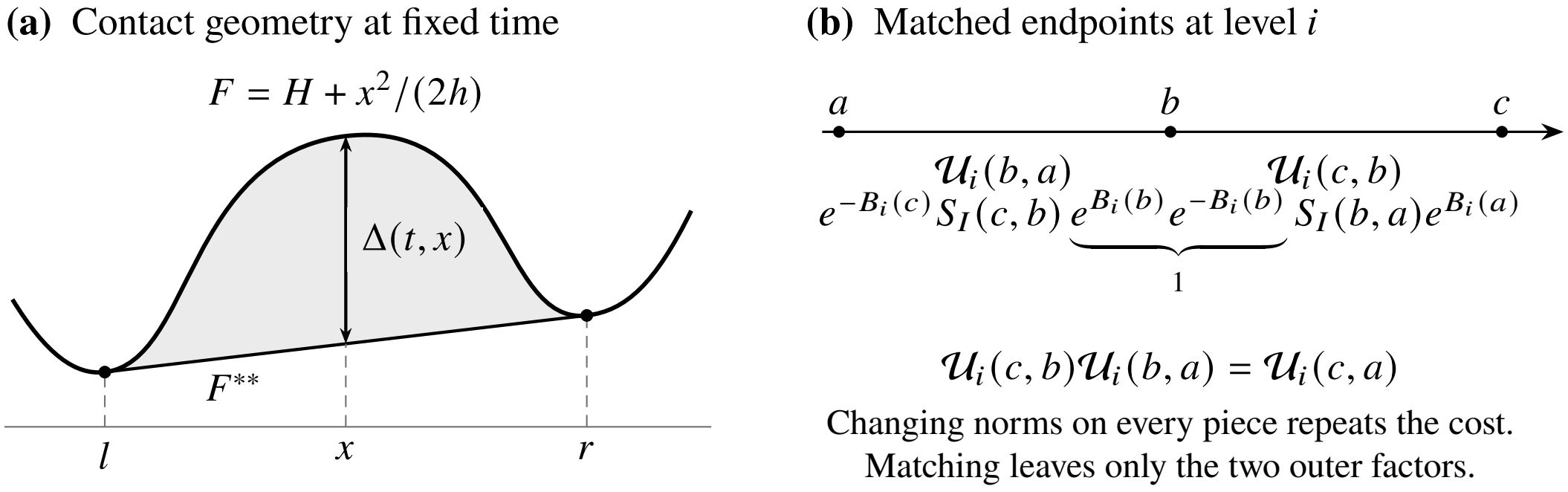

With $Z=e^{-\theta\Delta/2}P$ and $\theta>0$, the part of the
derivative of $\en Z^2/2$ coming from the material derivative of
the weight includes
\[
  -\frac{\theta}{2}\int_l^r
       \frac{(x-l)(r-x)}{2h^2}|Z|^2\,dx .
\]
On moving intervals where the gap stays large we must bound
the source errors, the variation of the weight in the fourth-order
form and the coefficient $U_x$ to exploit this dissipation.
Small gaps call for a different estimate.

\subsection{The two local alternatives}

At each scale we either control the growth directly or find a
moving frame in which the speed bound decreases. Let $V_i$ bound
the relative speed in the current frame. For a large gap the
geometric term in \eqref{c:gain} gives dissipation of order
$V_i^{4/3-\alpha-2\kappa}$. To absorb the source error of order
$V_i^{4/3-2\alpha}$ we need $\alpha>2\kappa$.
For a small gap, \eqref{d:shallow} gives a relative speed at most
$V_i^{1-\kappa/1000}$. We allow $V_{i+1}=V_i^{1-g}$ with
$g=\kappa/2000$. For sufficiently large $V_i$, the condition
$gd>4+\kappa$ ensures that the next interval and the past it requires fit inside the region of improved
control \eqref{d:newroom}. The envelope parameter $h_i$, weight
coefficient $\theta_i$ and propagation time $H_i$ are linked by
\begin{equation}
 h_i=V_i^d,\qquad
 \theta_i=V_i^{-2/3-\alpha},\qquad H_i=c_t V_i^{d-\kappa}.
\end{equation}
Here $c_t$ is independent of the scale and the starting time.
We use the fixed values in \eqref{eq:parameters} throughout.
\KSappref{app:windows} checks the scale separation and the
decay needed to sum the rates.

The pointwise bound on $U_x$ has order $V_i^{4/3}$, exceeding the
geometric gain. For large gaps we therefore use the shape of
the velocity near a compressive front. The reference profile is
an odd solution of
\[
 \Phi^{(4)}+\Phi\Phi'=0,\qquad
 \Phi(-\infty)=1,\qquad\Phi(+\infty)=-1 .
\]
A local comparison function is $S_*=m+a\Phi(k(x-\zeta))$,
$k^3=a>0$. With the parameters held fixed in the frame of speed
$m$, one has
\[
 -S_*^{(4)}-S_*''-(S_*-m)S_*'=-S_*'' .
\]
The second derivative remains as a residual. To locate the front,
we translate the profile to minimize $\|\psi(U-S_\zeta)\|_2$ for a
local cutoff $\psi$. The position of the minimizing translate matters
because a small displacement of a steep front can give a large
error at a fixed point.

Two estimates for the same $\Phi$ enter here. For the nonlinear
fit, the quadratic form in \eqref{c:rank} satisfies
\[
 Q(f):=\en{f''}^2+\tfrac12\int\Phi'f^2+
       \tfrac14\left(\int\Phi'f\right)^2
 \ge c_{\rm fit}\en{f''}^2
\]
for real compactly supported $C^2$ functions, with $c_{\rm fit}>0$.
Stationarity under translation controls the last square
up to a cutoff error. Applied in rescaled coordinates to the
discrepancy $Y=\psi(U-S_\zeta)$, the estimate controls its curvature.
The lower-order terms use half this bound, leaving
$(c_{\rm fit}/2)\en{Y''}^2$ in the active phase estimate
\eqref{c:active}. The transport and parameter errors are estimated
along moving paths. The second estimate, \eqref{c:margin}, controls
the linear perturbation at the fitted profile. \KSappref{app:geometry}
combines them in Lemma~\ref{c:deep} on intervals where the gap
stays large, called deep intervals.

If the gap is small at the terminal point of a comparison, a
supporting slope selects a new frame. The relative speed is then
bounded by $V_{i+1}=V_i^{1-g}$ throughout the region needed at the
next scale. We keep all earlier weights when changing frames and
restricting to a smaller spatial interval. This lets us transfer
a rate from one scale to the next with an additive error.
\KSappref{app:windows} proves the transfer for the intersected
intervals with clamped boundary conditions.

\subsection{Matching the norms and summing the rates}

On a level $i$ interval let $B_i=\sum_{j=0}^i\theta_j\Delta_j/2$,
using the gaps of all inherited frames in physical coordinates.
The weighted evolution $e^{-B_i(b)}S_I(b,a)e^{B_i(a)}$ in
\eqref{d:flow} is measured from $L^2(I(a))$ to $L^2(I(b))$.
When consecutive pieces carry the same weight at their common time,
the two middle multipliers cancel exactly (Figure~\ref{fig:gap}).
The next scale can therefore be used over many consecutive pieces
with a single cost of removing its extra weight.

We estimate the evolution at scale $i$ from the bounds at scale
$i+1$ and on deep intervals at scale $i$. For $V_i,V_{i+1}$ large
enough let $r_{\mathrm{in}}$ bound both rates on complete intervals
at the respective scales. By Proposition~\ref{d:step} in
\KSappref{app:windows}, the weighted evolution $\mathcal U_i$
over a complete interval satisfies
\begin{align}
 \|\mathcal U_i\|&\le \exp\{r_{\mathrm{in}}H_i+F_i\},\label{eq:onelevel}\\
 F_i&=\log(9+432\cdot192 K_0)
     +\tfrac14V_{i+1}^{\,d+4/3-\alpha}
     +q_0 V_i^{4/3}H_{i+1} .\nonumber
\end{align}
The constants $c_t>0$, $K_0,q_0\ge0$ and the lower threshold $m_0>1$
come from the local estimates. They are fixed before $V_0$ is chosen.
The three terms bound respectively the cost of summing spatial
blocks, removing the next weight once, and evolving for a last
interval shorter than $H_{i+1}$. Since the coefficient of
$r_{\mathrm{in}}H_i$ is one, it suffices to sum the increments
$F_i/H_i$ uniformly in the number of scales.

Choose $m_*\ge m_0^{1/(1-g)}$, increasing it as necessary for the
deep-region estimates. Stop at the first $N$ for which $V_N<m_*$.
Such an $N$ exists because $\log V_i=(1-g)^i\log V_0$.
Whenever $i<N$, both $V_i$ and $V_{i+1}$ are at least $m_0$.
The terminal bound at bounded amplitude and the deep-region bound
give a common base rate $r_*\ge1$. Dividing the three summands in
$F_i$ by $H_i$ gives a bound
\begin{align*}
  F_i/H_i&\le C V_i^{-\varepsilon},\\
  \varepsilon&=\min\{d-\kappa,\ 
     gd-\kappa-(1-g)(4/3-\alpha),\
     g(d-\kappa)-4/3\}>0.
\end{align*}
For the sign of each exponent see \eqref{eq:parameters}. Counting back
from the last step gives $V_{N-1-j}\ge m_*^{(1-g)^{-j}}$ and
$(1-g)^{-j}\ge1+jg$. Hence the increments are bounded by a
geometric series. Iterating \eqref{eq:onelevel} gives the rate
\begin{equation}\label{eq:rroot}
 r_{\mathrm{root}}=r_*+C\frac{m_*^{-\varepsilon}}{1-m_*^{-\varepsilon g}} .
\end{equation}
This rate is independent of $V_0$ and $N$.

\subsection{A bound on a finite interval under a velocity cap}

\begin{proposition}[Endpoint contribution]\label{prop:cost}
There are absolute constants $m>1$, $C>0$ and $r_{\mathrm{root}}$
as in \eqref{eq:rroot} such that the following holds.
Let $V\in H^1(\R)$ be real and $U=2\phi_x^V$. Take
$a=2+\delta$, $0<\delta\le1$, $J\ge0$ and $M\ge m$ with
$|U|\le M$ on $[a,a+J]\times\R$. For all sufficiently large
integers $L$, with $I=(-3L,3L)$,
\begin{equation}\label{eq:once}
 \log\|S_I(a+J,a)\|_{L^2(I)\to L^2(I)}
 \le r_{\mathrm{root}}J+C(1+M^p),\qquad p=d+10/3 .
\end{equation}
The constants are independent of the subdivision, the number of
levels, $M$, $J$, $L$, $\delta$ and the background.
\end{proposition}

\begin{proof}
Choose $m$ to dominate the fixed thresholds in \KSapprefs{app:geometry}{app:windows}. Set $V_0=M$.
Reserve the first $M^d+4$ time units for the past in
\eqref{d:room}, or use the entire interval if shorter.
Fill the remaining time with complete intervals of length
$H_0=c_t M^{d-\kappa}$ and one last fragment of length less than
$H_0$. The stationary outer layer in \KSappref{app:windows}
can use an observation rectangle extending beyond both walls,
since the cap holds everywhere in space.

On the complete intervals matching gives a total logarithmic
cost at most $r_{\mathrm{root}}J$ in the weighted norm. By
\eqref{c:chord}, $0\le\Delta_0\le M^{d+2}/2$.
Thus the initial multiplier $e^{-B_0}$ is contractive, and
removal of the weight at the other end costs at most
$M^{d+4/3-\alpha}/4$ in the logarithm. On the two unweighted
fragments, \eqref{eq:crude} holds by the clamped traces, so their
combined cost is at most
\[
 C(1+M^{4/3})(M^d+4+c_t M^{d-\kappa}).
\]
If there is no complete interval this last bound covers the whole
evolution. The stated power dominates all contributions for $M\ge m$.
The resulting endpoint cost is uniform in the number of
subintervals and the stopping index, even when the subdivision
depends on $M$ and $L$.
\end{proof}

\subsection{Which growth bounds suffice?}

The exponent $p=d+10/3$ in \eqref{eq:once} is large. Its size
matters for algebraic growth of the speed. For a polylogarithmic
bound, every fixed $p$ gives $(1+\log T)^{13p}=o(T)$ and likewise
with $32p$ in place of $13p$. The latter is the bound used below.

\begin{corollary}[A sufficient condition for KS backgrounds]\label{cor:cap}
Consider any family of real $H^1$ initial heights and their KS
velocities $U=2\phi_x^V$. Suppose that for some common $D<\infty$,
every member satisfies
\begin{equation}\label{eq:capcriterion}
 M_U(s)=\max\left\{m,\sup_{2\le t\le 2+s}\|U(t)\|_\infty\right\},
 \qquad M_U(s)^p\le D(1+s)\quad(s\ge0)
\end{equation}
with $m,p$ from Proposition~\ref{prop:cost}.
Then \eqref{eq:primitive} holds throughout this family with
constants depending only on $D$ and the absolute constants.
In particular a common bound $M_U(s)\le K(1+s)^\xi$ with
$\xi\ge0$ and $\xi p\le1$ suffices.
\end{corollary}
\begin{proof}
For $s=\delta+J$ use $M=M_U(s)$ in \eqref{eq:once}. Its right side
is at most
\[
 C(1+D)+(r_{\mathrm{root}}+CD)s .
\]
Apply Lemma~\ref{d:line} with these same constants, first for each
fixed slab and then at the trace. This gives the prefactor
$e^{C(1+D)}$ and rate $r_{\mathrm{root}}+CD$.
For the power bound take $D=K^p$.
\end{proof}

\begin{proof}[Proof of Theorem~\ref{thm:propagation}]
For $\en{V'}\le R$, \eqref{eq:wholecap} with
$T=\max(4,2+s)$ gives $M_U(s)\le C_R(1+\log(2+s))^{32}$ after
enlarging $C_R$. Every fixed power of $1+\log(2+s)$ is $o(s)$
as $s\to\infty$ and bounded on compact intervals. Hence
\eqref{eq:capcriterion} holds with a common $D_R$. Apply
Corollary~\ref{cor:cap}.
\end{proof}

%% file: figures/weights.tex
\begin{tikzpicture}[x=1cm,y=1cm,>=Stealth,every node/.style={font=\small}]
\node[anchor=west] at (0,4.3) {\textbf{(a)}\enspace Contact geometry at fixed time};
\node[anchor=west] at (7.12,4.3) {\textbf{(b)}\enspace Matched endpoints at level $i$};
\begin{scope}[shift={(.3,.33)},x=.715cm,y=.84cm]
 \fill[.!8] (1,1.05) .. controls (2.1,1.16) and (2.0,3.35) .. (4,3.55)
 .. controls (6,3.75) and (5.9,1.54) .. (7,1.65) -- cycle;
 \draw[.,line width=1.1pt] (-.15,1.82) .. controls (.27,1.24) and (.63,1.013) .. (1,1.05)
 .. controls (2.1,1.16) and (2.0,3.35) .. (4,3.55)
 .. controls (6,3.75) and (5.9,1.54) .. (7,1.65)
 .. controls (7.48,1.698) and (7.85,1.98) .. (8.3,2.76);
 \draw[.,thick] (1,1.05) -- (7,1.65);
 \draw[thin,.!55] (-.25,.47)--(8.55,.47);
 \foreach \x/\y/\nam in {1/1.05/l,4/1.35/x,7/1.65/r}{
  \draw[.!55,densely dashed] (\x,.47)--(\x,\y);
  \node[below] at (\x,.47) {$\nam$};
 }
 \fill[.] (1,1.05) circle (1.6pt) (7,1.65) circle (1.6pt);
 \draw[.,{Stealth[length=4pt]}-{Stealth[length=4pt]},thick]
   (4,1.35)--node[right,fill=.!8] {$\Delta(t,x)$} (4,3.55);
 \node[above,text=.] at (4,3.64) {$F=H+x^2/(2h)$};
 \node[below,text=.] at (2.6,1.2) {$F^{**}$};
\end{scope}
\begin{scope}[shift={(7.4,0)}]
\draw[->,semithick] (0,3.35)--(6.6,3.35);
\foreach \xx/\lab in {.15/a,3.1/b,6.05/c}{
 \fill (\xx,3.35) circle(1.5pt);
 \node[above] at (\xx,3.37) {$\lab$};
}
\node[below] at (1.62,3.28) {$\mathcal U_i(b,a)$};
\node[below] at (4.57,3.28) {$\mathcal U_i(c,b)$};
\node at (3.1,2.37) {$e^{-B_i(c)}S_I(c,b)
 \underbrace{e^{B_i(b)}e^{-B_i(b)}}_{1}S_I(b,a)e^{B_i(a)}$};
\node[align=center] at (3.1,1.24)
 {$\mathcal U_i(c,b)\mathcal U_i(b,a)=\mathcal U_i(c,a)$};
\node[align=center,font=\footnotesize] at (3.1,.54)
 {Changing norms on every piece repeats the cost.\\Matching leaves only the two outer factors.};
\end{scope}
\end{tikzpicture}

%% file: stability.tex
\section[All-time slope stability]{All-time stability of two nonlinear slopes}
\label{sec:recovery}

Theorem~\ref{thm:propagation} estimates a primitive, whereas
Theorem~\ref{thm:stability} measures the initial difference in
slopes. We bridge the two norms by localizing the tangent data at
time $2$, canceling their mean, and smoothing over two short
intervals at the final time. The initial interval is covered by
\eqref{eq:first-tan}. The mean value inequality then compares the
endpoints of the segment $A_\lambda$.

\subsection{Recovering a slope without a low-frequency assumption}
At fixed $\en{z(2)}$ even a square-integrable primitive can
have arbitrarily large norm. We localize the data and subtract
a distant translate to make the integral zero. The difference
has a controlled primitive to which Theorem~\ref{thm:propagation}
applies. An off-diagonal estimate bounds the effect of the
translate on the original cell.

Fix $t\ge4$ and put
\[
 k=\big(1+\sup_{2\le s\le t}\|U(s)\|_\infty\big)^{1/3},
 \qquad \ell=\epsilon k^{-4},
\]
where $0<\epsilon<1/4$ is an absolute constant. Denote the conservative
evolution in \eqref{eq:tan} by $E(s,a)$ for $2\le a\le s\le t$.
On every interval $[a,a+\ell]\subset[2,t]$ we have
\begin{equation}\label{eq:lags}
 \en{P_x(a+\ell)}\le C k\en{P(a)},\qquad
 N_2(E(a+\ell,a)u)\le C k^2\en u .
\end{equation}
Indeed, by \eqref{eq:22}, the supremum $D$ of
$\tau^{1/4}\en{P_x(a+\tau)}$ for $0<\tau\le\ell$ satisfies
\[
 D\le C\en{P(a)}
 + Ck^3D\sup_{\tau\le\ell}
 \tau^{1/4}\int_0^\tau(\tau-s)^{-1/4}s^{-1/4}\,ds
 \le C\en{P(a)}+C\epsilon^{3/4}D .
\]
For the conservative equation the unweighted $L^2$ supremum satisfies
the same inequality with initial norm $\en u$ and the integral
$\int_0^\tau(\tau-s)^{-1/4}\,ds$ in place of the weighted integral.
Choose $\epsilon$ to absorb both terms. Applying two more derivatives
to the conservative integral equation at $\ell$ now costs at most
$C(\ell^{-1/2}+k^3\ell^{1/4})\en u$, as asserted.

\subsection{Localization and cancellation of the mean}

Partition the line into cells $I_j=[jL,(j+1)L)$, $j\in\mathbb Z$,
and let $\chi_j$ be the corresponding indicators. For $|i-j|\ge2$,
\begin{equation}\label{eq:far}
 \|\chi_i E(s,2)\chi_j\|_{2\to2}
 \le \exp\{C_0 k^4(s-2)-kL(|i-j|-1)\}.
\end{equation}
To see this take a bounded smooth $\omega$ equal, up to a constant,
to $k\,\KSsgn(i-j)x$ on the convex hull of the two cells,
with $|\omega'|\le Ck$ and $|\omega''|\le Ck^2$. One can cut off
its derivative outside the hull over intervals of length one.
Write $w=e^\omega z$ and $D_\pm=\dx\pm\omega'$. Testing the equation
against $e^{2\omega}z$ gives
\[
 \frac12\frac{d}{ds}\en w^2
 =-\int D_-^2w\,D_+^2w
      +\int D_-w\,D_+w+\int Uw\,D_+w
 \le -\tfrac12\en{w''}^2+C_0 k^4\en w^2 .
\]
Indeed, the first product differs from $(w'')^2$ by terms bounded
in integral by $\frac14\en{w''}^2+C(k^2\en{w'}^2+k^4\en w^2)$.
The other two products obey the latter bound without the first
summand. Use $\en{w'}^2\le\en w\en{w''}$ and Young's inequality.
These tests can first be made at positive elapsed times and then
extended to the initial trace by $L^2$ continuity, since the weight
is bounded for each fixed pair of cells. Comparing its values on
the two cells proves \eqref{eq:far}.

Choose $L=24+2C_0 k^4(t-2)$. At $s=t-\ell$ the right side of
\eqref{eq:far} is at most $e^{-L(|i-j|-1)/2}$.
Thus distant cells already have a summable bound. For the three
nearby cells put $u_j=\chi_j u$ and set
\[
 P_j(2,x)=\int_{x-8L}^{x}u_j(y)\,dy .
\]
This is a compactly supported $H^1$ function of norm at most
$8L\en{u_j}$ in $L^2$. Its derivative is $u_j-u_j(\cdot-8L)$.
The translated term is supported in $I_{j+8}$, far from all three
cells with $|i-j|\le1$. Propagate $P_j$ to $t-2\ell$ by
\eqref{eq:primitive} and use the first bound in \eqref{eq:lags}
on the next interval. By uniqueness for the differentiated equation
and \eqref{eq:far} applied to the translated term,
\[
 \en{\chi_i E(t-\ell,2)u_j}
 \le (1+C k L b_R e^{\gamma_R t})\en{u_j}
 \qquad (|i-j|\le1).
\]
The bounds depend only on $i-j$ and have sum at most
$C(1+kL b_R e^{\gamma_Rt})$. Young's convolution inequality on
$\ell^2(\mathbb Z)$ gives the same operator bound on $L^2(\R)$,
first for data in finitely many cells and then by density.
Using the last interval for the second bound in \eqref{eq:lags}
and \eqref{eq:first-tan} at the initial end, we have proved
\begin{equation}\label{eq:endtan}
 N_2(z(t))\le C k^2(1+kL b_R e^{\gamma_Rt})L_R\en f
          \le C_R e^{\beta_Rt}\en f \qquad(t\ge4).
\end{equation}
\subsection{Uniformity along the segment}

Here is the precise growth condition used in the last inequality.
Assume $\en{V'},\en{W'}\le R$ and that \eqref{eq:capcriterion}
holds for every $A_\lambda$ with the same $D$. Then
Corollary~\ref{cor:cap} supplies the same primitive constants
throughout the segment. From the choices of $k,L$ we obtain
\[
 k\le C_D(1+t)^{1/(3p)},\qquad
 k^2(1+kL)\le C_D(1+t)^{1+7/(3p)} .
\]
Indeed $k^3L=24k^3+2C_0k^7(t-2)$. This polynomial is bounded by
a constant times $e^t$ for $t\ge4$. Together with the initial bound
$L_R$ this proves the last step of \eqref{eq:endtan} with constants
depending only on $R,D$. In our application $D=D_R$ by convexity
and the proof of Theorem~\ref{thm:propagation}.

\begin{proof}[Proof of Theorem~\ref{thm:stability}]
For $0\le t\le4$ use \eqref{eq:finiteL2} and \eqref{eq:BH2} on
the difference of the mild equations. The linear term is at most
$e^{t/4}N_2(f)$, while the product
$(v^V+v^W)(v^V-v^W)$ contributes at most $C_R\en f$ by
\eqref{eq:e0}. For $t\ge4$, the map
$\lambda\mapsto (1-\dx^2)v_\lambda(t)$ is continuous into $L^2$
on $[0,1]$ and differentiable in the interior by the argument
following \eqref{eq:tan}. Its derivative is bounded uniformly
by \eqref{eq:endtan}. Apply the mean value inequality on the
segment and use $\en f\le N_2(f)$. Enlarging the prefactor to
cover $[0,4]$ proves \eqref{eq:stability}.
\end{proof}

More generally, the proof gives common stability constants for
any family of pairs with a common slope radius $R$ and a common
$D$ in \eqref{eq:capcriterion} along every interpolating segment.
The constants depend only on $R$ and $D$.

%% file: verification.tex
\section[Formalization and verification]{Formalization and verification in Lean~4}
\label{sec:lean}

The Lean~4 development with Mathlib proves the finite-energy
velocity bound (Theorem~\ref{thm:velocity}), the two-solution
estimate (Theorem~\ref{thm:stability}) and the solution theory
of Theorem~\ref{thm:wellposed}. Two choices are central to the
formalization. The first is the order of quantifiers. The stability
constants depend on the initial slope radius and must be chosen
before the time horizon. The second is the domain of a local
estimate. Each change of frame improves the speed bound on a smaller
region, so the proof keeps track of all earlier restrictions.

\begin{table}[!htb]
\centering\small
\caption{Public results and selected intermediate declarations relative to \id{KS}.}
\label{tab:public}\smallskip
\renewcommand{\arraystretch}{1.12}
\begin{tabularx}{\linewidth}{@{}lX@{}}
\toprule
\textbf{Mathematical statement} & \textbf{Lean declaration}\\
\midrule
Theorem~\ref{thm:wellposed}, $H^1$ solution & \id{global_existence_uniqueness}\\
Compatible $H^3$ paths and \eqref{eq:single} & \id{global_h3_regularity}\\
Continuous dependence on $H^3$ data & \id{continuous_dependence_h3}\\
Proposition~\ref{prop:window}, window form & \id{Stability.polylog_actual_root_background}\\
Theorem~\ref{thm:velocity}, velocity bound & \id{velocity_linf_log_bound}\\
Theorem~\ref{thm:velocity}, unique mild solution and bound & \id{velocity_linf_log_bound_unique_mild}\\
Theorem~\ref{thm:propagation}, internal predicate & \id{Stability.PrimitiveRate}\\
Theorem~\ref{thm:stability}, fixed radius & \id{global_h2_slope_stability_on_ball}\\
Theorem~\ref{thm:stability}, sum of norms & \id{global_h2_slope_stability}\\
\bottomrule
\end{tabularx}
\end{table}

\paragraph{The velocity bound.}
For height data the formal proof identifies a continuous
representative of the weak derivative, so the estimate applies at
every point of the time window. For general velocity data it passes
a common essential supremum bound through $L^2$ approximation.
The two arguments give \eqref{eq:window} and \eqref{eq:energy13},
respectively.

\paragraph{Propagation and stability.}
The formal proof passes from clamped intervals to the whole line
for weak $H^1$ paths from time $2$ with compactly supported
initial data. It uses this form of Theorem~\ref{thm:propagation}
inside the proof of Theorem~\ref{thm:stability}. The finite-interval
estimates enter Lean with a polylogarithmic velocity bound.
Proposition~\ref{prop:cost} isolates the dependence on $M$ in the
paper. Corollary~\ref{cor:cap} gives the resulting growth criterion.
The extension to $L^2$ follows by density.

\paragraph{Related work.} Other formalizations cover functional inequalities \cite{vdm},
elliptic equations \cite{ak,soto}, kinetic and fluid evolution
\cite{miller,wang} and spectral estimates for Navier--Stokes
nonuniqueness \cite{george}. Here the formal proof combines
space-time estimates for a nonlinear solution with certified
bounds for a single reference profile.

\paragraph{Checking the proofs.}
\KSappref{app:index} gives the exact statements, source files,
toolchain and commands. The project check verifies the public theorem
statements and their axiom dependencies. A supplementary check derives
the pointwise estimate from the window bound and identifies the
representative used there.

%% file: discussion.tex
\section{Conclusion}\label{sec:discussion}

For real initial velocities in an $L^2(\R)$ ball of radius $S$,
Theorem~\ref{thm:velocity} bounds the maximum speed by
$C_S(1+\log t)^{13}$ for $t>2$. The bound holds uniformly in
the initial data and in the location of the maximum. The proof
uses the height equation in two ways. Hopf--Lax comparison along
discrete minimizing paths controls height increments, while the
local energy balance controls the concentration of $U^2$ near
a velocity peak.

The height also determines the weights in the stability proof.
Along a family of nonlinear solutions, the velocity transporting
each perturbation satisfies the Kuramoto--Sivashinsky equation.
The resulting weights agree at successive time endpoints, so the
speed bound enters the logarithm of the propagation estimate
only once. For a polylogarithmic speed bound, this contribution
divided by the length of the interval tends to zero. The window
estimate in Proposition~\ref{prop:window} therefore suffices to
recover Tadmor's all-time $H^2$ stability estimate with a common
exponential rate on each $L^2$ ball of initial slopes.

%% file: declarations.tex
\section*{Statements and declarations}
\addcontentsline{toc}{section}{Statements and declarations}

\paragraph{Data and code availability.}
This study uses no empirical data. The Lean~4 code accompanies
the manuscript (\KSappref{app:index}) and will be made publicly
available at\par
\nobreak\noindent
\mbox{\small\urlstyle{same}\url{https://github.com/xinyacheung/Polylogarithmic-velocity-bounds-and-multiscale-stability-estimates-1ks}.}

\paragraph{Use of AI tools.}
The authors formulated the research questions and guided the work. The authors used AI agents to explore
proof strategies, develop mathematical arguments, formalize proofs in Lean~4, and draft and cross-check
the manuscript. The authors checked the Lean formalization and
take full responsibility for the scientific content of this work.

%% file: app-comparison.tex
\KSappendix{Comparison with the Hopf--Lax operator}\label{app:comparison}

Proposition~\ref{prop:short-hl} compares the height after one step
with its Hopf--Lax evolution. For the upper bound we smooth the
height and integrate along straight paths. For the lower bound we
argue by contradiction. Too large a drop forces an interior contact
with a parabola of varying curvature. At the contact the fourth
derivative has no prescribed sign. Averaging the equation and the
quadratic entropy identity with the same weight near the contact
recovers the dissipation needed to rule it out. Keeping the full
error in \eqref{a:all-ages} gives the input to the path estimate
in the proof of Theorem~\ref{thm:velocity}.

We keep the step length variable to separate the contributions
of the second and fourth derivatives. Write $H=2\phi$, $U=H_x$, so
\[
 H_t+\tfrac12 H_x^2=-H_{xxxx}-H_{xx}.
\]
We work at positive times, where the solution is smooth. Suppose that
$M\ge 8$, $|U|\le M$ on $[1,T]\times\R$ and $2\le s<s+h\le T$. Put
$r=M^{-1/3}$. All constants below are independent of the solution and
the time interval.

\subsection{Derivative bounds and the choice of scales}

\begin{lemma}\label{a:jets}
For $1\le j\le 3$ one has
\[
 \sup_{[s,s+h]\times\R}|\partial_x^j U|\le C_j r^{-3-j}.
\]
\end{lemma}

\begin{proof}
Fix $(t_*,x_*)\in[s,s+h]\times\R$. On $-4\le \sigma\le 0$ let
\[
 w(\sigma,y)=r^3 U(t_*+r^4\sigma,x_*+ry).
\]
Since $t_*-4r^4\ge 1$, we have $|w|\le 1$ and
\[
 w_\sigma+\partial_y(w^2/2)=-w_{yyyy}-r^2w_{yy}.
\]
Write $K_\tau$ for the kernel with Fourier multiplier
$\exp(-\tau\xi^4+r^2\tau\xi^2)$. The substitution
$\xi=\tau^{-1/4}\zeta$ gives
\[
 \|\partial_y^j K_\tau\|_1\le C_j\tau^{-j/4}
 \qquad (0<\tau\le 1).
\]
Indeed, the functions
$(i\zeta)^j\exp(-\zeta^4+b\zeta^2)$ form a bounded family in the
Schwartz space for $0\le b\le 1$.

We bound the derivatives of order $j$ on $[-4+j,0]\times\R$ by
induction. Starting the variation of constants formula at $\sigma-1$
gives
\[
 \partial_y^j w(\sigma)
 =(\partial_y^j K_1)*w(\sigma-1)
 -\frac12\int_0^1(\partial_y^2K_\tau)*
       \partial_y^{j-1}(w^2)(\sigma-\tau)\,d\tau .
\]
One may first obtain this formula in distributions by testing the
equation against the backward linear evolution of a Schwartz function.
The induction hypothesis bounds the derivative of $w^2$ uniformly on
the entire integration interval. The remaining singularity is at most
$C\tau^{-1/2}$, so the right-hand side is bounded. Evaluating at
$(0,0)$ and undoing the scaling proves the assertion.
\end{proof}

Write $h=2r^4L$ with $L\ge1$. We rescale the time interval to
$[0,2]$ and place the terminal position $x_*$ at the origin. Set
\[
 F(t,x)=\frac{r^2}{L}H(s+r^4Lt,x_*+rLx),\qquad
 u=F_x,\qquad \nu=L^{-3},\qquad \eta=r^2/L .
\]
In these coordinates the equations are
\begin{equation}\label{a:scaled}
 F_t+\tfrac12u^2=e,\qquad u_t+uu_x=e_x,\qquad
 e=-\nu u_{xxx}-\eta u_x.
\end{equation}
Lemma~\ref{a:jets} implies, on $[0,2]\times\R$,
\begin{equation}\label{a:apriori}
 |u|\le 1,\qquad |\partial_x^j u|\le C_j L^j\quad (1\le j\le 3),
 \qquad |e|+|F_t|\le E
\end{equation}
with an absolute $E\ge 1$. Define
\[
 q_*=\inf_{y\in\R}\{F(0,y)+y^2/4\}
      =\frac{r^2}{L}\bigl(Q_h H(s)\bigr)(x_*).
\]
Thus the Hopf--Lax value at $(2,0)$ is $q_*$. We will show
\begin{equation}\label{a:normalized}
 |F(2,0)-q_*|\le C\left(\sqrt{\frac{1+\log L}{L}}+r^4\right).
\end{equation}

The two terms in \eqref{a:normalized} have different origins.
The first allows a logarithmic loss in comparing with the
quadratic action. The second controls the contribution of the
unstable second derivative. Keeping them separate until the
rescaling is what permits the sharper bound in Section~\ref{sec:energy13}.

\subsection{Upper comparison}

Let $F_\lambda$ be the spatial convolution of $F$ with a smooth
nonnegative kernel of mass one supported in $[-\lambda,\lambda]$,
obtained by dilation of a fixed kernel. Then
$|F_\lambda-F|\le\lambda$. Jensen's inequality and
\eqref{a:scaled}, with the derivatives of $u$ transferred to the
kernel, give
\[
 (F_\lambda)_t+\tfrac12(\partial_xF_\lambda)^2
 \le C(\nu\lambda^{-3}+\eta\lambda^{-1})\le C L^{-1/2}
 \qquad\text{for }\lambda=L^{-1/2}.
\]
On the line from $(0,y)$ to $(2,0)$ the derivative of $F_\lambda$
is thus at most $y^2/8+C L^{-1/2}$, by completing the square.
Integration and minimization over $y$ give
$F(2,0)\le q_*+C L^{-1/2}$.

\subsection{An interior contact for the lower comparison}

To estimate how far $F(2,0)$ can fall below $q_*$, we follow the
minimum of the height plus the cost of reaching $(2,0)$. For
constants $K,B_0,Z\ge1$ to be chosen below, set
\begin{equation}\label{a:parameters}
 \theta=\frac K L,\qquad A^2=Z\theta(1+\log L),\qquad
 B=B_0\,\frac{\theta\eta^2}{\nu}=B_0 K r^4 ,
\end{equation}
where $A>0$. Our aim is to show $q_*-F(2,0)\le I(2)$, where
\[
 I(t)=2A\bigl(\sqrt t+\sqrt 2-\sqrt{2-t}\bigr)+(A+B)t.
\]
For $0\le t<2$ set
\[
 n(t)=\min_{x\in\R}\left(F(t,x)+\frac{x^2}{2(2-t)}\right),
 \qquad n(2)=F(2,0).
\]
In particular $n(0)=q_*$. The spatial Lipschitz bound gives coercivity,
and stationarity gives $|x|\le 2-t$ at any minimizer. Thus $n$ is continuous on
$[0,2)$, and $|n(t)-n(2)|\le (E+1)(2-t)$ by \eqref{a:apriori}.

Suppose for a contradiction that $n(2)+I(2)<n(0)$. A minimum of
$n+I$ occurs at some $t_0\in(0,2)$. Indeed, $0$ is excluded by the
strict inequality, and $I(2)-I(2-d)\ge 2A\sqrt d$ excludes $2$.
Choose a spatial minimizer $x_0$ at $t_0$ and put
\[
 d=\min(t_0,2-t_0),\quad m=u(t_0,x_0),\quad
 D=I'(t_0)=A\left(1+\frac1{\sqrt{t_0}}+
                           \frac1{\sqrt{2-t_0}}\right)+B.
\]
Differentiation of the function minimized in $(t,x)$ yields
\begin{equation}\label{a:contact}
 m=-\frac{x_0}{2-t_0},\qquad F_t(t_0,x_0)=-\tfrac12m^2-D,
 \qquad D=-e(t_0,x_0)\le E,\qquad D^2 d\ge A^2.
\end{equation}

Write $X=(t,x)$ and $X_0=(t_0,x_0)$, and let $\ell$ be the tangent
affine function of $F$ at $X_0$. On $|X-X_0|_\infty\le d/2$ we have
\begin{equation}\label{a:quadratic}
 F(X)\ge \ell(X)-\frac{|X-X_0|^2}{2\rho},\qquad \rho=c_*d
\end{equation}
for an absolute $c_*>0$. To see this, use the lower supporting function
\[
 n(t_0)+I(t_0)-I(t)-\frac{x^2}{2(2-t)}.
\]
It has the same value and gradient as $F$ at $X_0$. On the indicated
square, $|x|/(2-t)\le 3$ and $|I''(t)|\le C D/d$. Its Hessian is
therefore bounded in norm by $C(E+1)/d$, which gives
\eqref{a:quadratic} by Taylor's formula.

\subsection{A weight near the contact}

Doubling the quadratic correction to $\ell$ gives a function
strictly below $F$ in a punctured neighborhood of $X_0$.
We use the gap to localize both identities. Set
\[
 \psi(X)=\ell(X)-\frac{|X-X_0|^2}{\rho},\qquad
 w=\delta D\rho,\qquad \zeta=\exp\bigl((\psi-F)/\theta\bigr).
\]
Here $\delta>0$ is a small absolute constant with $2w\le d/2$.
Choose a smooth cutoff $0\le\chi\le1$ supported in
$|X-X_0|_\infty<2w$, equal to one on $|X-X_0|_\infty\le w$,
with $|\nabla\chi|\le C/w$. Write
\[
 N=\int\chi\zeta\,dt\,dx,\qquad
 \langle g\rangle=N^{-1}\int\chi\zeta g\,dt\,dx,\qquad
 \mathcal D=\partial_t+m\partial_x.
\]
Introduce
\[
 v=u-m,\qquad a=\psi_x-m,\qquad
 b=\mathcal D\psi-\tfrac12m^2+D,\qquad z=a-v.
\]
On the support of $\chi$,
\begin{equation}\label{a:slopes}
 |a|+|b|\le C\delta D,\qquad a_x=-2/\rho,\qquad
 \frac{\theta}{\rho}\le\frac{D^2}{c_* Z(1+\log L)} .
\end{equation}
The last bound follows from $D^2d\ge A^2$. By \eqref{a:scaled},
\[
 \theta\partial_x\log\zeta=z,\qquad
 \theta\mathcal D\log\zeta=-D+b+\tfrac12v^2-e.
\]
Consequently, for $\mathcal T=\partial_x$ or $\mathcal D$,
\begin{equation}\label{a:ibp}
 \langle\mathcal T g\rangle
   =-\langle g\,\mathcal T\log\zeta\rangle-R_{\mathcal T}(g),
 \qquad
 R_{\mathcal T}(g)=N^{-1}\int(\mathcal T\chi)\zeta g\,dt\,dx.
\end{equation}

Given
$\gamma>0$, we may take $Z$ large enough, after fixing $\delta$, so that
every $R_{\mathcal T}(g)$ below has magnitude at most $\gamma D^2$.
Indeed, under the contact assumption,
\[
 \frac w\theta\ge \frac{c_*\delta Z(1+\log L)}{E},\qquad
 \frac1L\le\theta\le 1,\qquad D^2\ge\theta.
\]
Here $\theta\le 1$ follows by choosing $Z\ge E^2$ in
\eqref{a:parameters} and using $A\le D$. Thus $w\ge\theta$ for large
$Z$. Bounds on the first derivatives of $\psi$ and $F$ give
$N\ge c\theta^2$ by integration over the square of radius $\theta$
about $X_0$. On $\operatorname{supp}\nabla\chi$, \eqref{a:quadratic}
gives the much smaller bound
\[
 \zeta\le \exp\left(-\frac{w^2}{2\rho\theta}\right)
       \le \exp\bigl(-c\delta^2 Z(1+\log L)\bigr).
\]
All functions $g$ in the uses of \eqref{a:ibp} below are bounded by
$CL^4$ on the support of $\chi$, by \eqref{a:apriori},
\eqref{a:slopes} and $\rho^{-1}\le C L$. The area is bounded and
$w^{-1}\le L$. Thus the cutoff errors are at most
$C L^7\exp(-c\delta^2 Z(1+\log L))$, which proves the claim uniformly
for $L\ge1$.

\subsection{Two identities at the same contact}

Use the abbreviations
\[
 V=\langle v^2\rangle,\qquad P_4=\langle v^4\rangle,\qquad
 G=\theta\nu\langle v_{xx}^2\rangle,\qquad Y=D^2+P_4 .
\]
In particular $V^2\le P_4$. Applying \eqref{a:ibp} to
$\mathcal D1=0$ and multiplying by $D$ gives
\begin{equation}\label{a:mean}
 D^2\le \tfrac12 D V+C\delta D^2+
                 D|\langle e\rangle|+O(\gamma D^2).
\end{equation}
For the second identity use
$\mathcal Dv+vv_x=e_x$. Multiplication by $v$ and one product rule give
\[
 \mathcal D(v^2/2)+\partial_x(v^3/3-j)
   =-\nu v_{xx}^2+\eta v_x^2,\qquad
 j=ve+\nu v_xv_{xx}.
\]
Integrate with \eqref{a:ibp} and multiply by $\theta$. With
$P=v^2/2-av$, the terms from differentiating the weight are
\[
 -\tfrac12v^2(-D+b+v^2/2-e)-z(v^3/3-j).
\]
Their coefficient of $e$ is $v^2/2+zv=-P$.
Moving this contribution to the right gives
\begin{align}
 \tfrac12 D V+\tfrac1{12}P_4+G
 &=\left\langle b v^2/2+a v^3/3\right\rangle
    +\left\langle eP-\nu z v_xv_{xx}\right\rangle
    +\theta\eta\langle v_x^2\rangle+O(\gamma D^2).
 \label{a:entropy}
\end{align}
In particular, the quartic coefficient is $1/3-1/4$. The first
average on the right is bounded by $C\delta D V$ since $|v|\le2$.
Centering the entropy at the contact velocity $m$ keeps the
nonnegative term $D V/2$ in \eqref{a:entropy}. This term will absorb
the contribution of the unstable second derivative.

\subsection{The fourth derivative}

We estimate the fourth-order terms in both identities against
the dissipation $G$, reserving a free coefficient $\beta>0$ for
absorption. By \eqref{a:slopes}, $D\le E$ and $|v|\le2$,
\begin{equation}\label{a:moments}
 \langle z^4+z^6+z^2P^2+z^2v^2\rangle\le C Y,\qquad
 \theta|a_x|\le C D^2 .
\end{equation}
First integrate $v_{xxx}$ by parts in $x$. Since
$P_x=-zv_x-a_xv$, the fourth-order terms in \eqref{a:entropy} become
\begin{align}
 T_4&=\langle -\nu v_{xxx}P-\nu z v_xv_{xx}\rangle \notag\\
    &=\nu\left\langle v_{xx}\left(\theta^{-1}zP-2zv_x-a_xv\right)
                                                   \right\rangle
       +O(\gamma D^2).
 \label{a:fourth}
\end{align}
To estimate the middle term we use $z_{xx}=-v_{xx}$. Applying
\eqref{a:ibp} to $z^3z_x$ yields
\[
 3\langle z^2z_x^2\rangle
 =\langle z^3v_{xx}\rangle-\theta^{-1}\langle z^4z_x\rangle
   +O(\gamma D^2).
\]
For any $\epsilon>0$, the first term is bounded by
$\epsilon\theta^2\langle v_{xx}^2\rangle+
 C_\epsilon\theta^{-2}\langle z^6\rangle$.
The second is bounded by
$\langle z^2z_x^2\rangle+C\theta^{-2}\langle z^6\rangle$.
Using $v_x=a_x-z_x$, \eqref{a:moments} and $\nu/\theta\le1$, we obtain
\begin{equation}\label{a:mixed}
 \frac{\nu}{\theta}\langle z^2v_x^2\rangle
 \le \epsilon G+C_\epsilon\frac{\nu}{\theta^3}Y+O(\gamma D^2).
\end{equation}
Here the term with $a_x^2$ is controlled by
$\theta^2 a_x^2\langle z^2\rangle\le C D^4\le C D^2$.

Young's inequality in \eqref{a:fourth} costs a small multiple of $G$
and a constant times
\[
 \frac{\nu}{\theta}
 \left\langle\theta^{-2}z^2P^2+z^2v_x^2+a_x^2v^2\right\rangle .
\]
Use \eqref{a:mixed} with $\epsilon$ sufficiently small and
\eqref{a:moments} for the other two terms. For \eqref{a:mean}, a
single integration by parts gives
$\langle v_{xxx}\rangle=-\theta^{-1}\langle zv_{xx}\rangle+
 O(\gamma D^2)$. Combining the two estimates, for every $\beta>0$,
\begin{equation}\label{a:fourth-done}
 |T_4|+D\nu|\langle v_{xxx}\rangle|
 \le \beta G+C_\beta\frac{\nu}{\theta^3}Y+C_\beta\gamma D^2 .
\end{equation}

\subsection{The second derivative and the contradiction}

To handle $-\eta\langle v_xP\rangle$, put $J=v^3/6-av^2/2$.
Then $v_xP=J_x+a_xv^2/2$. Since
$|zJ|+D|zv|\le C(v^4+D^2)$, applying \eqref{a:ibp} to $J$ and to
$v$ gives
\begin{equation}\label{a:second-flux}
 \eta|\langle v_xP\rangle|+D\eta|\langle v_x\rangle|
 \le C\frac{\eta}{\theta}Y+O(\gamma D^2).
\end{equation}
The remaining term has the unfavorable sign in \eqref{a:entropy}.
Integration by parts with $vv_x$ gives
\[
 \theta\eta\langle v_x^2\rangle
 =-\theta\eta\langle v v_{xx}\rangle-\eta\langle zvv_x\rangle
   +O(\gamma D^2).
\]
Bound the first term by
$\beta G/2+C_\beta(\theta\eta^2/\nu)V$. The second costs at most
$\theta\eta\langle v_x^2\rangle/2+
 C(\eta/\theta)\langle z^2v^2\rangle$. It follows that
\begin{equation}\label{a:second-energy}
 \theta\eta\langle v_x^2\rangle
 \le \beta G+C_\beta\frac{\theta\eta^2}{\nu}V
        +C\frac{\eta}{\theta}Y+O(\gamma D^2).
\end{equation}

We now choose the constants. Take $\delta$ small enough that the
terms $C\delta D^2$ and $C\delta D V$ in \eqref{a:mean} and
\eqref{a:entropy} cost at most $D^2/8$ and $D V/8$, respectively.
Choose $\beta\le 1/8$ in \eqref{a:fourth-done} and
\eqref{a:second-energy}, then take $B_0$ sufficiently large that
$C_\beta(\theta\eta^2/\nu)V\le D V/8$, using $D\ge B$.
Finally,
\[
 \frac{\nu}{\theta^3}=K^{-3},\qquad
 \frac{\eta}{\theta}=\frac{r^2}{K}\le K^{-1}.
\]
Thus we can take $K$ large, $\gamma$ small and then $Z$ large so that
the remaining errors in each inequality are at most $Y/100$.
Substituting \eqref{a:fourth-done}, \eqref{a:second-flux} and
\eqref{a:second-energy} into \eqref{a:mean} and \eqref{a:entropy}
now gives
\[
 D^2\le \tfrac12 D V+\tfrac18D^2+\tfrac18G+\tfrac1{100}Y,
 \qquad
 \tfrac14 D V+\tfrac1{12}P_4+\tfrac12G\le\tfrac1{100}Y .
\]
Since $D V/2\le (D^2+P_4)/4$, the first gives $D^2\le P_4+G$.
The second then forces $P_4=G=0$ and hence $D=0$, contradicting
\eqref{a:contact}. This proves $q_*-F(2,0)\le I(2)\le C(A+B)$,
as required in \eqref{a:normalized}.

\subsection{Return to physical variables}

Multiplying \eqref{a:normalized} by $L/r^2$ and taking the supremum
over $x_*$ proves, for $h=2r^4L$ with $L\ge1$,
\begin{equation}\label{a:all-ages}
 \|H(s+h)-Q_hH(s)\|_\infty
 \le C\left(M^{4/3}\sqrt{h\log(2+hM^{4/3})}+M^{2/3}h\right).
\end{equation}
In particular, $h=2/M$ gives $L=M^{1/3}$ and an upper bound of
$C(M^{5/6}\sqrt{\log(2+M)}+M^{-1/3})\le C' M^{7/8}$.
For \eqref{eq:hl} we absorb the logarithm into $M^{1/24}$.
For \eqref{eq:osc13} we keep it under the square root until after
the path comparison. Both uses have the same required past
$[s-4r^4,s]$.

\begin{remark}[Relation to the formal comparison]\label{a:formal}
The upper and lower bounds proved in Lean allow the infimum to
be taken over a finite spatial interval in a moving frame. For the argument here one can take
zero frame velocity and the interval $[x_*-11rL,x_*+11rL]$.
Indeed, every minimizer in the whole-line formula has distance at
most $hM=2rL$ from $x_*$ by stationarity. The required earlier
time strip starts at $s-4r^4\ge1$. The proof above uses this
whole-line setting to simplify the derivative bounds. It also centers
the entropy at the contact velocity throughout, whereas the formal
lower comparison uses a weighted mean and estimates the resulting
covariance.
\end{remark}

%% file: app-mass.tex
\KSappendix{Local mass and pointwise bounds}\label{app:mass}

We call the integral of $U^2$ over a spatial interval its local
mass. The height equation turns a bound on the oscillation of $H$
into a bound on this mass at unit scale. To exclude a narrow
peak we need to know how much mass can concentrate on a much
shorter interval. We show that after a short delay the mass bound
improves as the interval shrinks. Iterating down to the scale of
a possible peak gives the pointwise estimate. These are the two
steps in Propositions~\ref{prop:mass} and~\ref{prop:point}, used
for both \eqref{eq:window} and Theorem~\ref{thm:velocity}.

Write $I_a(z)=(z-a,z+a)$ and $I_a=I_a(0)$. In the compactness
argument we use the hypothesis on \emph{all} spatial centers in
Proposition~\ref{prop:point}. This permits a whole-line proof with
suprema over translated intervals. The formal argument allows the
spatial hypotheses to hold on a finite interval with a margin.

\subsection{From the height to local energy}

\begin{proof}[Proof of Proposition~\ref{prop:mass}]
Fix $3\le t\le T$ and $z\in\R$. Put $h=2/M$ and $s=t-h$, so $s\ge2$.
A minimizer for $Q_h H(s)$ at $y$ lies within $2hM=4$ of $y$.
The increment hypothesis of Proposition~\ref{prop:mass} and the
comparison in Proposition~\ref{prop:short-hl} give
\[
 H(s,y)-H(t,y)\le A M^{1-\sigma}+C M^{7/8}.
\]
Since $7/8\le1-\sigma$, the second term is absorbed uniformly.
Choose a nonnegative smooth cutoff $\zeta$ supported in $I_3(z)$
and equal to one on $I_2(z)$, translating a fixed function. Test
$H_\tau+U^2/2=-U_{yyy}-U_y$ against $\zeta$ and integrate over $[s,t]$.
Moving the derivatives onto $\zeta$ costs at most $ChM$. Thus
\begin{equation}\label{b:cylinder}
 \int_s^t\int_{I_2(z)} U^2\,dy\,d\tau
 \le C(A) M^{1-\sigma}.
\end{equation}
There is a time $s_*\in[s,t]$ at which the inner integral is at most
$C(A)M^{2-\sigma}$.

Let $0\le\chi\le1$ be a smooth cutoff equal to one on $I_1(z)$
and supported in $I_2(z)$. Multiplication of the velocity equation
by $\chi U$ and integration by parts give
\begin{align*}
 \frac{d}{d\tau}\int\chi\frac{U^2}{2}+\int\chi U_{yy}^2
 &=\frac13\int\chi' U^3+\int(\chi+2\chi'')U_y^2
   -\frac12\int(\chi''+\chi^{(4)})U^2 .
\end{align*}
Over $[s_*,t]$ the first term is bounded in absolute integral by
$CM$ times \eqref{b:cylinder}. Lemma~\ref{a:jets} bounds the
remaining terms by $Ch(M^{8/3}+M^2)$. 
This is $O(M^{5/3})$, and $5/3<2-\sigma$. The flux costs at
most $C(A)M^{2-\sigma}$ by \eqref{b:cylinder}. Together with the
mass at $s_*$ these bounds give \eqref{eq:mass}, uniformly for
the stated range of $\sigma$.
\end{proof}

\subsection{A contraction of local mass}

Normalize the local mass bound to one. As the coefficients of
the derivative terms tend to zero, we will use the limiting Burgers
equation to bound the velocity in the interior. The local energy
identity then transfers the mass estimate to the terminal time
of the approximating solutions.

Consider smooth functions $F,w$ on $[-1,0]\times\R$ satisfying
\begin{equation}\label{b:normalized}
 F_y=w,\qquad F_\tau=-\tfrac12 w^2-\nu w_{yyy}-\eta w_y,
 \qquad
 \sup_{\tau\in[-1,0],\,z\in\R}\int_{I_1(z)} w(\tau,y)^2\,dy\le1 .
\end{equation}
We assume that $w$ and its first three spatial derivatives are
bounded, with bounds allowed to depend on the solution. The
coefficients $\nu>0$ and $\eta\ge0$ are constant.

\begin{lemma}\label{b:contraction}
There is an absolute $c\in(0,1]$ such that for each $0<d<1$ there
exists $\varepsilon_d>0$ with the following property. If
\eqref{b:normalized} holds and
$\nu\le\varepsilon_d$, $\eta/\sqrt{\nu}\le\varepsilon_d$, then
\[
 \int_{I_{c d^5}}w(0,y)^2\,dy\le d^5 .
\]
\end{lemma}

\begin{proof}
We obtain $c$ from an interior bound for the limiting Burgers
velocity, then pass to the terminal time by a local energy estimate.

\subsubsection*{Uniform integral estimates}

Suppose $0<\nu\le1$ and $0\le\eta\le\sqrt{\nu}$. Write
$E=w^2/2$, $Q=w^3/3$ and set
\[
 G=\nu(w w_{yyy}-w_yw_{yy})+\eta w w_y,\qquad
 R=-\nu w_{yy}^2+\eta w_y^2 .
\]
The velocity equation and its quadratic entropy identity yield
\begin{align}
 E_\tau+(Q+G)_y&=R,\label{b:entropy}\\
 (F E)_\tau+\big(F(Q+G)\big)_y
 &=\tfrac1{12}w^4+F R+P,\label{b:product}\\
 P&=\nu\big(\tfrac12 w^2 w_{yyy}-w w_yw_{yy}\big)
       +\tfrac12\eta w^2 w_y .\nonumber
\end{align}
Indeed, the fourth power in \eqref{b:product} comes from $wQ-E^2$.
An additive constant in $F$ is immaterial in these identities.

Define $D$ and $S$ to be the suprema over $z\in\R$ of the integrals
of $\nu w_{yy}^2$ and $w^4$, respectively, on
$[-1,0]\times I_1(z)$. Both are finite for each solution. We claim
that
\begin{equation}\label{b:ds}
 D+S\le C
\end{equation}
with an absolute constant. Fix a center $z$ and put
$B(\tau)=1+\|w_{yy}(\tau)\|_{L^2(I_2(z))}$. A covering by unit
intervals and interpolation on a fixed interval give
\begin{align}
 \int_{-1}^0 B^2\,d\tau&\le C(1+D/\nu),\label{b:interpolation}\\
 \|w\|_{L^\infty(I_2(z))}&\le C B^{1/4},\qquad
 \|w_y\|_{L^2(I_2(z))}\le C B^{1/2}.\nonumber
\end{align}
The last two estimates are the one-dimensional Gagliardo--Nirenberg
inequalities with the lower order $L^2$ term included.

At each time,
\begin{equation}\label{b:modulus}
 |F(\tau,y)-F(\tau,x)|\le |y-x|^{1/2}\quad (|y-x|\le1)
\end{equation}
by Cauchy--Schwarz. The average of $F$ against a smooth probability
density supported in $I_1(z)$ has bounded time derivative by
\eqref{b:normalized}, moving all spatial derivatives to the density.
After subtracting this average at time $-1$, we have $|F|\le C$
on $[-1,0]\times I_2(z)$. Using densities supported in $I_a(z)$
instead, for any fixed $0<a\le1$, gives
\[
 |F(\tau,z)-F(\tau',z)|\le 2\sqrt a+C_a|\tau-\tau'|.
\]
Here $C_a$ is independent of $z,\nu,\eta$. This proves uniform
equicontinuity in time as well.

Use a nonnegative smooth cutoff $\chi$ supported in $I_2(z)$ and
equal to one on $I_1(z)$, with derivative bounds independent of $z$.
In \eqref{b:entropy} the contribution from $G$ can be estimated
after writing
\[
 G=\nu(w w_{yy})_y-2\nu w_y w_{yy}+\eta w w_y .
\]
In absolute value the integrals of $\chi' G$ and $\chi\eta w_y^2$
in space and time are bounded in sum by
\[
 C\int_{-1}^0(\nu B^{3/2}+\eta B)\,d\tau
 \le C\big(1+D^{3/4}+D^{1/2}\big).
\]
The integral of $|w|^3$ on the same cylinder is at most $C\sqrt S$
by Cauchy--Schwarz and the local mass bound. Integrating
\eqref{b:entropy}, retaining $\nu\int\chi w_{yy}^2$ and taking
the supremum over centers gives, after absorption,
\begin{equation}\label{b:d}
 D\le C(1+\sqrt S).
\end{equation}

For \eqref{b:product} use the local choice of the additive constant
in $F$. The endpoint terms are bounded by $C$, the contribution
from $F R$ by $C(1+D)$ and the one from $\chi' F Q$ by $C\sqrt S$.
For the other terms integrate each occurrence of $w_{yyy}$ once by
parts. In particular,
\[
 \int\chi P
 =-\nu\int\big(\tfrac12\chi' w^2+2\chi w w_y\big) w_{yy}
   +\tfrac12\eta\int\chi w^2 w_y .
\]
For $\chi' F G$ the derivative falling on $F$ gives a term
proportional to $\nu\chi' w^2w_{yy}$. By \eqref{b:interpolation}
the two resulting spatial integrals satisfy
\begin{equation}\label{b:errors}
 \left|\int\chi P\right|+\left|\int\chi' F G\right|
 \le C\big(\nu B^{7/4}+\eta B^{3/4}\big).
\end{equation}
For example, $\int |w w_yw_{yy}|\le C B^{1/4+1/2+1}$ on $I_2(z)$.
The time integral of \eqref{b:errors} is bounded by $C(1+D)$.
Thus $S\le C(1+D+\sqrt S)$, which together with \eqref{b:d}
proves \eqref{b:ds}.

Let $\varphi$ be any smooth test function on the strip with
compact spatial support, and normalize $F$ by $F(-1,0)=0$.
For either $A=1$ or $A=F$, integration by parts in space gives
\[
 \int\varphi A G
 =-\nu\int(\varphi_y A+\varphi A_y)w w_{yy}
   -2\nu\int\varphi A w_yw_{yy}+\eta\int\varphi A w w_y .
\]
Both choices of $A$ are uniformly bounded on the support.
For $A=F$ the extra term has $A_y=w$, and on each $I_2(z)$
we have $\int |w^2 w_{yy}|\le C B^{5/4}$ by
\eqref{b:interpolation}. Covering the support by finitely many
such intervals and using \eqref{b:ds} gives
\begin{align*}
 \int_{-1}^0\left|\int\varphi A G\right|d\tau
    &\le C_\varphi(\nu^{1/4}+\eta\nu^{-1/4}),\\
 \eta\int_{-1}^0\int|\varphi|w_y^2\,dy\,d\tau
    &\le C_\varphi\eta\nu^{-1/2},\\
 \int_{-1}^0\left|\int\varphi P\right|d\tau
    &\le C_\varphi(\nu^{1/8}+\eta\nu^{-3/8}).
\end{align*}
The last estimate follows by the same integration by parts as
in \eqref{b:errors}. All three bounds tend to zero as
$\nu,\eta/\sqrt{\nu}\to0$, uniformly over time subintervals.

\subsubsection*{Compactness and the fourth moment}

Take any sequence satisfying \eqref{b:normalized} with
$\nu_n\to0$ and $\eta_n/\sqrt{\nu_n}\to0$. Subtract constants
so that $F_n(-1,0)=0$. By the preceding modulus estimates a
subsequence converges locally uniformly on the closed strip to
a continuous function $F$. It inherits \eqref{b:modulus} and
$|F(\tau,y)|\le C(1+|y|)$. On the open strip, after a further
diagonal extraction, let
\[
 w_n\rightharpoonup w,\quad w_n^2\rightharpoonup m_2,\quad
 w_n^3\rightharpoonup m_3
 \quad\text{locally in }L^4,\ L^2,\ L^{4/3},\ \text{respectively}.
\]
Write $m_4$ and $\mu$ for the local weak limits as Radon measures
of $w_n^4\,d\tau\,dy$ and $\nu_n(w_n)_{yy}^2\,d\tau\,dy$.
We identify densities with their measures below.
By \eqref{b:interpolation} and \eqref{b:ds},
$\eta_n(w_n)_y^2\to0$ in $L^1_{\mathrm{loc}}$, since its local integral
is $O(\eta_n/\sqrt{\nu_n})$. The estimates for arbitrary
$\varphi$ give $G_n,F_nG_n,P_n\to0$ in distributions.
Equations \eqref{b:normalized}--\eqref{b:product} therefore give,
with $\bar E=m_2/2$ and $\bar Q=m_3/3$,
\begin{align}
 F_y=w,\qquad F_\tau&=-\bar E,\qquad
 \partial_\tau\bar E+\partial_y\bar Q=-\mu,\label{b:weak}\\
 \partial_\tau(F\bar E)+\partial_y(F\bar Q)
 &=m_4/12-F\mu .\label{b:weak-product}
\end{align}
The product with $\mu$ is justified by local uniform convergence.

To compute the left side of \eqref{b:weak-product} a second way,
multiply the last equation in \eqref{b:weak} by a space-time
mollification of $F$ on the interior. These mollifications converge
locally uniformly, and their time and space derivatives converge
strongly in $L^2_{\mathrm{loc}}$ and $L^4_{\mathrm{loc}}$, respectively.
The product rule followed by passage to the limit gives
$-\bar E^2+w\bar Q-F\mu$. Hence
\begin{equation}\label{b:moment}
 m_4-4w m_3+3m_2^2=0 .
\end{equation}
The distributional limit of $(w_n-w)^4$ is
\[
 m_4-4w m_3+6w^2m_2-3w^4=-3(m_2-w^2)^2 .
\]
The left side is a nonnegative measure, so both sides vanish.
Testing on cutoffs yields strong $L^4_{\mathrm{loc}}$ convergence in
the open strip. In particular $m_2=w^2$, $m_3=w^3$, and
\begin{equation}\label{b:burgers}
 F_\tau=-w^2/2,\qquad F_y=w,\qquad
 \partial_\tau(w^2/2)+\partial_y(w^3/3)\le0 .
\end{equation}
The passage to the terminal time will use the local energy
identity for the approximating solutions.

\subsubsection*{An interior bound for the limiting velocity}

We adapt the supersolution argument of De Lellis, Otto and
Westdickenberg \cite[Theorem~2.4]{dlow} to \eqref{b:burgers}.
The first two identities give the conservation law
$w_\tau+(w^2/2)_y=0$ in distributions.

First, if a smooth $\psi$ touches $F$ from below at an interior
point, then $\psi_\tau+\psi_y^2/2\ge0$ there. Indeed, suppose the
inequality fails, and let $p$ be the value of $\psi_y$ at contact.
Make the contact strict by subtracting a squared distance from
$\psi$. Set $v=w-p$. Subtracting $p$ times the conservation law
$w_\tau+(w^2/2)_y=0$ from the last inequality in \eqref{b:burgers}
gives
\[
 \partial_\tau(v^2/2)+\partial_y(pv^2/2+v^3/3)\le0 .
\]
In a small ball about the contact point use the nonnegative test
$g=(\epsilon+\psi-F)_+$, extended by zero outside the ball.
Strict contact gives compact support in the ball for small
$\epsilon>0$. This test is admissible by convolution with positive
mollifiers, since $g_\tau\in L^2$ and $g_y\in L^4$ by the Sobolev
chain rule. On $\{g>0\}$ the integrand in the resulting inequality
$\int[(v^2/2)g_\tau+(pv^2/2+v^3/3)g_y]\ge0$ equals
\[
 \frac{v^2}{2}\big(\psi_\tau+p^2/2\big)-\frac{v^4}{12}
       +(\psi_y-p)\big(pv^2/2+v^3/3\big).
\]
On a small enough ball this is at most $-\delta v^2-v^4/24$
for some $\delta>0$, by Young's inequality. Thus $w=p$ almost
everywhere in a neighborhood of the contact. There $F$ is affine
with gradient $(-p^2/2,p)$ by \eqref{b:burgers}, contradicting
the assumed strict differential inequality.

Fix $-1<a<t<0$ and $x\in\R$. We now have
\begin{equation}\label{b:hopf}
 F(t,x)=\min_y\left(F(a,y)+\frac{(x-y)^2}{2(t-a)}\right).
\end{equation}
For the upper bound mollify $F$ locally. Jensen's inequality
gives $(F_\epsilon)_\tau+((F_\epsilon)_y)^2/2\le0$.
Integrate along the straight segment from $(a,y)$ to $(t,x)$
and let $\epsilon\downarrow0$. For the lower bound denote the
minimum by $m$. For $\epsilon>0$ consider
\[
 \psi(\tau,y)=m-\frac{(x-y)^2}{2(t-\tau)}
                 -\frac{\epsilon}{t-\tau},\qquad a\le\tau<t .
\]
At $\tau=a$ we have $\psi<F$. The linear growth bound on $F$
and the last term of $\psi$ force any negative minimum of
$F-\psi$ to occur in the interior. A vertical translate of
$\psi$ would then touch from below, although
$\psi_\tau+\psi_y^2/2=-\epsilon/(t-\tau)^2<0$. This proves
$F\ge\psi$. Take $y=x$, let $\epsilon\downarrow0$, and then let
$\tau\uparrow t$.

Choose $a=-3/4$ and $-1/2\le t<0$. A minimizing $y$ in
\eqref{b:hopf} satisfies
\[
 \frac{|x-y|^2}{2(t-a)}\le F(a,x)-F(a,y)\le1+|x-y|,
\]
where the last bound follows by subdividing into lengths at most
one in \eqref{b:modulus}. Hence $|x-y|/(t-a)$ is bounded by an
absolute constant. Using this minimizer as a competitor at $x+h$ and
reversing the roles of the endpoints gives
$|F(t,x+h)-F(t,x)|\le C|h|+2h^2$. Subdivision removes the quadratic
term, so $F(t,\cdot)$ is uniformly Lipschitz. In particular $|w|\le C_*$ almost everywhere on
$[-1/2,0)\times\R$, for an absolute $C_*\ge1$.

\subsubsection*{Return to the terminal time}

Fix $0<\lambda\le1/4$ and a smooth $0\le\chi\le1$ equal to one
on $I_\lambda$, supported in $I_{2\lambda}$, with
$|\chi'|\le C/\lambda$. For $0<\rho<1/4$ integrate
\eqref{b:entropy} from $\tau\in[-2\rho,-\rho]$ to $0$, discard
the nonpositive term and average in $\tau$. This gives
\begin{align*}
 \int\chi w_n(0)^2
 &\le \frac1\rho\int_{-2\rho}^{-\rho}\int\chi w_n^2
   +\frac C\lambda\int_{-2\rho}^0\int_{I_{2\lambda}}|w_n|^3
   +o_n(1) .
\end{align*}
For fixed $\lambda$, the errors from $\chi'G_n$ and
$\chi\eta_n(w_n)_y^2$ vanish uniformly in the starting time by
the integral bounds used in \eqref{b:ds}. The first term converges
by interior strong convergence. The second is bounded by
$C_\lambda\rho^{1/4}$ by \eqref{b:ds}, including arbitrarily close
to time zero. Taking the upper limit in $n$ and then sending
$\rho\downarrow0$ gives
\[
 \limsup_n\int_{I_\lambda} w_n(0,y)^2\,dy\le4 C_*^2\lambda .
\]
Set $c=1/(8C_*^2)$. If Lemma~\ref{b:contraction} were false for
some fixed $d$, we could take a violating sequence with
$\nu_n,\eta_n/\sqrt{\nu_n}\le1/n$. On the subsequence above,
the last inequality with $\lambda=c d^5$ bounds the upper limit
by $d^5/2$, a contradiction.
\end{proof}

\subsection{Iteration in physical variables}

A peak of order $M$ persists in space over a distance of order
$M^{-1/3}$ by the derivative bound. We iterate the contraction
until the remaining mass is too small to sustain such a peak.

\begin{proof}[Proof of Proposition~\ref{prop:point}]
Suppose on some time interval we know
$\int_{I_L(z)} U(s,y)^2\,dy\le k^5$ for all centers and times.
Write
\[
 P=k^{5/2}L^{-1/2},\qquad
 \Delta=L/P,\qquad B=kL .
\]
At every $(t,z)$ with $[t-\Delta,t]$ in this interval put
\[
 F(\tau,y)=\frac{H(t+\Delta\tau,z+Ly)}{LP},\qquad
 w(\tau,y)=\frac{U(t+\Delta\tau,z+Ly)}{P}.
\]
The mass bound in \eqref{b:normalized} follows from $LP^2=k^5$.
The coefficients are
\[
 \nu=\frac{\Delta}{L^4}=B^{-5/2},\qquad
 \eta=\frac{\Delta}{L^2},\qquad \eta/\sqrt\nu=\sqrt\Delta .
\]
All times used below are at least $b-1/2$, so Lemma~\ref{a:jets}
ensures the individual boundedness assumptions.

Fix $0<d\le\min(1/4,c^{100})$, where $c$ is from
Lemma~\ref{b:contraction}. Put $\lambda=cd^5$ and $q=d\lambda$.
Choose a constant $B_*\ge q^{-1}$ so large that
$B_*^{-5/2}\le\varepsilon_d$. If $B\ge B_*$ and
$\Delta\le\varepsilon_d^2$, the lemma gives
\[
 \int_{I_{\lambda L}(z)} U(t,y)^2\,dy\le(dk)^5 .
\]
Thus the bound passes to all centers on the shorter interval of
times obtained by advancing its left endpoint by $\Delta$.

Start from \eqref{eq:reentry} and take
\[
 k_0=K M^{599/1500},\qquad k_i=d^i k_0,\qquad L_i=\lambda^i,
 \qquad B_i=k_iL_i=q^i k_0 .
\]
Stop at the first $n$ such that $B_n<B_*$. For sufficiently large
$M$ we have $n\ge1$ and $B_n\ge qB_*\ge1$. The delays satisfy
\[
 \Delta_i=k_i^{-5/2} L_i^{3/2}
   =k_0^{-5/2}(c^{3/2}d^5)^i .
\]
Their sum tends to zero as $M\to\infty$ with $K$ fixed. In
particular all delays are at most $\varepsilon_d^2$ and their
sum is at most $1/2$ for sufficiently large $M$. Induction
therefore gives
\begin{equation}\label{b:finalmass}
 \int_{I_{L_n}(z)} U(b,y)^2\,dy\le k_n^5
 \qquad(z\in\R).
\end{equation}

Let $r=M^{-1/3}$. Since $q=cd^6\ge d^{601/100}$, the stopping
condition implies $d^n\le (B_*/k_0)^{100/601}$. In particular
\[
 r k_n\le B_*^{100/601} K^{501/601}
              M^{-401/(1500\cdot601)}\longrightarrow0 .
\]
As $k_n L_n\ge1$, we have $L_n\ge r$ for large $M$.
Lemma~\ref{a:jets} gives $|U_x(b,\cdot)|\le J M/r$ with an
absolute $J\ge1$. If $|U(b,z)|>M/4$, then $|U(b,y)|\ge M/8$
on $I_{r/(8J)}(z)$. Its square integral is at least
$M^2r/(256J)=r^{-5}/(256J)$, contradicting \eqref{b:finalmass}
once $(r k_n)^5<1/(256J)$. Every threshold used here depends
only on $K$ and absolute constants.
\end{proof}

%% file: app-geometry.tex
\KSappendix{Convex envelopes, shock profiles and deep intervals}\label{app:geometry}

We prove Lemma~\ref{c:deep}, the growth bound for intervals on
which the gap stays large. The gap contributes dissipation through
\eqref{eq:material}, but the term $U_x/2$ in the energy of the
primitive may locally exceed it. We use the same shock profile
twice. One estimate controls the linear evolution at the fixed
profile. A second bounds the error of fitting a translate of this
profile to the nonlinear solution. The fit lets us apply the first
estimate where the pointwise bounds are too large.

We use the parameters \eqref{eq:parameters}. The letter $V$ here
denotes a bound for the velocity relative to a moving frame.
Set $h=V^d$ and $\theta=V^{-2/3-\alpha}$. We work at positive
times under the geometric hypotheses of \KSappref{app:windows}.
We state the estimates proved in Lean where they enter the proof,
including the integer enclosures and the bounds on moving paths.

\subsection{The derivative of the gap}

In a frame with velocity $p$ and reference time $s$ the height is
\[
 J(t,y)=H(t,y+p(t-s))-py-\tfrac12p^2(t-s).
\]
Then $J_y=U(t,y+p(t-s))-p$ and $J_t=e(t,y+p(t-s))-J_y^2/2$,
where $e=-U_{xxx}-U_x$. We first work in this frame, writing
$u=J_y$ and suppressing the translation in $e$. For a closed
interval $I$ define
\begin{align}
 C_h(t,y)&=\inf_{\substack{l,r\in I,\ 0\le\lambda\le1\\
                (1-\lambda)l+\lambda r=y}}
 \left((1-\lambda)J(t,l)+\lambda J(t,r)
              +\frac{\lambda(1-\lambda)(r-l)^2}{2h}\right),
 \label{c:chord}\\
 \Delta(t,y)&=J(t,y)-C_h(t,y).\notag
\end{align}
Adding $y^2/(2h)$ to the first line gives the ordinary convex
envelope. For $|u|\le V$, Cauchy--Schwarz applied to the two
distances from $y$ gives
\[
 0\le\Delta\le\sup_{z\ge0}\{Vz-z^2/(2h)\}=\tfrac12hV^2 .
\]
Here $z^2$ is their weighted second moment. At a non-contact point
the nearest contacts $l<y<r$ attain the infimum. Comparing their
chord with the value of $J$ at $y$ gives $r-l<4hV$. Indeed, the
weighted first moment is $2\lambda(1-\lambda)(r-l)$.
Thus the contacts are interior if $y$ is more than $4hV$ from
the endpoints. The construction in Lean first clips the height to
the rectangle by projection of its coordinates. On this inner interval
the clipped construction gives exactly \eqref{c:chord}. The differential
equation
is used only at points of the original rectangle.

On this inner interval let $a$ be the slope of the affine piece of
the convex envelope before subtracting the parabola. Tangency gives
\[
 u(t,l)=a-l/h,\quad u(t,r)=a-r/h,\qquad
 \bar u=(1-\lambda)u(t,l)+\lambda u(t,r)=a-y/h=(C_h)_y .
\]
At interior contacts $(C_h)_y=u$. In particular $|\Delta_y|\le 2V$.
Where $u$ is Lipschitz in space, $(C_h)_y$ is locally Lipschitz
with constant at most $\max\{\operatorname{Lip}u,1/h\}$. To see
this, split a segment meeting the contact set at its first and
last contacts and use the affine formula on the exterior pieces.
Consequently $\Delta_{yy}$ has no singular contribution at the
ends of a gap.

The time dependence of the infimum is locally Lipschitz on a
compact positive-time rectangle, with modulus bounded by that of
$J$. At a time of differentiability fix an attaining chord. The
difference between its value as a function of time and the infimum
has a minimum of zero there. Their time derivatives therefore agree.
This argument also works at a contact by choosing the one-point
competitor. In particular it requires no time derivative of either
foot. Substitution of the height equation yields
\begin{align*}
 \Delta_t+u\Delta_y
 &=e-e_c+\tfrac12\big((1-\lambda)u(t,l)^2+
               \lambda u(t,r)^2-\bar u^2\big)
             +\tfrac12(u-\bar u)^2\\
 &=e-e_c+\mathcal G+\tfrac12\Delta_y^2,\qquad
 \mathcal G=\frac{(y-l)(r-y)}{2h^2}.
\end{align*}
The two distances are measurable. For instance, on the open gap
set the left distance exceeds $z\ge0$ precisely when the minimum
of the gap on $[y-z,y]$ is positive, using the clipped function.
At contacts take both distances to be zero. Fubini and the affine
change of frame give the product-a.e.\ identity, with $e_c=e$ on
the contact set. On a finite interval the same identity holds in the
interior, with the factor $\theta/2$ in the observed gap.

\subsection{The weighted energy inequality}

Write $D_U=\partial_t+U\dx$ in physical coordinates. Let $B$ be
the sum of the functions $\theta_j\Delta_j/2$ from all intervals
containing the current one, evaluated at the same physical point.
Set $Y=e^{-B}P$ and $A=B_x$. For a real clamped function, put
\begin{equation}\label{c:form}
 \mathcal Q(A,Q;Y)
 =-\en{Y''+A^2Y}^2+\en{2AY'+A'Y}^2
          +\en{Y'}^2-\en{AY}^2+\int QY^2 .
\end{equation}
The primes in this formula are physical spatial derivatives.
With $Q=U_x/2-D_U B$ one has
\begin{equation}\label{c:energy}
 \tfrac12\,\frac{d}{dt}\en Y^2=\mathcal Q(A,Q;Y).
\end{equation}
In fact, in the term $-\int P''(e^{-B}Y)''$ the two factors after
canceling exponentials are $Y''+A^2Y\pm(2AY'+A'Y)$.
The second-order term gives $\int (Y'+AY)(Y'-AY)$.
The transport term gives $U_x/2-UA$ and differentiation of the
weight adds $-B_t$. The traces $Y=Y'=0$ suffice for all these
pairings, including the vanishing boundary term from differentiating
the moving integral. Thus only two weak spatial derivatives of the
weight occur.

For a single layer with $\Delta\ge hV^{2-\kappa}/2$, each distance
to a contact is at least $hV^{1-\kappa}/4$. Hence
\begin{equation}\label{c:gain}
 \mathcal G\ge V^{2-2\kappa}/32,\qquad
 \tfrac12\theta\mathcal G\ge V^{4/3-\alpha-2\kappa}/64 .
\end{equation}
We reserve a fraction of this dissipation, namely
$\eta=V^{4/3-\alpha-2\kappa}/512$, for the final decay estimate.

Two other terms in $D_U B$ require separate estimates. First,
on a clamped test the common linear source satisfies
\[
 -\int eY^2=\int U_x\big((Y^2)''+Y^2\big).
\]
The local derivative bound is $|U_x|\le C V^{4/3}$ in the last
frame. The sum of the coefficients $\theta_j$ is at most
$2V^{-2/3-\alpha}$ for $V$ sufficiently large. Indeed, going
back $i$ levels increases $V$ to $V^{(1-g)^{-i}}$ and
$(1-g)^{-i}\ge1+ig$. By $\en{Y'}^2\le\en Y\en{Y''}$, this
source costs at most an arbitrarily small fraction of $\en{Y''}^2$
and $C(1+V^{4/3-2\alpha})\en Y^2$. The latter power is smaller
than that in \eqref{c:gain} since $\alpha>2\kappa$.

\paragraph{The source at a contact point.}
A foot of an earlier layer can lie outside the last interval,
where estimates in the last frame no longer apply. Fix
$d,\kappa$ as in \eqref{eq:parameters}, so
$4+\kappa<d\kappa/2000$. For a layer $j$ satisfying
\eqref{d:room} and the additional past condition there, let $t$
belong to its closed observation interval and take
$|x-Z_j(t)|\le3w_j$. At $z=x-p_j(t-s_j)$ let $y$ be either
contact foot of \eqref{c:chord}, including the case of coincident
feet. The source at either foot satisfies
\begin{equation}\label{c:feet}
 \big|e\big(t,y+p_j(t-s_j)\big)\big|\le E_0(d,\kappa).
\end{equation}
Here $e$ is in physical coordinates. The same constant works
for every layer and every initial amplitude. Indeed, at a foot
the supporting parabola has zero deficit. For bounded $V_j$ the additional cylinders on
$|x-Z_j(t)|\le4w_j+4h_jV_j$ supply the past directly. For larger
$V_j$, the displacement $|y-z|\le4h_jV_j$ leaves a margin
of $4h_jV_j$ in \eqref{d:room} for the shallow estimate of
\KSappref{app:windows} at the foot. This estimate reduces
the amplitude in a new frame. The support inequality persists
at smaller ages on smaller spatial domains. Iteration gives a
past cylinder with bounded amplitude. Local derivative estimates on this
cylinder give \eqref{c:feet}.

Since $e_{c,j}$ interpolates the two source values with
nonnegative weights summing to one, \eqref{c:feet} gives
\[
 \left|\int\left(\sum_j \tfrac12\theta_j e_{c,j}\right)Y^2\right|
 \le \tfrac12 E_0\sum_j\theta_j\,\en Y^2
 \le E_0 V^{-2/3-\alpha}\en Y^2 .
\]
It remains to control $U_x/2$ in \eqref{c:energy}. The pointwise
bound has order $V^{4/3}$, larger than the gain in \eqref{c:gain}.
We therefore estimate its contribution to the quadratic form.

\subsection{The reference profile and its weighted quadratic form}

Engelberg \cite{engelberg} studied linear stability of the viscous
shock for Burgers' equation with fourth-order viscosity. Here the
object to which the estimate is applied evolves in time and the
second derivative remains in the equation. We specify a profile
and the margin required both to compare with a moving translate
and to absorb the errors in the weighted linear equation.

A single odd function $\Phi$ is fixed before the data and all
windows. Its properties used here are
\begin{equation}\label{c:profile}
 \begin{gathered}
 \Phi^{(4)}+\Phi\Phi'=0,\quad
 |\Phi|\le31/25,\qquad |\Phi(x)+1|\le6e^{-x/3}\quad(x\ge0),\\
 |\Phi^{(j)}(x)|\le100 e^{-|x|/3}\quad (1\le j\le4).
 \end{gathered}
\end{equation}
By oddness, $\Phi(x)\to1$ as $x\to-\infty$.

We construct the profile by shooting. On $x\ge0$ set
$u=\Phi+1$. The integrated equation is $u'''=u-u^2/2$.
Let $z=(1+i\sqrt3)/2$, $\zeta=p_1-ip_2$ and
$\lambda_{jk}=jz+k\bar z$. Expand $u$ in the real part of
\[
 \sum_{j+k\ge1} c_{jk}\zeta^j\bar\zeta^k e^{-\lambda_{jk}x},
 \qquad c_{10}=c_{01}=1 .
\]
For $j+k\ge2$ the recursion is
\[
 2(1+\lambda_{jk}^3)c_{jk}
     =\sum_{\substack{j_1+j_2=j,\ k_1+k_2=k\\j_m+k_m>0\ (m=1,2)}}
             c_{j_1k_1}c_{j_2k_2}.
\]
Conjugate symmetry makes the series real. Bounds on the homogeneous rows
control the tail of the series,
including the derivatives needed in the shooting equations
$u(0)=1$, $u''(0)=0$. The two equations allow odd reflection
of $\Phi$ at the origin. The integrated ODE then gives the
matching higher derivatives.

The certified shooting box has center
\[
 (0.4535212459546889,0.18536595621113025).
\]
Its radius is
$10^{-10}$ in the maximum norm. Integer interval arithmetic encloses the
first fifteen homogeneous rows. At the center both truncated residuals
are bounded by $10^{-12}$. On the larger parameter box of radius
$10^{-6}$ the four truncated Jacobian entries lie within $0.05$
of the corresponding entries of
\[
 \begin{pmatrix}2.33&0.196\\-0.187&1.425\end{pmatrix}.
\]
The tail estimates and the contraction argument give parameters
in the smaller box for which the full series satisfies $u(0)=1$
and $u''(0)=0$. The numbers displayed
above specify the rational enclosures used in that test.

\begin{lemma}[Weighted estimate for the fixed profile]\label{c:frozen}
Let $\omega=1-3\Phi^4/20$, $D=-2\omega''$ and
$A_0=(\omega^{(4)}-(\omega\Phi)')/2$. For a real $C^1$
function $f$ with locally absolutely continuous derivative and
$f''\in L^2(\R)$,
\begin{equation}\label{c:margin}
 \int_{\R}\bigl(\omega(f'')^2+D(f')^2+A_0 f^2\bigr)
 \ \ge\ \frac{f(0)^2+f'(0)^2+\en{f''}^2}{1\,200\,000}.
\end{equation}
\end{lemma}

\begin{proof}
For compactly supported smooth $f$ the left side is
$\int\omega f(f^{(4)}+\Phi f')$ by two integrations by parts.
For the stated class all three integrals exist by the exponential
tails and the representation of $f$ by its value, slope and
integrated curvature. We give the reduction to the numerical
inequalities verified in the Ritz calculation.

All coefficients are even. In the even and odd sectors, respectively,
write on $x\ge0$
\[
 f(x)=u_0\,e(x)+Tg(x),\qquad
 Tg(x)=\int_0^x(x-s)g(s)\,ds,\qquad g=f'',
\]
where $(u_0,e)=(f(0),1)$ or $(f'(0),x)$. Put
$L(v,w)=\int_0^\infty(Dv'w'+A_0vw)$,
$c=L(e,e)$, $b(g)=L(e,Tg)$.
Completing the square gives the half-line form
\[
 \int_0^\infty\omega g^2+\mathcal S(g)
             +c\big(u_0+b(g)/c\big)^2,\qquad
 \mathcal S(g)=L(Tg,Tg)-b(g)^2/c .
\]
The checked bounds are $c\ge0.38$, $(b(g)/c)^2\le17000\|g\|_2^2$
and $\int\omega g^2+\mathcal S(g)\ge0.03\|g\|_2^2$.
For the last bound we use a Ritz calculation, retaining modes of
total degree at most $32$ in $\omega$, $D$ and $A_0$.

Partition $(0,32]$ into $4096$ cells of width $1/128$ and write
$e_j$ for their normalized indicators. Let $P$ be the orthogonal
projection of $g$ onto their span. Set $Z=g-P$ on $(0,32]$ and
$Z=0$ elsewhere. Write
$E=\|g\|_2^2$, $E_P=\|P\|_2^2$, $E_Z=\|Z\|_2^2$.
For each cell the lower weight $\ell_j$ is the finite mode
evaluation of $\omega$ at its midpoint minus $1/125$. The
weighted step energy $W_P=\sum_j\ell_j|\langle g,e_j\rangle|^2$
satisfies
\[
 W_P\ge0.62 E_P,\qquad
 \int_0^\infty\omega g^2\ge W_P+0.62(E-E_P).
\]
Since $Z$ has mean zero on every cell, the same lower weight
applies to both summands.
Let $\mathcal S_f$ denote the Schur form with the finite mode
coefficients and $\mathcal S_f(P,Z)$ its polarization. The certified
bounds for the projection, its complement and
the mixed term, together with the two truncation errors, are
\begin{align*}
 \tfrac{47}{50}W_P+\mathcal S_f(P)&\ge-0.00075 E_P,\\
 \mathcal S_f(Z)&\ge-0.1 E_Z,\qquad
 |\mathcal S_f(P,Z)|\le(1.6\cdot0.005547)\sqrt{E_P E_Z},\\
 |\mathcal S_f(g)-\mathcal S_f(P+Z)|&\le0.003 E,\qquad
 |\mathcal S(g)-\mathcal S_f(g)|\le10^{-6}E .
\end{align*}
In particular the finite quadratic test is positivity of the
matrix of $\mathcal S_f$ on the indicator basis after adding
$\operatorname{diag}((47/50)\ell_j+0.00075)$. For each parity, the
integer arithmetic checks successive blocks of $64$ cells. The bound on
the
orthogonal complement and the two tail bounds are needed to
deduce a statement about arbitrary curvatures.

Indeed, with $a=1.6\cdot0.005547$, use
$2a\sqrt{E_P E_Z}\le4a^2 E_P+E_Z/4$. The resulting lower bound is
\[
 (0.06\cdot0.62-0.00075-4a^2)E_P
    +0.62(E-E_P)-0.35E_Z-(0.003+10^{-6})E
 \ \ge\ 0.03 E .
\]
To combine this bound with the scalar and row estimates, use $u_0^2\le
2(u_0+b/c)^2+34000E$. Doubling both half-line
forms and adding the parity sectors gives \eqref{c:margin}.
\end{proof}

\subsection{Local approximation by a translated profile}

To use Lemma~\ref{c:frozen} for the actual velocity we must
locate a translate of the profile and estimate the error of the fit.
For this we use a second inequality, valid for every real compactly
supported $C^2$ test function
\begin{equation}\label{c:rank}
 \tfrac{19}{100}\en{f''}^2\le
 \en{f''}^2+\tfrac12\int\Phi'f^2+\tfrac14\left(\int\Phi'f\right)^2 .
\end{equation}
The right side is $Q(f)$ in Section~\ref{sec:propagation},
where we take $c_{\rm fit}=19/100$. The last term measures
the component detected by translation of the profile. The estimate
\eqref{c:margin} instead applies to the linear perturbation.

\paragraph{The fitting constant.}
On the half-line approximate
$\Phi'/2$ by its truncation $W_6$ at total mode degree six, with error at most
$0.005e^{-7x/2}$. Put $a=f'(0)$, $g=f''$, $E=\|g\|_2^2$
and $f-f(0)=ax+Tg$. Completing the square in
$\int W_6(ax+Tg)^2$ gives $c(a+s)^2+\mathcal S_6(g)$.
The finite calculation gives
$c\ge0.65$, $s^2\le3E$, $|\mathcal S_6(g)|\le0.8E$.
The error in the integral is at most $0.0005(a^2+E)$ by the tail
estimate. Since $a^2\le2(a+s)^2+6E$, the lower bound after
adding $E$ is at least
$0.649(a+s)^2+0.1965E$, hence at least $0.19E$.
Reflect and add the two half-line estimates, using the evenness
of $\Phi'$. To restore the constant part of $f$, write $z=f(0)$
and $b=\int\Phi'f$. Since $\int\Phi'=-2$,
$\frac12\int\Phi'(f-z)^2=\frac12\int\Phi'f^2+b^2/4-(z+b/2)^2$.
Dropping the negative square gives \eqref{c:rank}.
Here we use the shooting parameter fixed in Lemma~\ref{c:frozen}.

\paragraph{Choosing the translate.}
The spatial scales for using \eqref{c:rank} are
\begin{equation}\label{c:short}
 h_s=V^{-7/12},\qquad \tau=h_s V^{1/6000},\qquad
 \rho=h_s V^{1+1/12000}.
\end{equation}
Around a moving point $X(t)$ sample $U(t,X(t)\mp\rho y)$
against a fixed nonnegative smooth density of mass one supported
on $1\le y\le2$. We take the translate to $3/2$ of a mollifier of radius $1/4$.
Let $m$ be the mean of these two samples and $a$ half their
left-minus-right difference. Write
\[
 a_0=V^{1-10^{-6}}/16,\qquad
 q=\max\{0,\min\{1,2a/a_0-1\}\}.
\]
For $q>0$ put $k=a^{1/3}$, $S_\zeta=m+a\Phi(k(x-\zeta))$ and
$\psi(x)=\psi_0((x-X(t))/\rho)$ with a smooth cutoff $\psi_0$
equal to one on $[-1,1]$ and zero outside $[-2,2]$. Minimize
\[
 E(t)=\inf_{\zeta\in\R}\frac12\int\psi^2(U-S_\zeta)^2 .
\]
For the definition of $E$ across inactive times replace $a$ by
$\max\{a,a_0/4\}$ in the profile. On the selected intervals
described below, the infimum is attained at active times in the
interior, with a measurable choice $|\zeta-X(t)|\le\rho/2$.
The finitely many endpoints may be included in the exceptional set.
We write
$S=S_\zeta$, $Y=\psi(U-S)$ and $\mathcal K=\en{Y''}^2$.
At inactive times we define $q\mathcal K=0$.

In the coordinate $y=k(x-\zeta)$ the left side of \eqref{c:rank}
scales by $k^3$, as does the potential term. Differentiating the
objective in the translation variable gives
$\int\Phi'(y)\psi(\zeta+y/k)Y(\zeta+y/k)\,dy=0$.
The rank term in \eqref{c:rank} contains only one cutoff inside
$Y$. Subtraction of the constant value $\psi(\zeta)=1$ therefore
bounds the extra square, after rescaling, by
\[
 \frac{k^3}{4}
 \left(5V\,\frac{C}{k\rho}
             \int_{\R}(1+|y|+y^2)|\Phi'(y)|\,dy\right)^2
 \ \lesssim\ \rho V^{2-2/24000}.
\]
We used $|U-S|\le5V$ on the support, $k^3\le V$,
$k\le V$ and $\rho^3\ge V^{1+2/24000}$. These bounds give the error term
in the rescaled inequality
\begin{equation}\label{c:box}
 \frac{19}{100}\mathcal K\le
   \int\big((Y'')^2+\tfrac12 S'Y^2\big)+C_1\rho V^{2-2/24000}.
\end{equation}

\subsection{From the shape error to a time estimate}\label{c:time}

Write $R_1=U-S$. The profile equation $\Phi^{(4)}+\Phi\Phi'=0$
gives the exact residual
$-S^{(4)}-S''-(S-m)S'=-S''$. At an active interior time where $E$, $X$, $m$ and $a$ are
differentiable, freeze a minimizing translate. As in the chord argument, the
partial derivative of the objective equals $E'$ there. The
stationarity condition $\int\psi^2R_1 S'=0$ eliminates the term
$-m S'$. With $y=k(x-\zeta)$ the parameter derivative which remains
is $\dot m+\dot a(\Phi(y)+y\Phi'(y)/3)$. In particular no estimate
on the variation of a measurable minimizing phase is needed.

Integration by parts in the equation for
$R_1$ gives the following contributions to
$E'+\mathcal K+\frac12\int S'Y^2$,
\begin{align*}
 &\int\left((Y')^2+6(\psi')^2(R_1')^2
   -\big((\psi')^2+4\psi'\psi'''+3(\psi'')^2\big)R_1^2
                    -\psi^2R_1 S''\right),\\
 &\int (\psi^2)' R_1^2\left(\frac{S-\dot X}{2}
                              +\frac{R_1}{3}\right),\\
 &-\int\psi^2R_1\big(\dot m+\dot a(\Phi(y)+y\Phi'(y)/3)\big).
\end{align*}
For example the coefficient $1/3$ comes from
$-R_1^2R_1'$, and the moving cutoff contributes $-\dot X/2$.
The first line is bounded by
$\tfrac{19}{200}\mathcal K+C V^{3-2/24000}$.
Indeed, $\en{Y'}^2\le\en Y\en{Y''}$,
$\en Y^2\lesssim\rho V^2$, $|R_1'|\lesssim V^{4/3}$,
and $\int |S''|\lesssim k^4$. The derivatives of $\psi$ cost
successive powers of $\rho^{-1}$. These bounds give, besides the
chosen fraction of $\mathcal K$, terms of orders
$\rho V^2$, $V^{8/3}/\rho$, $V^2(\rho^{-1}+\rho^{-3})$ and
$Vk^4$, each below the displayed error power.

The last two lines depend on the velocity on either side of $X$.
We choose the paths of the centers so that we can integrate these
terms and sum over the paths. In the frame of the last interval,
on a time range of length $2\tau$ ending at
the right endpoint, the selected points follow absolutely
continuous paths $z_i$ of speed at most $V$. Almost everywhere
their velocities lie in the convex hull of
$(z_i-y)/h_s$ over minimizers $y$ of
$J(t,y)+(z_i-y)^2/(2h_s)$ on the finite spatial interval.
The initial lattice spacing is $\tau V^{1-1/12000}$. We retain labels divisible
by an integer $m_{\mathrm{lat}}$ satisfying
$V^{1/24000}/2\le m_{\mathrm{lat}}\le V^{1/24000}$. The observed portion
is the last $\tau$ units. In laboratory coordinates
$X_i=z_i+p(t-s)$.

On the observed portion retain finitely many path intervals $J_e$.
Write $z_e(t)=X_e(t)-p(t-s)$ for the selected path in the last
frame. The comparison values on its two sides are
$m_{e,\pm}(t)=\partial_y C_{h_s}(t,z_e(t)\pm\rho)$, with the
envelope formed on $[u_-,u_+]$. For $\epsilon=\pm1$ set
\[
 \Sigma_{e,\epsilon}(t)=
 \int_{u_-+9h_sV}^{u_+-9h_sV}
 \chi_{\mathrm{wing}}\big(\epsilon(y-z_e(t))\big)
 \big|u(t,y)-m_{e,\epsilon}(t)\big|^2\,dy,\qquad
 \Sigma_e=\Sigma_{e,-}+\Sigma_{e,+}.
\]
Here $\chi_{\mathrm{wing}}$ is a one-sided cutoff supported on $[8h_sV,12\rho/5]$
and equal to one on $[16h_sV,9\rho/4]$. The integration
interval belongs to the background and may extend beyond
the clamped walls. The estimates for transport and parameter
derivatives give, for a.e.\ active time,
\begin{equation}\label{c:active}
 q_e(t)\left(E_e'(t)+\frac{19}{200}\mathcal K_e(t)\right)
       \le f_0 V^{3-2/24000}
                   +g_0\frac{V}{\rho}\Sigma_e(t).
\end{equation}
The coefficient of $\mathcal K_e$ is the difference between
$19/100$ in \eqref{c:box} and $19/200$ used in the first line
of the energy calculation. The two other lines contribute to
the right side of \eqref{c:active}.
Here $f_0,g_0$ are chosen before $V$ and the path family.
The outward transport integral is bounded by a constant times
$(V/\rho)(\Sigma_e+12\cdot36^2\rho V^{2-2/24000})$.
The parameter term uses the bound on
$(|\dot m|+102|\dot a|)q_e\int\psi^2|R_1|$ from the two sample
equations. These estimates, \eqref{c:box}, and the first-line
bound yield \eqref{c:active}. We use this estimate on paths for which both side variances are
controlled and the required past times and spatial margins lie
within the observation region in the moving frame.

\paragraph{Path counts and variance estimates.}
Fix a strip whose width is a constant multiple of $V\tau$ in the last
frame. For every admissible lattice spacing and path family,
the path selection estimate proved in Lean gives a single family
of $N$ intervals satisfying both the count and the variance bounds. Put
$T_e=\{t\in J_e:a_0/2<a_e(t)<a_0\}$. For this same family we use
\begin{align}
 N V^2\rho&\lesssim\tau V^{3-1/24000},&
 \int_{J_e}\Sigma_e&\lesssim\tau\rho V^{2-2/24000},\notag\\
 E_e(\inf J_e)&\lesssim V^2\rho,&
 \sum_e\int_{T_e}E_e&\lesssim\tau\rho V^{2-1/24000}.
 \label{c:path}
\end{align}
The variance bound holds on each side separately. The initial
energy estimate follows from $|U-S|\le5V$ on a set of length
at most $4\rho$. For the last bound, take the path center as
a competitor for the phase. On $T_e$ the lower cutoff $a_0/4$
is inactive. This comparison gives
\[
 E_e(t)\le B_g h_s V^3+(2+12K_{\mathrm{ker}})\Sigma_e(t),
\]
where $K_{\mathrm{ker}}$ bounds the sampling density and $B_g$
depends only on the fixed profile and kernel. Integrating and
summing costs at most
\[
 C N\tau\big(h_s V^3+\rho V^{2-2/24000}\big)
 \lesssim\tau\rho V^{2-1/24000}.
\]
Here $h_sV/\rho=V^{-1/12000}$ and
$N\lesssim V^{1/24000}$ by \eqref{c:short} and the first line
of \eqref{c:path}. The sample equations also give
$|\dot a|\lesssim V^2/\rho$ a.e.

The lower cutoff in the definition of the objective ensures that
$E_e$ is absolutely continuous on $J_e$. Indeed, the path and
sample parameters are Lipschitz on each such interval. The bounds
on $\Phi$ and $y\Phi'(y)$ give a Lipschitz bound for the objective
uniform in the translate, which passes to its infimum.

Integrate \eqref{c:active} on each interval, using
$-qE'=-(qE)'+q'E$ and $|q'|\lesssim V^{1+10^{-6}}/\rho$.
The derivative $q'_e$ vanishes almost everywhere off $T_e$.
Thus the comparison of $E_e$ with the majorant is needed only on $T_e$.
The initial terms, the first term on the right and the sum of
the variances cost $O(\tau V^{3-1/24000})$. The last integral
in \eqref{c:path} bounds the terms involving $q'$ by
$O(\tau V^{3-1/24000+10^{-6}})$. Thus
\begin{equation}\label{c:curvature}
 \sum_e\int_{J_e}q_e\mathcal K_e
                 \le C_0\tau V^{3-1/28000}.
\end{equation}
To use \eqref{c:curvature} at a spatial point we must find a
retained path near it. We record the covering property used in
Lemma~\ref{c:coverage}. Write $b$ for the final time,
$s_0=b-2\tau$ and $z=X-p(t-s)$ for a path position in the last
frame. A coarse label is a multiple of $m_{\mathrm{lat}}$ among the labels
started in $[u_-+2hV,u_+-2hV]$ at $s_0$, with $u_\pm$ as in
\eqref{d:room}. Fix a strip $|x-(o+pt)|\le 3W_s$,
$W_s=4096\Gamma V\tau$, $\Gamma\ge1$. For each admissible
$m_{\mathrm{lat}}$ and path family the construction gives one finite family of
closed intervals $J_e\subset[b-\tau,b]$ and coarse paths $X_e$
in laboratory coordinates. It has the following properties.
\begin{itemize}
\item The estimates \eqref{c:path} hold, and \eqref{c:curvature}
holds for every choice of the measurable minimizing phases
described above on these intervals.
\item For $t\in J_e$, put $z=X_e(t)-p(t-s)$ and
$d_t=4\rho+2h_sV+V(t-s_0)$. Then
\[
 [z-d_t,z+d_t]\subset [u_-+2hV,u_+-2hV].
\]
For either sign separately, take any $v_1,v_2$ in
$z\pm[h_sV,5\rho/2+h_sV]$. If $y_i$ minimizes
$J(t,y)+(v_i-y)^2/(2h_s)$ over $[u_-,u_+]$, then
\[
 \left|\frac{v_1-y_1}{h_s}-\frac{v_2-y_2}{h_s}\right|
       \le 2V^{1-1/24000}.
\]
The minimizers may be chosen independently on that side.
\item At any $t\in[b-\tau,b]$, consider a coarse path at $X$
with $|X-(o+pt)|\le(12288\Gamma+1)V\tau$. Suppose every other
coarse path is either at $X$ or at distance at least $4\rho$,
and $|X-x|\le h_sV$ for some $x$ in the current closed wall
interval. Then $t\in J_e$ and $X_e(t)=X$ for some $e$.
\end{itemize}

In the last assertion the wall interval lies in the protected strip
$|x-Z(t)|\le3w$ of \KSappref{app:windows}. The paths need agree
only at the specified time. The covering property thus identifies
a member of the very family for which the variance, oscillation
and curvature estimates hold.

\subsection{Dissipation on a short deep interval}

The selection estimate above gives an integral in time for a family
of paths. The operator estimate must hold for all terminal tests.
We therefore select the exceptional times from the background
before choosing the test. The next two lemmas justify this order
and allow the same exceptional set throughout a time subdivision.

To pass from the nonlinear estimate to a linear operator bound,
use two new flank samples at each spatial point with radius
$R_f=V^{-1/3+2\cdot10^{-6}}$. Denote their mean and half difference
by $m_f,a_f$. Set $c_f=7\cdot10^{-10}$, $K_f=V^{1-c_f}$.
Define the smooth positive denominator
\[
 A_f=K_f\{1+\vartheta(a_f/K_f-1)(a_f/K_f-1)\},
\]
where $\vartheta$ increases smoothly from zero to one on $[0,1]$
and is constant outside. For $w$ use $1-3z^4/20$ on
$|z|\le31/25$, with $z=(U-m_f)/A_f$, smoothly joined to $17/20$
for $|z|\ge5/4$. Then
$1/2\le w\le1$. The radius $R_f$ is much smaller than $\rho$.
The larger radius selects the comparison profile. The smaller
one gives a single smooth weight throughout the interval, even
where the minimizing phase changes.

For the adjoint in reverse time, the measured function is
$Y=e^{B}w^{-1/2}P^*$, where $P^*$ is the unweighted backward
solution. The two coefficients in \eqref{c:form} are now
\begin{equation}\label{c:signed}
 A=B_x-\tfrac12(\log w)_x,\qquad
 Q=\tfrac12U_x-D_U B+\frac{D_Uw}{2w}.
\end{equation}
Indeed, reverse differentiation changes the sign of the time
derivative of the multiplier and the adjoint drift is
$\dx(UP^*)$. The squared mass has derivative
$2\mathcal Q(A,Q;Y)$ in reverse time. For weak solutions on each affine
time cell, the change of variables
in this identity includes the Jacobian of the moving interval.

Put $\lambda=4/3-\alpha-2\kappa$, $D_f=-(\log w)_x/2$ and
$\sigma=21/20000000$. Call a point \emph{weak} if
\[
 \begin{gathered}
 146D_f^4+36(D_f')^2\le V^\lambda/65536,\qquad
 72D_f^2\le V^{\lambda/2}/65536,\\
 |U_x/2+D_U w/(2w)|\le V^\lambda/65536 .
 \end{gathered}
\]
Use $C^2$ lattice cutoffs $\chi_j$ satisfying $\sum_j\chi_j^2=1$, with
$\chi_j(x)\ne0$ only if $|x-jR_f|<R_f$. At time $t$ the piece
to be tested is
\[
 P_j(t)=[L(t),L(t)+D(t)]\cap\{x:\chi_j(x)\ne0\}.
\]
We call it nonweak if the test fails at some point of $P_j(t)$.

\begin{lemma}[Coverage of nonweak pieces]\label{c:coverage}
Suppose the closed wall interval stays in the strip above during
a deep interval $[b-\tau,b]$. Let $B_*$ be the rough growth
constant plus one and set $L_*=B_* V^{4/3+4c_f}$. For sufficiently
large $V$ there is a choice of $m_{\mathrm{lat}}$, paths, retained intervals
and phases as above, together with a measurable set $\mathcal E$
of cost $L_*|\mathcal E|\le\eta\tau/2$, such that for every
$t\in[b-\tau,b]\setminus\mathcal E$ and every nonweak $P_j(t)$,
one can choose an index $e$ with $t\in\operatorname{int}J_e$
such that
\[
 \begin{gathered}
 |x-X_e(t)|\le h_sV\quad\text{for every nonweak }x\in P_j(t),\\
 a_e(t)\ge a_0,\qquad
 \mathcal K_e(t)<a_e(t)^3 V^{-30\sigma},\qquad
 |\zeta_e(t)-X_e(t)|\le\rho/2 .
 \end{gathered}
\]
The curvature here is computed with the selected phase $\zeta_e$.
\end{lemma}
\begin{proof}
Apply the marker selection estimate proved in Lean to the strip
with prefactor $4096B_*$ and exponent $4c_f$. The estimate on
close encounters gives $m_{\mathrm{lat}}$, the paths and a measurable set
$\mathcal E_1$ with $L_*|\mathcal E_1|\le\eta\tau/8$. Outside this
set each failure has a coarse marker within $h_sV$ whose measured
half jump is at least $a_0$. Every distinct coarse location is
more than $4\rho+2h_sV$ from this marker. Thus two failures on
one piece have the same marker location $X$, since their markers
are at most $2h_sV+2R_f$ apart and $R_f\le\rho$.

For these paths and this choice of $m_{\mathrm{lat}}$, take the retained family above, then
fix measurable minimizing phases on it. For any one failure
$x_*\in P_j(t)$ we have
\[
 |X-(o+pt)|\le h_sV+3W_s\le(12288\Gamma+1)V\tau .
\]
The covering property gives $e$ with $t\in J_e$ and $X_e(t)=X$.
Both flank samples depend only on this position at time $t$,
so $a_e(t)\ge a_0$. Thus distinct labels at the same location give the same half jump.

For this same family and choice of phases let
\[
 \mathcal E_2=\bigcup_e\{t\in J_e:a_e(t)\ge a_0,\quad
           \mathcal K_e(t)\ge a_e(t)^3V^{-30\sigma}\}.
\]
On each set in the union $q_e=1$. Summing the measure bounds
and using \eqref{c:curvature} gives
\[
 |\mathcal E_2|\le a_0^{-3}V^{30\sigma}
     \sum_e\int_{J_e}q_e\mathcal K_e
 \le 16^3 C_0\tau V^{-1/28000+3\cdot10^{-6}+30\sigma}.
\]
Since the last exponent is less than $-(4c_f+\alpha+2\kappa)$,
$L_*|\mathcal E_2|\le3\eta\tau/8$ for large $V$. Adjoin the
finitely many endpoints of the $J_e$ and of $[b-\tau,b]$ to
$\mathcal E_1\cup\mathcal E_2$ to form $\mathcal E$. The selected
phase is then minimizing at the indicated time, with the stated
displacement.
\end{proof}

Write $\nu=10^{-6}$, so $R_f=V^{-1/3+2\nu}$. The threshold
$a_0$ makes $q_e=1$, but $a_0/K_f=V^{-\nu+c_f}/16\to0$.
Failure of the weak test gives the stronger bound $a>3K_f$
needed to remove the floor near the fitted profile.

\begin{lemma}[Amplitude on a nonweak piece]\label{c:amplitude}
Fix a piece and an index as in Lemma~\ref{c:coverage}. Suppress
$t,e$ and write $X=X_e(t)$, $\zeta=\zeta_e(t)$, $a=k^3=a_e(t)$
and $m=m_e(t)$. For large $V$ one has $a>3K_f$. On the core
$|k(x-\zeta)|\le\log V$,
\[
 |m_f(x)-m|+|a_f(x)-a|\lesssim a V^{-2\nu}.
\]
At every site with $|a_f(x)-a|\le E\le a/4$ the identity
$A_f=a_f$ holds in a spatial neighborhood of $x$.
\end{lemma}
\begin{proof}
Choose $x_*\in P_j(t)$ where the test fails. Every $x\in P_j(t)$
satisfies $|x-X|\le h_sV+2R_f$ by the diameter bound. Set
\[
 y=k(x-\zeta),\qquad F(y)=\frac{U(t,x)-m}{a}-\Phi(y).
\]
The two large samples give $|m-p|+a\le V$. On the interval in
$y$ corresponding to $|x-X|\le\rho$, where $\psi=1$, we have
\[
 \|F\|_\infty\lesssim V^\nu,\qquad
 \en{F''}^2\le a^{-3}\mathcal K_e(t)< V^{-30\sigma},\qquad
 \|F^{(6)}\|_\infty\lesssim V^{3\nu}.
\]
Indeed, $a^2k^3=a^3$ in the curvature integral. The protected
past gives $|\partial_x^6 U|\lesssim V^3$, and $ak^6=a^3$.
The profile equation and \eqref{c:profile} bound $\Phi^{(6)}$.
The past is available throughout this region by \eqref{d:room}
and the margins above, even if the region crosses a wall.

For $|x-X|\le3\rho/4$ we can move a distance $M=V^{5\nu}$
to the right in the $y$ variable and stay on the plateau,
since $M/k\le1$ for large $V$. Taylor's formula gives
\[
 |F'(y)|\lesssim V^\nu/M+M^{1/2}V^{-15\sigma}
                 \lesssim V^{-4\nu}.
\]
On the shorter interval $[y,y+r]$, $r=V^{-4\nu}$, expand
$F''$ to degree three. Rescaling to $[0,1]$ and bounding each
polynomial coefficient by a constant times the $L^2$ norm of
the polynomial gives, for $2\le i\le4$,
\[
 |F^{(i)}(y)|\lesssim
       r^{3/2-i}V^{-15\sigma}+r^{6-i}V^{3\nu}
       \lesssim V^{-5\nu}.
\]
Here the Taylor remainder for $F''$ is $O(r^4V^{3\nu})$.

Suppose $a\le3K_f$. Since $|x_*-X|\le h_sV\le\rho/2$,
these estimates apply at $y_*=k(x_*-\zeta)$. In the core,
\eqref{c:profile} and the derivative bounds for $F$ give
$|\partial_x^i U(t,x_*)|\lesssim a^{1+i/3}$ for $1\le i\le4$.
Outside the core $|\Phi^{(i)}(y_*)|\lesssim V^{-1/3}$, so the
bound there is $O(V^{1+i/3-4\nu})$, even using only $a\le V$.
In both cases
\[
 |\partial_x^i U(t,x_*)|\lesssim K_f^{1+i/3},\qquad 1\le i\le4 .
\]

To see why this implies the weak test, differentiation of the
sample kernels costs $O(V/R_f^i)$ for $i=1,2$, using
$|U-p|\le V$ on their supports. The first two derivatives of
the floor as a function of $a_f$ are $O(1)$ and $O(K_f^{-1})$.
Since $V/R_f\le K_f^{4/3}$ and $V/R_f^2\le K_f^{5/3}$, the
chain rule gives $|D_f|\lesssim K_f^{1/3}$ and
$|D_f'|\lesssim K_f^{2/3}$ at $x_*$. Here $A_f\ge K_f$,
and derivatives of the weight profile vanish for $|z|\ge5/4$.
In the frame of speed $p$, integrating the equation against
either kernel gives
\[
 |D_U m_f|+|D_U a_f|
 \lesssim V(R_f^{-4}+R_f^{-2})+V^2/R_f .
\]
The last term bounds both the differentiated flux and the drift
relative to $p$. Using $D_U U=-U_{xxxx}-U_{xx}$ yields
\[
 |U_x/2+D_Uw/(2w)|\lesssim K_f^{4/3}+V^{4/3+c_f-2\nu}.
\]
Since $\alpha+2\kappa<\min\{4c_f/3,2\nu-c_f\}$, these bounds
imply all three weak inequalities for large $V$, contradicting
the choice of $x_*$. This proves $a>3K_f$.

It remains to compare the two samples. For $|y|\le3V^{2\nu}$
we have $|F(y)-F(0)|\lesssim V^{-2\nu}$ by the bound on $F'$
and $|\zeta-X|\le\rho/2$. Stationarity gives
$\int\psi(\zeta+y/k)^2\Phi'(y)F(y)\,dy=0$. The cutoff is one
on this range, and the omitted tails are exponentially small
by \eqref{c:profile} and $|F|\lesssim V^\nu$ on the support.
Since $\int\Phi'=-2$, we obtain $|F(0)|\lesssim V^{-2\nu}$.
Now $16^{-1/3}V^{5\nu/3}\le kR_f\le V^{2\nu}$. For any core
point, the two sample supports thus lie in $|y|\le3V^{2\nu}$
with $|y|\ge kR_f-\log V$ and opposite signs. The two samples
are $m+a$ and $m-a$, respectively, up to $O(aV^{-2\nu})$ by
\eqref{c:profile}. This proves the core estimate.

Finally, at any site satisfying the stated error bound,
$a_f(x)\ge3a/4>9K_f/4>2K_f$. By continuity the last strict
inequality persists locally in space, where the floor formula
gives $A_f=a_f$ with all spatial derivatives.
\end{proof}

\paragraph{From profile fit to dissipation.}
Fix the profile of Lemma~\ref{c:frozen} and $\Gamma\ge1$. Suppose
the closed wall interval stays in the stated strip and its interior
satisfies $\Delta_i\ge hV^{2-\kappa}/2$. For a real clamped
$H^2$ test $P^*$ put $X_j=\chi_j e^Bw^{-1/2}P^*$, extended by
zero across the walls. There is an $\epsilon>0$ independent of
$V$, the number of inherited layers, the paths and the test such
that for all sufficiently large $V$, at almost every $t$ outside
$\mathcal E$, the following holds for every $j$ and every such test.
\begin{equation}\label{c:patch}
 \mathcal Q(A,Q;X_j)+4\epsilon\en{X_j''}^2
                       \le-\eta\en{X_j}^2,\qquad
             0<4\epsilon\le1/4 .
\end{equation}
On weak pieces the three pointwise bounds give this estimate
with $1/4$ in place of $4\epsilon$. On a nonweak piece the
fit must work for all these tests at once. Use the index from
Lemma~\ref{c:coverage} with its two one-sided bounds,
its spatial margins and its minimizing phase. In particular
$\mathcal K_e<a_e^3V^{-30\sigma}$ is evaluated at this very phase.
Lemma~\ref{c:amplitude}
identifies the denominator on the core. In the variable
$y=k(x-\zeta)$ the normalized velocity and its first four
derivatives there differ from the corresponding profile values
by $O(V^{-2\nu})$. The fixed weighted form in
Lemma~\ref{c:frozen} controls both center traces and the
curvature. Outside the core one uses the derivative estimates
above and the tail in \eqref{c:profile}, retaining the smooth
floor wherever the sampling error is uncontrolled.
Here we use the local quadratic form estimate proved in Lean
(Table~\ref{tab:bridges}, third row). It includes the mixed terms
with $B_x$ and holds uniformly over clamped tests and the finite
list of inherited weights.

To sum \eqref{c:patch}, hold $A,Q$ fixed and abbreviate
$\mathcal Q(A,Q;Y)$ to $\mathcal Q(Y)$. On the wall interval
$\sum_j\chi_j^2=1$. Put
\[
 a_\chi=\sum_j(\chi_j')^2,\qquad
 b_\chi=\sum_j\chi_j'\chi_j'',\qquad
 c_\chi=\sum_j(\chi_j'')^2 .
\]
Using $\sum_j\chi_j\chi_j'=0$ and
$\sum_j\chi_j\chi_j''=-a_\chi$, expansion of \eqref{c:form}
gives
\begin{align*}
 \sum_j\mathcal Q(X_j)-\mathcal Q(Y)
 =\int\big[&-4a_\chi(Y')^2-c_\chi Y^2-4b_\chi YY'
                  +2a_\chi YY''\\
           &+6a_\chi A^2Y^2+a_\chi Y^2\big]\,dx .
\end{align*}
The two fourth-order squares contribute $+2a_\chi A^2Y^2$
and $+4a_\chi A^2Y^2$. Their sum has the favorable sign when
solving for $\mathcal Q(Y)$, so no upper bound on the inherited
gradient is needed here. Bounded overlap gives
$a_\chi\lesssim R_f^{-2}$, $|b_\chi|\lesssim R_f^{-3}$ and
$c_\chi\lesssim R_f^{-4}$. By $\en{Y'}^2\le\en Y\en{Y''}$
and Young's inequality the first line costs at most
$\epsilon\en{Y''}^2+C_\epsilon R_f^{-4}\en Y^2$.
Also $\sum_j\chi_j X_j''=Y''-a_\chi Y$, whence
\[
 \sum_j\en{X_j''}^2\ge\en{Y''-a_\chi Y}^2
          \ge\tfrac12\en{Y''}^2-C R_f^{-4}\en Y^2 .
\]
Since $R_f^{-4}/V^\lambda=V^{-8\nu+\alpha+2\kappa}\to0$,
the sum of \eqref{c:patch} yields
$\mathcal Q(Y)+\epsilon\en{Y''}^2\le-(\eta/2)\en Y^2$.

Evolve a fixed terminal test backwards over the whole subdivision.
Apply the last inequality outside $\mathcal E$ and the rough
energy bound on $\mathcal E$. Its squared measured mass $\mathcal M$
satisfies, for almost every reverse time on each cell,
\[
 \frac{d\mathcal M}{dr}
    \le (L_*\KSind_{\mathcal E}(t)-\eta)\mathcal M,\qquad
         t=t_{\mathrm{right}}-r,\qquad L_*|\mathcal E|\le\eta\tau/2 .
\]
The extra unit in $B_*$ covers $\eta\le V^{4/3+4c_f}$ on the
exceptional set.
The time integral is
taken only once over all the cells traversed by the same terminal
test. The measured masses agree at each junction. At the two
outer endpoints $1/2\le w\le1$ gives
$\|\mathcal U_i^*f\|_2^2\le2e^{-\eta\tau/2}\|f\|_2^2$.
Putting $G=\eta\tau/8$ and taking $2\log18\le G$ proves
$\|\mathcal U_i\|\le e^{-G}$ on the localized strip.

\begin{lemma}[Deep propagation]\label{c:deep}
Fix $c_t>0$. Above a fixed amplitude threshold, for every
admissible deep interval of \KSappref{app:windows} the
operator in \eqref{d:flow} has norm at most $1$ over a complete
interval of length $\tau$, and at most $\exp(H_i)$ over a
complete interval of length $H_i=c_tV^{d-\kappa}$.
\end{lemma}
\begin{proof}
The spatial comparison of \KSappref{app:windows}, applied
with $k_s^3=2V$ and width parameter $W_s$, removes the restriction
to a single strip. We use only the rough energy estimate and the
comparison of nearby and distant cells, independently of the
induction in Proposition~\ref{d:step}. On a time interval of length
$\tau$ this gives the bound
\[
 9\big(e^{-G}+F e^{-k_s W_s/16}\big)\le e^{-G/2}\le1.
\]
Here $F$ is fixed before $V$. Indeed, $G\to\infty$ and
$k_sW_s/G\to\infty$. The extra $G$ in
$\Gamma k_s^4\tau+G+\log2\le k_s W_s/4$ makes the far blocks small on the same scale.

Subdivide a deep interval of length $H_i$ into complete intervals
of length $\tau$ and a final portion of length less than $\tau$.
The depth condition persists on each restriction. The comparison
uses the same weights at all common endpoints. The logarithmic
cost of the final portion is at most
$\Gamma(2V)^{4/3}\tau/2\le H_i$ at large $V$ by the rough energy bound.
Multiplying the subinterval bounds gives $\exp(H_i)$, since
each complete interval contributes a factor at most one.
\end{proof}

%% file: app-windows.tex
\KSappendix{Moving intervals and passage to the line}\label{app:windows}

To sum the rates in Section~\ref{sec:propagation} we must pass
from moving subintervals to their parent with coefficient one on
the inherited rate. Each subinterval uses the same background
$U=2\phi_x$ in a different Galilean frame. We keep the earlier
weights in the evolution of $P$ so that at each common time
endpoint the change of norm cancels. Proposition~\ref{d:step}
gives the resulting estimate for a complete time interval.
Lemma~\ref{d:line} transfers the bound of Proposition~\ref{prop:cost}
to the line and recovers the initial trace at time $2$.

\subsection{The intervals in the induction}\label{d:domains}

Put $V_i=V_0^{(1-g)^i}$, $V_0\ge1$, with $d,\kappa,\alpha,g$
as in \eqref{eq:parameters} below. At level $i$ set
\begin{equation}\label{d:scales}
 V=V_i,\quad V_+=V_{i+1},\quad h=V^d,\quad
 H_i=c_t V^{d-\kappa},\quad W=c_x V^{d+1-\kappa}.
\end{equation}
Here $h$ is the time needed to trace back a supporting parabola,
whereas $H_i$ is the propagation time. The background must also
be known beyond the moving walls, since a contact can lie outside
the interval on which we propagate $P$.

To define a protected interval at amplitude $V$, fix a time
interval, a constant speed $p$, a reference time $s$, a moving
center $Z(t)$ and a radius parameter $w$. In the frame
$y=x-p(t-s)$ there is a fixed spatial interval $[u_-,u_+]$
on which we form \eqref{c:chord}. For $|x-Z(t)|\le3w$ and
$r=V^{-1/3}$ we require
\begin{align}
 &t-h-4r^4>0,\qquad u_-+8hV<y<u_+-8hV,\notag\\
 &|U(\sigma,z+p(\sigma-s))-p|\le V
 \quad\left\{\begin{array}{l}
 t-h-4r^4\le\sigma\le t,\\
 u_--8r\le z\le u_++8r .
 \end{array}\right. \label{d:room}
\end{align}
The observation interval must contain this range of times.
For $|x-Z(t)|\le4w+4hV$ we also require
\[
 |U(t+r^4 a,x+pr^4a+rb)-p|\le V
       \qquad(-4\le a\le0,\ |b|\le8).
\]
The last condition locates the past of possible
feet, including those outside the propagation interval. The weak
material derivative identity is used on the interior
strip where these margins hold.

The propagation interval is $I(t)=(L(t),L(t)+D(t))$ with $D>0$.
It has continuous piecewise affine walls and convex space-time
interior. A level $i$ interval has a list of protected intervals
of levels $0,\ldots,i$ for this same background. Its closed
space-time strip lies in each of their closed time ranges and
each strip $|x-Z_j(t)|\le3w_j$. Thus the old functions
$b_j=\theta_j\Delta_j/2$ in physical coordinates remain available.
Write $B_i=\sum_{j=0}^i b_j$ and
\begin{equation}\label{d:flow}
 \mathcal U_i(b,a)=e^{-B_i(b)} S_I(b,a)e^{B_i(a)},
\end{equation}
where $S_I$ is the evolution for \eqref{eq:linP} with $P=P_x=0$
at both walls. A bound at level $i$
is required for every such interval and every admissible time
subdivision. A \emph{deep} interval has in addition
$\Delta_i(t,x)\ge hV^{2-\kappa}/2$ at every interior point.

\begin{proposition}[Transfer over one complete interval]\label{d:step}
There are $c_t>0$, $K_0,q_0\ge0$ and $m_0>1$ independent of
$i$, $V_0$, the solution and the walls with the following property.
Suppose $V,V_+\ge m_0$ and $r_{\mathrm{in}}\ge0$. Assume the bound
$\exp(r_{\mathrm{in}}H_i)$ on all deep intervals of level $i$ and length
$H_i$, and $\exp(r_{\mathrm{in}}H_{i+1})$ on all intervals of level $i+1$
and length $H_{i+1}$. Then for every level $i$ interval of
length $H_i$,
\begin{equation}\label{d:transfer}
 \begin{split}
  \|\mathcal U_i(b,a)\|&\le \exp(r_{\mathrm{in}}H_i+F_i),\\
  F_i&=\log(9+432\cdot192K_0)
      +\tfrac14 V_+^{d+4/3-\alpha}+q_0 V^{4/3}H_{i+1}.
 \end{split}
\end{equation}
\end{proposition}

For $r_{\mathrm{in}}\ge1$, Lemma~\ref{c:deep} supplies the first
hypothesis after increasing the lower amplitude threshold. To
apply either hypothesis we localize near each output cell. The
gap at one terminal point determines which bound applies on the
entire moving subinterval.

\subsection{Choosing the moving subintervals}

Choose $\Gamma\ge1$ large enough for the forward and adjoint
energy estimates below. The constants $c_t,c_x$ can then be chosen
so that
\begin{equation}\label{d:constants}
 64c_t\le1,\quad256c_x\le1,\quad
 2064c_t\le c_x,\quad16\Gamma c_t\le c_x .
\end{equation}
They can be decreased further to accommodate the local height
increment bound. Set $T=H_i$, $b=a+T$, $\ell=W/4$ and
$k^3=2V$. The last two inequalities in \eqref{d:constants}
ensure, for sufficiently large $V$,
\begin{equation}\label{d:separate}
 1032 k^4 T\le kW,\qquad 8\Gamma k^4 T\le kW,\qquad
 \Gamma k^4 T+\log2\le k\ell .
\end{equation}
The last inequality uses $kW\to\infty$.
At both endpoints partition the interval into its intersections
with $pt+[j\ell,(j+1)\ell)$, $j\in\mathbb Z$. Keep the cells
of positive length. For an output cell with index $j$ let
$G=pb+(j+1/2)\ell$. Even when a wall passes through this cell
there exists a point $x_0$ in the interior of the parent interval
at time $b$ within $\ell/2$ of $G$. We include this displacement in the spatial error below.

For the last gap at $(b,x_0)$ use the threshold $\Xi=hV^{2-\kappa}$.

\paragraph{A deep terminal point.}
If $\Delta_i(b,x_0)\ge\Xi$, use the frame of speed $p$.
Fix the two spatial positions of its terminal contacts in this
frame. Their chord at earlier times is an admissible competitor
for \eqref{c:chord}. The estimate $|J_t|\le C V^2$ on the
buffered interval follows from the positive-time local derivative
bounds and $J_t=e-u^2/2$. The gap at the same spatial position
therefore decreases by at most $2CV^2 T$ when traced back to
any time in $[a,b]$. Its spatial Lipschitz bound is $2V$, so the
additional loss in passing to any point within $3W$ of the
translated center is at most $8VW$. We can arrange
$2CV^2 T+8VW\le\Xi/2$. In this case the entire strip
$|x-G-p(t-b)|\le3W$ has gap at least $\Xi/2$.
Fixing the comparison chord allows the minimizing contacts to change with time.

\paragraph{A shallow terminal point.}
Suppose $\Delta_i(b,x_0)\le\Xi$. Write $y_0=x_0-p(b-s)$
and $\sigma=V^{-\kappa}$. Let $\xi$ be the slope of a supporting
line to the convex envelope of $J(b,y)+y^2/(2h)$ at $y_0$.
Set $q=\xi-y_0/h$. Then $|q|\le V$ and
\[
 J(b,y)\ge J(b,y_0)-\Delta_i(b,x_0)
                  +q(y-y_0)-(y-y_0)^2/(2h).
\]
For example, when the point is inside a gap, $q$ is the
barycentric mean of the two contact velocities in this frame.
At an earlier time $t$ the same lower parabola, decreased by
$CV^2(b-t)$, is a lower bound for $J(t,\cdot)$ on $[u_-,u_+]$.
Its deficit at $y$ is at most
\[
 \Delta_i(b,x_0)+2CV^2(b-t)+2V|y-y_0|+(y-y_0)^2/(2h).
\]

We need a single frame with a smaller bound on the relative speed
throughout a neighborhood of the terminal point. For $\delta>0$ write
\[
 \mathcal T_\delta(q)=\{(t,x):0\le b-t\le\delta h\sigma,\quad
 |x-x_0-(p+q)(t-b)|\le\delta hV\sigma\}.
\]
Use $[b-h,b]$ for the comparison. It starts before the
propagation interval $[b-T,b]$. Condition \eqref{d:room} supplies
$b-h-4r^4>0$, the velocity bound on the enlarged rectangle,
and a spatial margin of $8hV$ at $y_0$, twice the required
$4hV$. Under these hypotheses and
$\Delta_i(b,x_0)\le hV^2\sigma$,
the shallow-gap estimate proved in Lean (Table~\ref{tab:bridges},
last row) gives a single $q$ with
$|q|\le V$ such that
\begin{equation}\label{d:shallow}
 |U(t,x)-p-q|\le V^{1-\kappa/1000}
 \qquad\big((t,x)\in\mathcal T_{1/16}(q)\big).
\end{equation}
To see how the local mass estimate gives the power in \eqref{d:shallow}, put $r=V^{-1/3}$, $L=V^{\kappa/20}$.
Then $h=r^4V^{j_*}$ with $j_*=d+4/3>211\kappa/200$, as required
in the comparison. The bound $V$ keeps the minimizers in the
observation rectangle. We keep the supporting slope fixed.
Indeed, in the coordinate $z=x-(p+q)(t-s)$,
\[
 z-\big(y_0-q(b-s)\big)=x-x_0-(p+q)(t-b).
\]
The same $q$ therefore centers the tube at every time, before
any point in it is chosen. In this frame the height
increment estimates on both sides give the local mass bound
\[
 \left(\frac r{k_0}\right)^5
 \int_{x-rL/2}^{x+rL/2}|U(t,y)-p-q|^2\,dy\le1,
 \qquad (t,x)\in\mathcal T_{1/8}(q),
\]
where $k_0=K L^{1/6}$ with $K$ fixed.

The local mass contraction for the fixed parent interval supplies
a fixed $0<c\le1$. Set $d_0=\min\{1/4,c^4\}$ and $\ell_0=cd_0^5$,
so $d_0^{21}\le\ell_0^4$. Choose the stopping threshold $F_*$ large
enough that $d_0\ell_0F_*\ge1$.
At step $m$ put $k_m=d_0^m k_0$ and
$R_m=(d_0\ell_0)^m k_0L/2$. The mass bound then has prefactor
$(r/k_m)^5$ and radius $rR_m/k_m$. The iteration in Lean bounds the
total losses in time and space by $h\sigma/16$ and $hV\sigma/16$,
respectively,
up to the first $n$ with $R_n<F_*$.
Thus the mass estimate at step $n$ holds throughout
$\mathcal T_{1/16}(q)$. For large $V$ we have $n\ge1$, so
$R_n\ge d_0\ell_0 F_*\ge1$. Moreover,
\[
 k_n^{25}\le k_0^{25}(d_0\ell_0)^{4n}
    \le C k_0^{21}L^{-4}=C K^{21}L^{-1/2}.
\]
Hence $k_n\le1$ for large $V$, and $R_n/k_n\ge1$.
Fix $(t,x)\in\mathcal T_{1/16}(q)$ and put
$f(z)=r^3(U(t,x+rz)-p-q)$. Since $rR_n/k_n\ge r$,
the change of variables $y=x+rz$ gives
$\int_{-1}^1 f^2\le k_n^5$. The parent derivative estimate
gives $|f'|\le J$ on $[-1,1]$ for a fixed $J\ge1$, while
\eqref{d:room} and $|q|\le V$ give $|f(0)|\le2$. Integrating
over $|z|\le |f(0)|/(2J)$ gives $|f(0)|^3\le4J k_n^5$. Raising this inequality
to the fifth power and using the bound on $k_n^{25}$ yields
\[
 r^3|U(t,x)-p-q|\le E L^{-1/30}
 \quad\Longrightarrow\quad
 |U(t,x)-p-q|\le E V^{1-\kappa/600}
                  \le V^{1-\kappa/1000}
\]
for all sufficiently large $V$. The constant $E$ is independent of
$V$ and of $(t,x)$, so the last inequality holds on the whole tube.

Put $u=p+q$ and $r_+=V_+^{-1/3}$. Since $g=\kappa/2000$,
\eqref{d:shallow} gives $|U-u|\le V_+=V^{1-g}$ throughout the
region needed for the next level,
\begin{equation}\label{d:newroom}
 \begin{gathered}
 b-T-8V_+^{d+2/3}-4r_+^4\le t\le b,\\
 |x-G-u(t-b)|\le4W+8V_+^{d+5/3}+8r_+ .
 \end{gathered}
\end{equation}
Indeed $(1-g)(d+2/3)<d-\kappa$ and
$(1-g)(d+5/3)<d+1-\kappa$ since $dg>4+\kappa$.
For large $V$ the extra time and spatial margins beyond $T$
and $4W$ are at most $h\sigma/64$ and $hV\sigma/64$,
respectively. Since $|G-x_0|\le W$, \eqref{d:constants}
gives $T+h\sigma/64\le h\sigma/16$ and
$5W+hV\sigma/64\le hV\sigma/16$. Thus \eqref{d:newroom}
lies in $\mathcal T_{1/16}(q)$.
This provides a protected layer at amplitude $V_+$ for the entire
parent time interval, with reference time $b$ and center
$G+u(t-b)$. Even the first complete window has the past required
by \eqref{d:room}.

\paragraph{Clipping the strip.}
In the deep case set $u=p$. In either case take the intersection
\begin{equation}\label{d:clip}
 I_j(t)=I(t)\cap\big(G+u(t-b)-3W,\ G+u(t-b)+3W\big).
\end{equation}
This construction is needed only for an output $j$ with a
nonempty input cell of index $l$ satisfying $|j-l|\le1$.
Every point of that input cell is at most
$3\ell/2+|u-p|T\le3W/8+W/4<W$ from the new center at $a$.
At $b$ the output cell is within $\ell/2$ of $G$. The intersection
has positive length at both times. Convexity in space-time,
applied to interior points in the two end slices, gives positive
length at every intermediate time. The new walls are maxima and
minima of finitely many affine pieces. Every inherited condition
persists on the intersection. The deep case keeps the old list
of weights. The shallow case appends its one new layer.

\subsection{Evolution and comparison at common walls}

We will compare the two evolutions by pairing a forward solution
on the subinterval with an adjoint solution on the parent.
On an affine piece write $L(t)=l+v_1(t-a)$,
$D(t)=d_1+e_1(t-a)$ and identify $L^2(I(t))$ isometrically
with $L^2(0,1)$ by
\[
 f(t,y)=\sqrt{D(t)}\,P(t,L(t)+D(t)y).
\]
The clamped form domain is $H^2_0(0,1)$. The equation becomes
\begin{equation}\label{d:wall}
 f_t=-D^{-4}f_{yyyy}-D^{-2}f_{yy}
       +\frac{v_1+e_1y-U(t,L+Dy)}{D}f_y+\frac{e_1}{2D}f .
\end{equation}
In the norm identity the $e_1$ term cancels the derivative of
$e_1 y/D$ in the drift. For fixed walls on a compact time cell,
$D$ is bounded below by a positive number. The negative fourth
order form bounds the curvature in $L^2$ in time, and the lower
order terms are bounded by a fraction of this form plus a fixed
multiple of the mass. Testing finite-dimensional approximations
in this way, passing to weak limits in the linear equation and
using the same estimate for differences gives the forward
evolution. The time-reversed adjoint has the same form domain.
The endpoint pairing identifies its operator with the Hilbert
adjoint. We use the weak existence and trace theorems proved in Lean
on each affine cell. The local bound on $U_x$ enters only the
construction of the evolution on that cell.

Take a common subdivision containing all wall breakpoints, all
desired child time cuts and enough additional points for each wall
to move by at most one per cell. There are finitely many retained output
cells, so one refinement
works for all of them. Uniqueness identifies the refined parent
evolution with the original one.
In particular no constant for passage between coordinates appears
at subdivision points.

Fix one near pair. For the comparison only, write $B=B_i$ on both
intervals. Let $F$ denote the weighted forward solution on $I_j$
and $Z$ the dual weighted backward solution on $I$. The corresponding
unweighted solutions are $e^B F$ and $e^{-B}Z$. Set
$D_\pm=\dx\pm B_x$. The conjugated form on the common domain is
\[
 \mathfrak a(F,Z)=-\langle D_+^2 F,D_-^2 Z\rangle
       +\langle D_+F,D_- Z\rangle
       -\langle U F_x,Z\rangle-\langle(D_U B)F,Z\rangle .
\]
Fix $\chi_0\in C_c^\infty(\R)$ with $0\le\chi_0\le1$, equal to
one on $[-1,1]$ and zero outside $[-2,2]$. Set
$\chi(t,x)=\chi_0((x-G-u(t-b))/W)$. Multiplying
the parent test by $\chi$ produces a clamped child test. At a new
boundary $\chi$ vanishes in a neighborhood. At an inherited wall
the two parent traces vanish. Conversely the zero extension of
the clamped child belongs to the parent form domain, since both
its value and its first derivative vanish at the cut. These facts
also justify the following calculation if the two walls agree for
a time interval.

In physical coordinates the derivative of $\langle\chi F,Z\rangle$
is $\mathfrak a(F,\chi Z)-\mathfrak a(\chi F,Z)
+\langle\chi_t F,Z\rangle$. Expanding gives
\begin{align}
 &-\langle D_+^2 F,2\chi' D_-Z+\chi''Z\rangle
       +\langle 2\chi' D_+F+\chi''F,D_-^2 Z\rangle\notag\\
 &\quad+\langle\chi' D_+F,Z\rangle
       -\langle F,\chi'D_-Z\rangle
       +\langle(U-u)\chi' F,Z\rangle .
 \label{d:comm}
\end{align}
The term with $D_U B$ cancels. In the two unit coordinates one
must differentiate the change of coordinates as well. The
Jacobian terms in \eqref{d:wall} and the relative wall velocities
cancel exactly.
The weak version of \eqref{d:comm} uses at most two derivatives
of either test and follows by integration on the affine pieces.
The pairings agree at their common endpoints. Since $\chi=1$ on
both prescribed end cells, integration gives the difference
of the two matrix elements in the inherited weight.

\subsection{Bounds on the commutator and on distant cells}

Both the distant cells and the error from clipping are controlled
by exponential weights. Their energy estimates must be uniform
over the earlier layers. Write $d_j=(\Delta_j)_x$ and
$\mathcal D=\sum_{j\le i}\theta_j d_j^2$. By H\"older,
\[
 16|B_x|^4\le
  \mathcal D\left(\sum_{j\le i}\theta_j|d_j|^{2/3}\right)^3,
 \qquad
 \sum_{j\le i}\theta_j|d_j|^{2/3}
       \le 2^{2/3}\sum_{j\le i}V_j^{-\alpha}.
\]
The last sum is at most $2V^{-\alpha}$ above a fixed threshold
by the same backwards geometric estimate as for $\sum_j\theta_j$.
Thus an arbitrarily large fixed multiple of $|B_x|^4$ can be
absorbed into $\mathcal D/4$. Indeed, the squared gradients in
\eqref{eq:material} contribute $-\mathcal D/4$ to $-D_U B$ in
\eqref{c:form}. For a linear exponential tilt with slope $\beta$ we use
\[
 513(B_x+\beta)^4\le\mathcal D/8+4104\beta^4 .
\]
Also $(\Delta_j)_{xx}=U_x+1/h_j$ in the gaps and vanishes a.e.\
on the contact set. The derivative on the right is evaluated
at the current point for every layer. It follows that
$|B_{xx}|\lesssim V^{2/3-\alpha}$ there, independently of the
largest amplitude.

The positive term containing $(B_x+\beta)Y'$ in
\eqref{c:form} can be estimated without a uniform bound for
$B_x$. If $A=B_x+\beta$, integration by parts gives
\[
 \int A^2(Y')^2=-\int A^2YY''-2\int AA'YY' .
\]
Cauchy--Schwarz and absorption bound this by a small fraction of
$\en{Y''}^2$ and a fixed multiple of
$\int(A^4+(A')^2)Y^2$. The material cost of a tilt
$\beta(x-o-ut)$ is at most $|\beta||U-u|\le k^4$ for
$|\beta|\le k$. Indeed $|p-u|\le V$ and the parent has
$|U-p|\le V$. These estimates and the foot bounds of
\KSappref{app:geometry} give a rough growth rate of order
$k^4$ on both domains without using the depth condition.

We give the operator estimates used in the comparison. First
the adjoint on the parent, tested with the two slopes $\pm k$ in
the frame of speed $p$, gives for input and output cells $l,j$
with $|j-l|\ge2$
\begin{equation}\label{d:far}
 \|\KSind_j\mathcal U_i(b,a)\KSind_l\|
  \le \exp\big(\Gamma k^4 T-k\ell(|j-l|-1)\big)
  \le 2^{-(|j-l|-1)}.
\end{equation}
Put $\omega(t,x)=k\,\KSsgn(j-l)(x-pt)$, increasing
from the input cell to the output cell. For a test $g$ supported
on the output cell the adjoint estimate reads
\[
 \|e^{-\omega(a,\cdot)}\mathcal U_i(b,a)^*g\|_2
 \le e^{\Gamma k^4 T}\|e^{-\omega(b,\cdot)}g\|_2 .
\]
The infimum of $\omega(b,\cdot)$ on cell $j$ exceeds the supremum
of $\omega(a,\cdot)$ on cell $l$ by at least $k\ell(|j-l|-1)$.
Restriction to cell $l$, duality and \eqref{d:separate} now yield
\eqref{d:far}.

For a near pair the derivatives of $\chi$ in \eqref{d:comm}
are supported at distance between $W$ and $2W$ from the axis
of \eqref{d:clip}. Let $h_0\le3W/4$ bound the distance of the
output support from that axis, and take $K_0$ to bound both
derivatives of $\chi_0$ through order two. Denote by $S_j^B$
the child evolution conjugated by the inherited $B$ alone, with
the endpoint inclusion and restriction understood. The estimate
for the difference of matrix elements, for unit data on the
chosen end cells, is
\begin{align}
 |\langle(S_j^B-\mathcal U_i)f,z\rangle|
 &\le 192\left((6+k)\frac{K_0}{W}+\frac{2K_0}{W^2}\right)
             e^{\Gamma k^4T-k(W-h_0)} \notag\\
 &\le 144\cdot192K_0\, e^{-kW/16}=:\delta_W .
 \label{d:shell}
\end{align}
For the first inequality use the forward energy in the inherited
weight on the child and the backward energy on the parent with
both signs of the tilt about the axis of speed $u$. These tilts
are normalized
at the two ends of the terminal support. On each half of the
support of $\chi'$ or $\chi''$ one of them gives the factor
$e^{-k(W-h_0)}$. The products in \eqref{d:comm} are then
bounded by Cauchy--Schwarz in space and time. In physical coordinates
the child estimate uses the sum of the
$L^2$ norms of $F,D_+F,D_+^2F$. For each of the two tilts, the
parent estimate uses the norms of $Z,D_-Z,D_-^2Z$ with coefficients $k^2,1,1$, respectively,
multiplying each function by the exponential tilt after taking
the indicated derivatives. In the drift term $|U-u|\le k^3$,
the factor $k^2$ on the parent absorbs two powers of $k$.
This leaves the factor $k$ in $(6+k)K_0/W$.

Write $J_F$ for the sum of the three norms on the child interval.
On each fine time cell the forward energy estimate bounds the
terminal squared norm plus $\tfrac1{192}\int J_F^2\,dt$ by the
initial squared norm times
$e^{\Gamma k^4\Delta t}$. Its backward counterpart uses the
same terminal test throughout the grid. Multiplication by the
integrating factor before adding the inequalities cancels the
intermediate energies. Applying these estimates to the integral of \eqref{d:comm} gives
the first inequality of \eqref{d:shell}, including the factor
$192$. This calculation includes derivatives of the tilt in the
adjoint tests. In the second inequality use
$\Gamma k^4T\le kW/8$, $W-h_0\ge W/4$ and $W\ge1$.
The factor linear in $k$ is absorbed in the remaining
exponential.
Thus the error $\delta_W$ is counted once over the full interval.

\subsection{Composition and the coefficient of the child rate}

\begin{proof}[Proof of Proposition~\ref{d:step}]
For a deep intersection \eqref{d:clip} the hypothesis immediately
bounds $\|S_j^B\|$ by $\exp(r_{\mathrm{in}}T)$. For a shallow intersection
write $b_+=\theta_{i+1}\Delta_{i+1}/2$ and $C=B+b_+$.
For any subdivision $a=t_0<\cdots<t_m=b$ of this interval,
\begin{equation}\label{d:telescope}
 \begin{split}
 &\big(e^{-C(t_m)}S_m e^{C(t_{m-1})}\big)
          \cdots\big(e^{-C(t_1)}S_1 e^{C(t_0)}\big)\\
 &\hspace{35mm}=e^{-C(b)} S_m\cdots S_1 e^{C(a)} .
 \end{split}
\end{equation}
The identity takes place in the isometric coordinates of
\eqref{d:wall}. Use complete pieces of length $H_{i+1}$ and
one remainder of length $0\le s<H_{i+1}$. Their operators
are consecutive products from the common subdivision. Thus the induction hypothesis
bounds the complete product by $\exp(r_{\mathrm{in}}(T-s))$. For the
remainder the rough energy bound gives
$\exp(q_0 V^{4/3}s)$ with $q_0=\Gamma 2^{4/3}/2$ after
increasing $\Gamma$ as necessary. This estimate keeps the
augmented weight.

To return to the inherited weight multiply the right side of
\eqref{d:telescope} by $e^{b_+(b)}$ on the left and by
$e^{-b_+(a)}$ on the right. The latter is a contraction.
By \eqref{c:chord} and the second moment bound following it,
\[
 0\le b_+\le\tfrac14 V_+^{-2/3-\alpha}V_+^d V_+^2
               =\tfrac14 V_+^{d+4/3-\alpha}.
\]
Consequently either branch satisfies $\|S_j^B\|\le e^{A_*}$ with
\[
 A_*=r_{\mathrm{in}}T+\tfrac14 V_+^{d+4/3-\alpha}+q_0 V^{4/3}H_{i+1}.
\]
The complete pieces contribute through their total length $T-s$,
and the new weight is removed only once. The bound holds also
for an empty product or zero remainder.

By \eqref{d:shell} a near block has norm at most
$e^{A_*}+\delta_W$. Every row and every column has at most three
near neighbors. The tails \eqref{d:far} have sum at most two
in either direction. Allowing six for the tail, we bound both the row sums and the
column sums by
\[
 3(e^{A_*}+\delta_W)+6\le e^{A_*}(9+3\delta_W).
\]
For a rectangular matrix of nonnegative bounds $m_{jl}$ with
these sums bounded by $M_*$, Cauchy--Schwarz gives
$\sum_j(\sum_l m_{jl}a_l)^2\le M_*\sum_{j,l}m_{jl}a_l^2
\le M_*^2\sum_l a_l^2$. Apply this with $a_l$ the input
$L^2$ norms. Replacing $e^{-kW/16}$ by
one in $\delta_W$ proves \eqref{d:transfer}.
\end{proof}

For the terminal step, let $m$ dominate all thresholds for the
rough, deep and one-step estimates. Take
$m_*=\max\{m+1,m^{1/(1-g)}\}$ and $V_0\ge m$. At the first
index $N$ for which $V_N<m_*$, one still has $V_N\ge m$,
including when $N=0$. The rough energy estimate shows that the rate
$\Gamma(2m_*)^{4/3}/2$ suffices there. Enlarging it to at
least one also covers Lemma~\ref{c:deep}. The complete-window argument
in Section~\ref{sec:propagation}
therefore gives \eqref{eq:rroot}.

\subsection{The outer interval and the initial trace}

We now remove the outermost weight and then the spatial restriction.
Let $a=2+\delta$, $0<\delta\le1$, and let $M\ge m$ bound $|U|$
on $[a,a+J]\times\R$, $J\ge0$. On $(-3L,3L)$ use an enlarged
observation rectangle for \eqref{d:room}. Since $4M^{-4/3}\le4$,
at $a+M^d+4$ there is enough past to introduce a stationary layer
for all remaining complete intervals.
Remove it just before the final incomplete interval, at logarithmic
cost at most $M^{d+4/3-\alpha}/4$.
Equation~\eqref{eq:once} covers both unweighted ends and intervals
too short to introduce the layer. The resulting product bound is uniform in $L$ and allows
the subdivision to depend on $L$.

\begin{lemma}[Removal of the walls and of the initial delay]\label{d:line}
Fix any family of real $H^1$ KS backgrounds as in
Corollary~\ref{cor:cap}, and constants $B_R,\gamma_R\ge0$
common to that family. For every member, every $0<\delta\le1$ and $J\ge0$, suppose the
unweighted clamped product on $(-3L,3L)$ from $a$ to $a+J$ has
norm at most $K=\exp\{B_R+\gamma_R(\delta+J)\}$ for all
sufficiently large integers $L$. Then
\eqref{eq:primitive} holds for the family with $b_R=e^{B_R}$.
\end{lemma}

\begin{proof}
Take a real $C_tH^1$ weak solution $P$ of \eqref{eq:linP}.
Fix $\delta,J$ and convolve in space with a nonnegative smooth
kernel of mass one supported on $[-\varepsilon,\varepsilon]$,
writing $P_\varepsilon=\rho_\varepsilon*P$. Let
$\chi_L(x)=\chi_0(x/L)$ with the cutoff used above.
The function $Z=\chi_LP_\varepsilon$ vanishes near both walls.
Its equation is $Z_t-\KSop Z+UZ_x=E_{L,\varepsilon}$ with
\begin{align*}
 E_{L,\varepsilon}
  ={}&\chi_L\big(U(\rho_\varepsilon*P_x)
                         -\rho_\varepsilon*(UP_x)\big)
       +U\chi_L'P_\varepsilon\\
   &+\sum_{j=1}^4\binom4j\chi_L^{(j)}
                                 \dx^{4-j}P_\varepsilon
         +2\chi_L' \dx P_\varepsilon+\chi_L''P_\varepsilon .
\end{align*}
On this fixed slab $U$ is bounded and spatially Lipschitz.
The first term has $L^2_x$ norm bounded by
$\varepsilon\operatorname{Lip}(U)\en{P_x}$ at each time.
For fixed $\varepsilon$, all remaining terms have a factor
$L^{-1}$ and bounded space-time $L^2$ norm after removing that
factor. Thus for $L\ge1$,
\[
 \|E_{L,\varepsilon}\|_{L^2_{t,x}}^2
                  \le D_\varepsilon L^{-2}+B\varepsilon^2 .
\]
Here $B$ is independent of the mollification scale. Both $B$ and
$D_\varepsilon$ may depend on the fixed background and time slab.
They occur only in terms that vanish before the slab is varied.

For a terminal test propagate the adjoint backwards on the
box. Its value at $a$ has norm at most $K$ times the terminal norm by
the uniform product bound. Its space-time
norm is bounded by $\sqrt{J\exp(129 k^4J)}$ times that norm,
using the rough estimate with fixed $k\ge1$ and $k^3\ge\sup|U|$.
Pairing with $Z$ and using Cauchy--Schwarz gives
\begin{align*}
 \en{Z(a+J)}\le K\en{Z(a)}
       +\sqrt{J\exp(129 k^4J)}
              \big(\sqrt{D_\varepsilon}/L+\sqrt B\,\varepsilon\big).
\end{align*}
For the change of coordinates, use the unnormalized pullback $\widetilde Z(y)=Z(-3L+6Ly)$.
At both endpoints $\|Z\|_{L^2(-3L,3L)}
=\sqrt{6L}\,\|\widetilde Z\|_{L^2(0,1)}$, so the factor $\sqrt{6L}$
cancels in the operator bound.

First let $L\to\infty$ for this fixed kernel and then take
$\varepsilon\downarrow0$. Dominated convergence at the endpoints
and the approximate identity give
$\en{P(a+J)}\le K\en{P(a)}$. The rough exponential occurs only
in an error tending to zero.
Finally fix $s>0$, take $0<\delta\le\min(1,s)$ and
$J=s-\delta$. The factor $K=e^{B_R+\gamma_Rs}$ is independent
of $\delta$. Continuity in $L^2$ as $\delta\downarrow0$ gives
\eqref{eq:primitive}. The case $s=0$ follows from $B_R\ge0$.
\end{proof}

\clearpage
\subsection{Choice of the scale parameters}

The fixed values used in Section~\ref{sec:propagation} and
\KSapprefs{app:geometry}{app:windows} are
\begin{equation}\label{eq:parameters}
 \kappa=10^{-10},\qquad \alpha=3\cdot10^{-10},\qquad
 d=10^{14},\qquad g=\kappa/2000 .
\end{equation}
They give $\alpha-2\kappa=\kappa>0$ for the source estimate and
$0<g<\kappa/1000$ for the change of frame. For the contact
estimate \eqref{c:feet} and the moving region \eqref{d:newroom},
$gd=5>4+\kappa$. In particular,
$(1-g)(d+2/3)<d-\kappa$ and $(1-g)(d+5/3)<d+1-\kappa$.
The local mass argument uses $d+4/3>211\kappa/200$.

For the three terms of $F_i/H_i$ in Section~\ref{sec:propagation}
we have $d-\kappa>0$,
$gd-\kappa-(1-g)(4/3-\alpha)>5-\kappa-4/3>0$ and
$g(d-\kappa)-4/3=5-g\kappa-4/3>0$.
Thus the same choice gives the spatial and temporal room for the
next interval and makes the rate increments summable. The separate
choices of $c_x,c_t$ in \eqref{d:constants} are made after fixing
$\Gamma$ and before choosing the lower bound on $V$.

\subsection{Iteration with the energy bound}\label{d:restart}

We give the calculation used in Sections~\ref{sec:intro}
and~\ref{sec:restart} to quantify the effect of substituting the
energy bound at each restart.

Let $\rho=\en{V'}+\en{W'}$ and write $\eta$ for the exponential
weight in \cite[(2.1a)]{tadmor}. For a step of length $h$ starting
at zero, the short-time stability estimate following Lemma~2.7
in \cite[p.~888]{tadmor} has denominator $1-2e^{\eta h}h^{1/8}\rho$,
by \cite[(2.4b)]{tadmor}.
If the time origin is reset at $s$, the available bound on the
new radius from \eqref{eq:e0} is $e^{s/4}\rho$. Alternatively, using
the original weight multiplies the nonlinear coefficient at local
time $\tau$ by $e^{\eta s}e^{\eta\tau}$. Its first factor combines
with the weighted energy estimate $e^{-(\eta-1/4)s}\rho$ to give
the same dependence on $s$.

In particular the substitution of the energy bound into the short
comparison, at the energy weight $1/4$, gives a factor of the form
\[
 \frac{e^{h/4}}{1-q(s,h)},\qquad
 q(s,h)=2\rho e^{(s+h)/4}h^{1/8},\qquad q(s,h)<1 .
\]
For $\rho>0$, imposing $q\le1/2$ requires $h\le(4\rho)^{-8}e^{-2s}$.
A fixed step length would require only $O(1+T)$ steps to reach
time $T$, so a uniform bound on each factor would give an exponential
bound on the product. Here keeping $q\le1/2$ forces the step length
to shrink exponentially. Indeed,
$\int_s^{s+h} e^{2t}\,dt\le h e^{2(s+h)}\le(4\rho)^{-8}$
on every such step, so at least $(4\rho)^8(e^{2T}-1)/2$ steps
are needed. Shorter steps also reduce the individual factors,
so we must examine the product itself.

Consider the positive scalar function
$G(t)=\exp\{\rho^8(e^{2t}-1)\}$. For every $h$ with $q(s,h)<1$,
\[
 \log\frac{G(s+h)}{G(s)}
 \le 2\rho^8 h e^{2(s+h)}=\frac{q(s,h)^8}{128}
 \le -\log(1-q(s,h)).
\]
For any partition $0=s_0<s_1<\cdots<s_n=T$, let $h_j=s_{j+1}-s_j$
and suppose $q(s_j,h_j)<1$ for each $j$. Summing over the steps
and exponentiating gives
\[
 \prod_{j=0}^{n-1}\frac{e^{h_j/4}}{1-q(s_j,h_j)}
 \ge e^{T/4}\frac{G(T)}{G(0)}
 =\exp\!\left\{\frac{T}{4}+\rho^8(e^{2T}-1)\right\}.
\]
For $\rho>0$ the product of these comparison factors grows at
least doubly exponentially for every admissible partition.
The growing energy radius enters at every restart. In the
weighted estimate \eqref{eq:once}, the speed bound enters once
in the estimate for the entire product.

%% file: app-index.tex
\KSappendix{Lean declaration index and reproducibility}
\label{app:index}

\begingroup
\newenvironment{KSsignature}
  {\par\nobreak\smallskip\noindent\begin{minipage}{\linewidth}%
   \fontsize{9.25pt}{11.1pt}\selectfont\ttfamily\raggedright}
  {\end{minipage}\par\smallskip}
\small
\noindent
This index connects Theorems~\ref{thm:velocity}--\ref{thm:stability}
and~\ref{thm:wellposed} to their Lean statements. We give the
signatures, the two verification commands and the files used in
each part of the proof. The last subsections explain how the
formal estimates pass between solution classes and moving frames.

\smallskip\noindent
The velocity and stability theorems below belong to \id{KS}. The window
estimate and the primitive predicate belong to \id{KS.Stability}.
Spacing and notation are adjusted for print.

\medskip\noindent\textbf{Theorem~\ref{thm:velocity} (finite-energy velocities).}
The parameter $S$ bounds the initial velocity in $L^2$.
The hypothesis \texttt{hu} asserts that $U_0$ is real, and
\mbox{\id{physicalVelocity}} denotes $2v_{U_0/2}$.
\begin{KSsignature}
theorem velocity\_linf\_log\_bound\_unique\_mild (S : $\R{\ge}0$) :\\
\hspace*{1em}$\exists$ C : $\R$, 0 $\le$ C $\land$ $\forall$ (U$_0$ : L2) (hu : star U$_0$ = U$_0$), $\Vert$U$_0\Vert$ $\le$ (S : $\R$) $\to$\\
\hspace*{2em}IsPhysicalVelocityMildSolution U$_0$ (physicalVelocity U$_0$ hu) $\land$\\
\hspace*{2em}physicalVelocity U$_0$ hu 0 = U$_0$ $\land$\\
\hspace*{2em}($\forall$ t, star (physicalVelocity U$_0$ hu t) = physicalVelocity U$_0$ hu t) $\land$\\
\hspace*{2em}($\forall$ U : C($\R{\ge}0$, L2), IsPhysicalVelocityMildSolution U$_0$ U $\to$\\
\hspace*{4em}U = physicalVelocity U$_0$ hu) $\land$\\
\hspace*{2em}$\forall$ t : $\R{\ge}0$, 2 < (t : $\R$) $\to$\\
\hspace*{3em}eLpNorm (physicalVelocity U$_0$ hu t : $\R$ $\to$ $\mathbb C$) $\infty$ volume $\le$\\
\hspace*{4em}ENNReal.ofReal (C * (1 + Real.log (t : $\R$)) \textasciicircum{} (13 : $\mathbb N$))
\end{KSsignature}
\noindent
At exponent $\infty$, \id{eLpNorm} is the essential supremum for
Lebesgue measure. Uniqueness holds among all continuous $L^2$ paths
satisfying the mild equation.

\medskip\noindent\textbf{Proposition~\ref{prop:window} (window estimate).}
Here $\varphi$ is the initial height $V$, $h\varphi$ certifies that it is
real, and the parameter \texttt{H} is the window length $J$.
\begin{KSsignature}
theorem polylog\_actual\_root\_background (R : $\R{\ge}0$) :\\
\hspace*{1em}$\exists$ A : $\R$, 0 $\le$ A $\land$ $\forall$ ($\varphi$ : H1) (h$\varphi$ : star (h1ToL2 $\varphi$) = h1ToL2 $\varphi$),\\
\hspace*{2em}$\Vert$h1D1 $\varphi\Vert$ $\le$ (R : $\R$) $\to$ $\forall$ $\delta$ H : $\R{\ge}0$, 0 < $\delta$ $\to$ $\delta$ $\le$ 1 $\to$\\
\hspace*{3em}$\exists$ M : $\R$, 1 $\le$ M $\land$\\
\hspace*{4em}M $\le$ A * (1 + Real.log (2 + (($\delta$ : $\R$) + H.val)))\textasciicircum(32 : $\R$) $\land$\\
\hspace*{4em}$\forall$ s $\in$ Icc (2 + ($\delta$ : $\R$)) (2 + ($\delta$ : $\R$) + H.val),\\
\hspace*{5em}$\forall$ x, |physicalKSHeightSlope $\varphi$ h$\varphi$ s x| $\le$ M
\end{KSsignature}
\noindent
For $t>2$ take $\delta=\min\{1,t-2\}$ and $J=t-2-\delta$.
The right endpoint is $t$, and $A$ is independent of both parameters.

\medskip\noindent\textbf{Theorem~\ref{thm:propagation} (primitive rate).}
The intermediate predicate in \id{KS.Stability} reads as follows.
\begin{KSsignature}
def PrimitiveRate (R : $\R{\ge}0$) (B $\beta$ : $\R$) : Prop :=\\
\hspace*{1em}$\forall$ ($\varphi$ : H1) (h$\varphi$ : star (h1ToL2 $\varphi$) = h1ToL2 $\varphi$), $\Vert$h1D1 $\varphi\Vert$ $\le$ (R : $\R$) $\to$\\
\hspace*{2em}$\forall$ (A : $\R{\ge}0$) (r : TimeInterval A) (V : H1) (P : C(TimeInterval A,H1)),\\
\hspace*{3em}IsPhysicalLinearizedHeight $\varphi$ h$\varphi$ 2 A V P $\to$\\
\hspace*{3em}($\exists$ L M : $\R$, $\forall^{\rm m}$ x $\partial$volume, x $\notin$ Icc L M $\to$ h1ToL2 V x = 0) $\to$\\
\hspace*{3em}$\Vert$h1ToL2 (P r)$\Vert$ $\le$ B * Real.exp ($\beta$ * r.val) * $\Vert$h1ToL2 V$\Vert$
\end{KSsignature}
Here \texttt{V} denotes $P_0$ and \texttt{r} is elapsed time from $2$.

\medskip\noindent\textbf{Theorem~\ref{thm:stability} (fixed radius).}
The type \id{RealH3} consists of real $H^3$ heights.
The norm \id{h2N2} is $N_2$ in \eqref{eq:norm}, and
\texttt{TimeInterval T} is the closed interval $[0,T]$.
\begin{KSsignature}
theorem global\_h2\_slope\_stability\_on\_ball (R : $\R{\ge}0$) :\\
\hspace*{1em}$\exists$ C $\beta$ : $\R$, 0 < C $\land$ 0 $\le$ $\beta$ $\land$ $\forall$ (T : $\R{\ge}0$) (V W : RealH3),\\
\hspace*{2em}$\Vert$h2ToL2 (h3D1ToH2 V.val)$\Vert$ $\le$ (R : $\R$) $\to$\\
\hspace*{2em}$\Vert$h2ToL2 (h3D1ToH2 W.val)$\Vert$ $\le$ (R : $\R$) $\to$\\
\hspace*{2em}$\forall$ t : TimeInterval T,\\
\hspace*{3em}h2N2 (h3D1ToH2 (finiteH3HeightSolutionMap T V t) -\\
\hspace*{6em}h3D1ToH2 (finiteH3HeightSolutionMap T W t)) $\le$\\
\hspace*{4em}C * Real.exp ($\beta$ * t.val) * h2N2 (h3D1ToH2 (V.val - W.val))
\end{KSsignature}
\noindent
The constants $C$ and $\beta$ depend only on $R$ and are uniform
in $T$, $V$ and $W$.
The last step uses \id{h1D1_h3ToH1} to identify the two expressions
for the initial slope in $L^2$.

\clearpage
\noindent\textbf{Source and verification.}
The ancillary files are \id{KSLean.zip} and
\id{VerifyPointwise.lean}. The project pins Lean~4.35.0 and
Mathlib revision \id{56a005855ea17e0b0958f73ec801ae140b0a1679}.
The SHA-256 digest of \id{KSLean.zip} is\par
\smallskip\noindent
\texttt{e51cf8ef999857d267ddea05d181e6f83f696a983cb9b84bb84d3581ede4a5de}\par
\smallskip\noindent
Place both files in the same directory and unpack the archive there.
With Git and elan installed, run the following commands from that
directory, keeping the supplied toolchain and manifest.
\begin{verbatim}
cd KSLean
lake exe cache get
lake build
lake env lean KS/Verify.lean
lake env lean ../VerifyPointwise.lean
\end{verbatim}
\noindent
The two checks end with the following lines, respectively.
\begin{verbatim}
PROJECT_AXIOM_CENSUS modules=2883 axioms=0
POINTWISE_CHECK declarations=4 exponent=32
\end{verbatim}
\noindent
The first check imports all project modules, expands the weak
formulation of Theorem~\ref{thm:wellposed} and verifies the public
theorems of Table~\ref{tab:public}, including both forms of
Theorem~\ref{thm:velocity}. The zero counts axioms declared in the
project. The second check verifies two properties of the representative,
derives the pointwise bound in Proposition~\ref{prop:window} from the window
estimate and checks the transitive axiom dependencies of all four
results.
The supplementary file uses the original numbering, in which
Theorem B corresponds to Proposition~\ref{prop:window}.

\medskip
\noindent\textbf{Source files for Theorem~\ref{thm:velocity}.}
Files are listed relative to \id{KS/}, followed by the declaration
name. The two namespaces are \id{KS} and
\id{KS.Stability.VelocityBounds}, respectively.

\medskip
\newcommand{\KSentry}[3]{#1 & \nolinkurl{#2}\\*[-.5pt]
    & \nolinkurl{#3}\\[1.5pt]}
\newcommand{\KSgroup}[1]{\multicolumn{2}{@{}l@{}}{\small\bfseries #1}\\[2pt]}
\footnotesize
\noindent
\begin{tabular*}{\linewidth}{@{}l@{\extracolsep{\fill}}l@{}}
\toprule
\KSgroup{Physical velocity and mild solution}
\KSentry{Mild equation}{MildSolutions/PhysicalVelocity.lean}{IsPhysicalVelocityMildSolution}
\KSentry{Uniqueness}{MildSolutions/PhysicalVelocity.lean}{physicalVelocity_unique_mild}
\KSentry{Velocity bound}{VelocityLinfBound.lean}{velocity_linf_log_bound}
\KSentry{Full statement}{VelocityLinfBound.lean}{velocity_linf_log_bound_unique_mild}
\midrule
\KSgroup{From heights to finite-energy velocities}
\KSentry{One-step error}{Stability/VelocityBounds/HeightPath.lean}{actual_polylog_root_short_step}
\KSentry{Height oscillation}{Stability/VelocityBounds/HeightPath.lean}{polylog_physical_height_oscillation}
\KSentry{Local mass}{Stability/VelocityBounds/HeightMass.lean}{actual_polylog_root_first_mass}
\KSentry{Pointwise bound for height data}{Stability/VelocityBounds/HeightMass.lean}{physical_slope_pointwise_after_two}
\KSentry{Approximation by derivatives}{Stability/VelocityBounds/PrimitiveApproximation.lean}{exists_real_primitive_slope_sequence}
\KSentry{Passage to the limit}{Stability/VelocityBounds/AmplitudeTransfer.lean}{physical_amplitude_closed_transfer}
\bottomrule
\end{tabular*}
\par
\endgroup

\clearpage
\begingroup
\small
\noindent\textbf{Sources for Theorems~\ref{thm:wellposed}, \ref{thm:propagation} and~\ref{thm:stability} and the window estimate.}
Each entry gives the file above the declaration.
In the first group paths are relative to \id{KS/} and names to
\id{KS}. In the other two groups the prefixes are \id{KS/Stability/}
and \id{KS.Stability}, respectively.

\medskip
\newcommand{\KSentry}[3]{#1 & \nolinkurl{#2}\\*[-.5pt]
    & \nolinkurl{#3}\\[1.5pt]}
\newcommand{\KSgroup}[1]{\multicolumn{2}{@{}l@{}}{\small\bfseries #1}\\[2pt]}
\footnotesize
\fontsize{8.6pt}{10.1pt}\selectfont
\renewcommand{\arraystretch}{.91}
\noindent
\begin{tabular*}{\linewidth}{@{}l@{\extracolsep{\fill}}l@{}}
\toprule
\KSgroup{Solutions and comparison of two slopes}
\KSentry{Equation \eqref{eq:weak}}{HeightEquation.lean}{IsHeightSchwartzIntegralSolution}
\KSentry{Theorem~\ref{thm:wellposed}, global solution}{GlobalExistenceUniqueness.lean}{global_existence_uniqueness}
\KSentry{Theorem~\ref{thm:wellposed}, $H^3$ regularity}{H3Regularity.lean}{global_h3_regularity}
\KSentry{Fixed-interval Lipschitz bound}{H3ContinuousDependence.lean}{lipschitzOnWith_finiteH3HeightSolutionMap}
\KSentry{Continuous dependence}{H3ContinuousDependence.lean}{continuous_dependence_h3}
\KSentry{Slope identification}{Foundations/H3Embedding.lean}{h1D1_h3ToH1}
\KSentry{Theorem~\ref{thm:stability}, fixed radius}{H2SlopeStability.lean}{global_h2_slope_stability_on_ball}
\KSentry{Theorem~\ref{thm:stability}, sum of norms}{H2SlopeStability.lean}{global_h2_slope_stability}
\midrule
\KSgroup{Pointwise estimates}
\KSentry{Normalization \eqref{eq:normalization}}{PhysicalSpace/FlankSamplingTime.lean}{physicalKSHeightSlope_eq_twice_global_ae}
\KSentry{Spatial $C^4$ regularity for $t>0$}{PhysicalSpace/FlankFourthSpatialDerivative.lean}{physicalKSHeightSlope_space_contDiff_four}
\KSentry{Proposition~\ref{prop:short-hl}, lower bound}{FiniteIntervals/HLFirstBirthLower.lean}{finite_HL_first_birth_lower}
\KSentry{Upper bound}{FiniteIntervals/HLPhysicalUpper.lean}{finite_HL_physical_upper}
\KSentry{Whole line at $h=2/M$}{SeparatedScales/PolylogRootShortStep.lean}{actual_polylog_root_short_step}
\KSentry{Oscillation bound \eqref{eq:osc}}{SeparatedScales/PolylogPhysicalHeightOscillation.lean}{polylog_physical_height_oscillation}
\KSentry{Local mass, radius $1/2$}{SeparatedScales/PolylogFirstMassFromShortHopfLax.lean}{actual_polylog_first_half_mass_from_short_hopf_lax}
\KSentry{\eqref{eq:mass}, $\sigma=1/32$ under \eqref{eq:clock}}{SeparatedScales/PolylogRootFirstMass.lean}{actual_polylog_root_first_mass}
\KSentry{Proposition~\ref{prop:point}}{SeparatedScales/PolylogFirstMassToPoint.lean}{polylog_first_mass_to_point}
\KSentry{Proposition~\ref{prop:window}, window estimate}{SeparatedScales/PolylogStrictPairReduction.lean}{polylog_actual_root_background}
\midrule
\KSgroup{Linear propagation and the final comparison}
\KSentry{Material derivative \eqref{eq:material}}{Estimates/GapWeakMaterial.lean}{physicalKSHeightGap_material_ae_prod}
\KSentry{Reference profile}{Ritz/ModeLedgerFrozenReference.lean}{RitzModeLedger.frozen_reference_at_root}
\KSentry{Rate recursion}{JointWalls/ReceiverRateRecursion.lean}{joint_wall_receiver_rate_recursion}
\KSentry{Primitive rate predicate}{Estimates/UniformLongTangent.lean}{PrimitiveRate}
\KSentry{Theorem~\ref{thm:propagation}, grid to line}{JointWalls/RootPrimitiveRate.lean}{joint_wall_primitive_from_root_grid}
\KSentry{From \eqref{eq:primitive} to \eqref{eq:endtan}, $t\ge4$}{Estimates/UniformLongTangent.lean}{uniform_long_tangent}
\KSentry{Profile and constants}{SeparatedScales/ForwardPhaseShapeSchedule.lean}{ForwardPhase.joint_frozen_shape_schedule}
\KSentry{Conditional comparison}{SeparatedScales/ReceiverStrictPair.lean}{separated_scale_receiver_strict_pair}
\KSentry{Lower-order terms}{SeparatedScales/ForwardPhasePhysicalLowerCosts.lean}{ForwardPhase.low_order_at_root}
\KSentry{Moving phase}{SeparatedScales/ForwardPhaseLivePrice.lean}{ForwardPhase.physical_live_price}
\bottomrule
\end{tabular*}
\par
\endgroup

\clearpage
\subsection{Choosing the rate before the time horizon}

The constants in Theorem~\ref{thm:stability} are chosen before
the time horizon. Omitting the restrictions on the data, the
quantifiers occur in the order
\[
  \forall R\ \exists C,\beta\ \forall T\ \forall V,W\
  \forall t\in[0,T].
\]
In Theorem~\ref{thm:wellposed} the Lipschitz constant for the height map
depends on both $T$ and $R$. For a given real $V\in H^3$, choose $R>\en{V'}$.
The same estimate then holds on an $H^3$ neighborhood of $V$
among real initial heights, giving continuous dependence on the data.
Table~\ref{tab:public} lists the principal declarations.

\paragraph{Propagation of primitives in Theorem~\ref{thm:propagation}.}
The predicate \id{KS.Stability.PrimitiveRate} expresses
\eqref{eq:primitive} on finite intervals from time $2$ for real
weak $H^1$ paths and data vanishing almost everywhere off a compact
interval. The finite-interval estimate with a polylogarithmic cap uses
\id{joint_wall_true_root_price}. The bound on the resulting grid
implies this predicate via
\id{joint_wall_primitive_from_root_grid}. The proof uses it
internally to bound the tangent evolution. For the final smoothing
step the code permits an exponential majorant for $k$ in
\id{uniform_long_tangent}. Section~\ref{sec:recovery} keeps a
polynomial majorant under \eqref{eq:capcriterion}. The density argument after Theorem~\ref{thm:propagation}
gives the $L^2$ extension. Corollary~\ref{cor:cap} and
Section~\ref{sec:recovery} derive the power criterion and its
consequence for slopes from the propagation estimate.

\subsection{Velocity bounds for height and velocity data}

For $t>0$ the formal pointwise estimate uses a spatially $C^4$
representative of $2\partial_x\phi(t,\cdot)$. It agrees almost
everywhere with the continuous representative given by the mild
equation. By continuity they agree everywhere, so the estimate
holds at each point of the time window.

The Lean window estimate chooses $A\ge0$ from $R$. For each datum,
$0<\delta\le1$ and $J\ge0$ it then supplies $M$ such that
\[
 1\le M\le A(1+\log(2+\delta+J))^{32},\qquad
 |U(s,x)|\le M\quad
 (2+\delta\le s\le 2+\delta+J,\ x\in\R).
\]
Setting $\delta=\min(1,t-2)$ and $J=t-2-\delta$ realizes any $t>2$
as the right endpoint. Conversely, after increasing the pointwise constant to at least
one, monotonicity gives the window estimate.

\paragraph{Finite-energy velocities.}
For Theorem~\ref{thm:velocity}, the Lean proof absorbs the logarithmic
factor in the one-step error into a power of $M$ before summing
along the path. The resulting error is $O(M^{1087/1300})$.
The path estimate gives exponent $(1+1087/1300)/2=2387/2600$.
Adding $1/13$ from \eqref{eq:clock13} gives $199/200$, the same
exponent as in \eqref{eq:osc13}.

Removing low frequencies gives $H^1$ primitives. The corresponding
velocities converge in $L^2$ at each fixed time. Lean passes the
common amplitude bound to an almost everywhere convergent
subsequence. The positive-part inequality in Section~\ref{sec:energy13}
gives the same closure property for the essential supremum of
$U=2v_{U_0/2}$ at every $t>2$.

\subsection{Local estimates in moving frames}

The one-solution argument in \KSappref{app:mass} permits every
spatial center. For stability, a change of frame improves the
relative speed only in a finite region. At the next scale Lean
intersects this region with all the previous ones. The rate
is inherited with coefficient one in \eqref{eq:onelevel}.

\paragraph{Four estimates in the stability proof.}
Table~\ref{tab:bridges} gives the local estimates used to pass
between scales. The first three control the energy on a deep
interval. The fourth provides a common moving frame on a shallow
region. In the table, $V$ bounds the velocity relative to the
current frame, and the hypotheses of a protected interval are
those in Section~\ref{d:domains}. The last three rows assume
sufficiently large $V$. The third applies at almost every time
outside the exceptional set of Lemma~\ref{c:coverage}.

\begin{table}[!htb]
\centering\small
\caption{Local estimates for Theorem~\ref{thm:stability}. Each entry names
the principal declaration relative to \id{KS.Stability}.}
\label{tab:bridges}\smallskip
\setlength{\tabcolsep}{4pt}
\newcommand{\KSbridge}[1]{\multicolumn{3}{@{}l@{}}{%
    \footnotesize\ttfamily\nolinkurl{#1}}}
\begin{tabularx}{\linewidth}{@{}>{\raggedright\arraybackslash}p{.285\linewidth}
  >{\raggedright\arraybackslash}X >{\raggedright\arraybackslash}p{.235\linewidth}@{}}
\toprule
\textbf{Hypotheses} & \textbf{Estimate} & \textbf{Use}\\
\midrule
A protected layer, a point in its inner strip and either contact foot
& The source at either physical foot satisfies
$|e|\le E_0$ uniformly in the layer, by \eqref{c:feet}.
& Sum the contact terms in \eqref{c:energy}.\\[2pt]
\KSbridge{finite_HL_uniform_ancestor_foot_source}\\
\midrule
Admissible paths in a strip of width $O(V\tau)$
& The same family satisfies the count, the two variance bounds
and the transition-set integral bound in \eqref{c:path}.
& Integrate \eqref{c:active} to obtain \eqref{c:curvature}.\\[2pt]
\KSbridge{RitzModeLedger.FrozenReference.live_curvature_clock}\\
\midrule
A nonweak piece in a deep interval satisfying
Lemmas~\ref{c:coverage} and~\ref{c:amplitude}
& At the selected phase, \eqref{c:patch} controls both
$\en{X_j}^2$ and $\en{X_j''}^2$ for every clamped test function.
& Sum over pieces in the proof of Lemma~\ref{c:deep}.\\[2pt]
\KSbridge{separated_scale_receiver_registered_square_of_reference}\\
\midrule
A protected terminal point with gap at most $hV^{2-\kappa}$
& A single $q$ gives $|U-p-q|\le V^{1-\kappa/1000}$
throughout the tube in \eqref{d:shallow}.
& Use \eqref{d:newroom} to restart at the next scale.\\[2pt]
\KSbridge{finite_HL_true_shallow_child_tube}\\
\bottomrule
\end{tabularx}
\end{table}

\subsection{Two certificates for one profile}

The bound \eqref{c:margin} concerns the linear evolution at a fixed
profile. Its finite-dimensional test projects the curvature onto
the indicators of $4096$ cells in $(0,32]$ and bounds the discarded
part of the quadratic form. The second certificate, \eqref{c:rank},
controls the error of fitting the nonlinear velocity by a translate.
The calculation from \eqref{c:box} to \eqref{c:active} retains half
of the fitting constant.

The nonlinear fit selects the translate used for the linear
perturbation. Both certificates therefore use the same shooting
parameter. The margin in \eqref{c:margin} fixes the tolerance of
the fit and the fraction retained in \eqref{c:patch}. Increasing
the amplitude threshold then absorbs the localization error
uniformly in the number of scales.

\paragraph{Axiom dependencies.}
The checks restrict the
transitive axiom dependencies of their selected results to
\id{propext}, \id{Classical.choice} and \id{Quot.sound}.

%% file: references.tex
\clearpage
\phantomsection